\pdfoutput=1
\documentclass[11pt]{amsart}
\usepackage[margin=1.1in]{geometry}
\usepackage{amsmath,amssymb,amsthm,mathtools}
\usepackage{enumitem,booktabs,array,microtype}
\usepackage{xcolor}
\usepackage{tikz}
\usetikzlibrary{arrows.meta}
\usepackage[colorlinks=true,linkcolor=blue!45!black,citecolor=blue!45!black,urlcolor=blue!45!black]{hyperref}
\setlist[enumerate]{label=(\roman*),leftmargin=*,itemsep=4pt,topsep=4pt}
\newtheorem{theorem}{Theorem}[section]
\newtheorem{proposition}[theorem]{Proposition}
\newtheorem{lemma}[theorem]{Lemma}
\newtheorem{corollary}[theorem]{Corollary}
\theoremstyle{definition}

\theoremstyle{remark}
\newtheorem{remark}[theorem]{Remark}
\numberwithin{equation}{section}
\newcommand{\R}{\mathbb R}
\newcommand{\C}{\mathbb C}
\newcommand{\Z}{\mathbb Z}
\newcommand{\Ric}{\operatorname{Ric}}
\newcommand{\Rm}{\operatorname{Rm}}
\newcommand{\Hess}{\operatorname{Hess}}
\newcommand{\Isom}{\operatorname{Isom}}
\newcommand{\Aut}{\operatorname{Aut}}
\newcommand{\Area}{\operatorname{Area}}
\newcommand{\Crit}{\operatorname{Crit}}
\newcommand{\gh}{\widehat g}
\newcommand{\dd}{\,d}

\newcommand{\PP}{\mathbb P}
\newcommand{\U}{\mathcal U}
\newcommand{\lie}{\mathcal L}
\newcommand{\id}{\operatorname{Id}}

\newcommand{\BR}{\mathcal B_R}
\newcommand{\sect}{\operatorname{sect}}
\newcommand{\pr}{\operatorname{pr}}
\title[A structure theory for steady K\"ahler--Ricci soliton surfaces]{A structure theory for steady K\"ahler--Ricci soliton surfaces}
\author{Hung Tran}
\address{Department of Mathematics and Statistics, Texas Tech University, Lubbock, TX 79409, USA}
\email{hung.tran@ttu.edu}
\date{\today}

\begin{document}
\begin{abstract}
We develop a structure theory for complete steady K\"ahler--Ricci soliton surfaces $(M,g,J)$ with proper potential $f$ via a dimension-reduction scheme using level sets. When $J\nabla f$ generates a circle, $f$ is a moment map, and we derive a Ricci-flow-type equation for the induced metrics on the symplectic reductions at the regular values. Under simple connectivity and finite second Betti number, we determine the asymptotic structures using the Gauss--Bonnet theorem and Morse theory, and classify the complex surface. Its end is either paraboloidal, on a resolution of $\C^2/G$, or cylindrical, on an isotrivial elliptic surface. When the scalar curvature $S$ tends to zero, we prove its linear decay, via a uniform isoperimetric inequality for the reduced metrics, and identify the limiting shrinking or flat orbifold metric, with a convergence rate. Then, Bryant's holomorphic volume form and a drift-harmonic Liouville argument determine the connected isometry group as a maximal compact subgroup of the holomorphic automorphisms commuting with the soliton field. This characterizes metric toricity by the reduced orbifolds and the end link. Moreover, the Hamiltonian torus of a non-degenerate system $(f,S)$ is isometric, also when the flow of $J\nabla f$ is not periodic.
\end{abstract}
\maketitle

\section{Introduction}\label{sec:intro}
A gradient Ricci soliton (GRS) is a Riemannian manifold $(M,g)$ equipped with a smooth function $f$ such that, for a constant $\lambda$,
\begin{equation}\label{eq:soliton}
	\operatorname{Ric}(g) + \operatorname{Hess}_g f = \lambda g .
\end{equation}
It is called shrinking, steady, or expanding if $\lambda > 0$, $\lambda = 0$, or $\lambda < 0$, respectively. For a gradient K\"{a}hler--Ricci soliton (GKRS), $J$ denotes the complex structure, $\omega = g(J\cdot, \cdot)$ the K\"{a}hler form, and $X=\nabla f$ the soliton field. Solitons are self-similar solutions of Hamilton's Ricci flow \cite{Hamilton82,Hamilton86,Hamilton95}, and they model its singularities \cite{Hamilton95,Perelman02,Perelman03}; see \cite{CaoSurvey,CaoTranSurvey} for surveys. In particular, a steady soliton ($\lambda = 0$) could model a Type~II singularity \cite{Hamilton93,Hamilton95}. 

Thus, the classification of steady solitons is a central problem in geometric analysis. It is complete in dimension two \cite{Hamilton88,BernsteinMettler}. In dimension three, S.~Brendle proved that a non-flat non-collapsed steady GRS is the Bryant soliton \cite{BryantSO3} up to scaling \cite{Brendle13}, and Y.~Lai constructed collapsed flying wings and proved $O(2)$-symmetry in general \cite{LaiWings,LaiO2}. Dimension four, in contrast, exhibits a rich variety of behaviors. There, the geometry at infinity of steady solitons is understood in several settings, particularly with non-collapsing assumptions \cite{BCDMZ,MaMahmoudianSesum,HebbarSesum,HanHebbarSesum,Deng26}; see also \cite{CaoCui}. Closer to our work, P.-Y.~Chan \cite{Chan} and Chan and B.~Zhu \cite{ChanZhu} obtained estimates for the full curvature tensor under decay of the scalar curvature $S$.

Even though the full classification in the Riemannian setting is currently out of reach, the K\"{a}hler category is more tractable. Indeed, in complex dimension two, shrinking GKRS are completely classified \cite{CDS,FIK,CCD,BCCD,LiWang}. Moreover, the continuous symmetries of a shrinking GKRS are determined, up to conjugation, by its holomorphic automorphisms commuting with $X$; see \cite{TianZhu00} for compact solitons and \cite{CDS,ConlonDeruelleVF,EsparzaZhang} for non-compact ones. A GKRS on a compact manifold is also unique up to holomorphic automorphisms \cite{TianZhu00,TianZhu02}; see \cite{CifarelliToric} for non-compact toric manifolds.

The steady case, however, presents a wider landscape. First, there is a large zoo of examples: from Cao's unitarily invariant metrics \cite{Cao96} to equivariant crepant resolution metrics constructed by Biquard--Macbeth \cite{BiquardMacbeth}, Conlon--Deruelle \cite{ConlonDeruelle}, and Sch\"afer \cite{Schafer}; see also \cite{DancerWang,HwangSinger,SchaferS1}. Second, the search for uniqueness has revealed unexpected flexibility. Cao asked whether positive curvature forces invariance under the unitary group on complex Euclidean space, and this was answered negatively, by explicit toric examples on $\C^2$ \cite{ApostolovCifarelli,CifarelliExplicit} and by K\"ahler flying wings \cite{ChanConlonLai}. Moreover, while there are several rigidity results under curvature, non-collapsing, or symmetry assumptions \cite{DengZhuMA,ChowDengMa,ChanIntegrable,TranLarge, CHM25}, much less is known about the general structure. Known structural facts include the connectedness at infinity of non-Ricci-flat steady solitons \cite{MW,MWtopology} and, for a simply connected steady GKRS, R.~Bryant's canonical holomorphic volume form \cite{BryantGKRS}.

Thus, for steady solitons, a structure theory connecting symmetry, holomorphicity, and geometry remains largely unexplored. Which complex surfaces and soliton fields occur? How does the geometry decay at infinity? What is the isometry group? To address these questions, this paper develops a new structural framework, building upon the author's program of dimension reduction along level sets and symplectic geometry \cite{TranLarge,TranJGA,TranToric}. The guiding principle is that the geometry of the level sets of $f$ is deeply intertwined with that of $M$: a regular level set carries a natural induced almost contact metric structure, and the automorphisms of $(M,g,J,f)$ restrict to ones of this structure. In complex dimension two, there is a natural dichotomy. When $f$ and $S$ are functionally dependent, the metric is locally of cohomogeneity one \cite{TranJGA}; see also \cite{TranYamazaki,RibeiroTran}. When they are functionally independent, $(M,\omega,f,S)$ is an integrable system; if it is non-degenerate and $f$ is proper, there exists an effective Hamiltonian two-torus whose moment map is a function of $(f,S)$ \cite[Theorem~1.3]{TranToric}, though whether this torus acts by isometries remained an open question \cite[Remark~1.7]{TranToric}.

This paper uses symplectic reduction in the spirit of \cite{LaNaveTian16,SunZhang} and eventually answers that question. Suppose that $JX$ generates a circle action; this holds for most known examples (see also \cite{CaoHamilton}). Then $f$ is a moment map for this action, and its symplectic reductions along an interval of regular values give K\"ahler orbifold curves. Unlike the earlier work, this needs no assumption relating $f$ and $S$, and no non-degeneracy. Furthermore, while symplectic reduction is usually applied at a single level, our viewpoint translates the four-dimensional soliton equation into a Ricci-flow-type evolution on a two-dimensional orbifold, bringing surface geometry and Ricci flows into play.

To state the main theorems, we first fix two standing assumptions:
\begin{enumerate}[label=(S\arabic*)]
	\item $M$ is simply connected and $(M, g, J, f)$ is a complete, non-flat, steady GKRS surface;
	\item $f:M\to\R$ is proper and non-constant.
\end{enumerate}
Except where stated otherwise, we also assume that $JX$ generates an effective circle of period $T$.

The soliton identity is $S+|X|^2=D$ for a constant $D$. By (S2), $D>0$ and, by Lemma~\ref{geo:standing}, $f$ attains its maximum. After a common homothety and an additive change of $f$, we use
\begin{equation}\label{eq:normalization}
D=1,\qquad \max_M f=0.
\end{equation}
Theorems~\ref{thm:reduction} and~\ref{thm:structure} retain $D$, while Theorem~\ref{thm:geometry} and the analytic sections use \eqref{eq:normalization} and $t=-f$.

Our first result gives the exact evolution of the reduced metrics. For a regular value $c$, we write $M_c=f^{-1}(c)/S^1$ for the reduced space and $g_c$ for its K\"ahler metric, induced from the plane orthogonal to $X$ and $JX$, and $g_t$ for $g_c$ at $c=-t$. In the level variable, the reduced metrics solve the two-dimensional Ricci flow up to an explicit conformal correction.

\begin{theorem}[Exact reduction]\label{thm:reduction}
Let $(M,g,J,f)$ be a complete steady GKRS of real dimension four with $f$ proper, and suppose that $J\nabla f$ generates an effective circle action. On an open interval of regular values of $f$, identify the reduced spaces $M_c$ with one another along the flow of $\nabla f/|\nabla f|^2$. Then the following hold:
\begin{enumerate}[label=(\roman*)]
\item the identifications are orbifold biholomorphisms, and
\[
D\,\frac{\partial}{\partial c}g_c=-2\Ric(g_c)+\big(\Delta_{g_c}\log(D-S)\big)\,g_c ;
\]
\item the Euler characteristic $\chi=\chi(M_c)$ is independent of $c$ in this interval, and there are constants $A_0$ and $Q_0$ such that, for every such $c$,
\[
\Area(M_c,g_c)=A_0-\frac{4\pi\chi}{D}\,c,\qquad \int_{M_c}S\,dA_c=4\pi\chi+Q_0\,e^{c}.
\]
\end{enumerate}
\end{theorem}

By Lemma~\ref{geo:critset}(ii), under (S1) and (S2), the critical set $\Crit(f)$ is compact iff $b_2(M)<\infty$; to our knowledge, this holds for all known examples. In this case, the quotients below all critical values give one fixed orbifold $\Sigma$, the reduced orbifold at infinity. A finite subgroup of $SU(2)$ is called \emph{binary polyhedral} if it is not cyclic. Our second result determines the complex structure.

\begin{theorem}[Complex structure]\label{thm:structure}
Let $(M,g,J,f)$ satisfy \emph{(S1)} and \emph{(S2)}, and suppose that $b_2(M)<\infty$ and that $J\nabla f$ generates an effective circle action of period $T$. Then, $\chi:=\chi(\Sigma)\geq 0$. 
\begin{enumerate}
\item[(P)] If $\chi>0$, then $(M,J)$ is biholomorphic to the minimal resolution of $\C^2/G$ for a finite subgroup $G\subset SU(2)$. Under this biholomorphism, $X$ is the lift of
\[
-\frac{D}{2(p+q)}\cdot 2\,\mathrm{Re}\big(p\,z_1\partial_{z_1}+q\,z_2\partial_{z_2}\big).
\]
Here $(z_1,z_2)$ are linear coordinates on $\C^2$, $p,q$ are coprime positive integers, and the corresponding $\C^\ast$-action on $\C^2$ commutes with $G$. If $G$ is binary polyhedral, then $p=q=1$.
\item[(E)] If $\chi=0$, then $\Sigma$ is one of $S^2(2,2,2,2)$, $S^2(3,3,3)$, $S^2(2,4,4)$, $S^2(2,3,6)$. Let $k=2,3,4,6$, respectively, be the largest order of a cone point. There is a proper surjective holomorphic map $h:M\to\C$ with connected fibers, equivariant for the $\C^\ast$-action generated by $X$ and $JX$ and an action of weight $k$ on $\C$. Every fiber of $h$ over $\C^\ast$ is a smooth elliptic curve. The fiber $h^{-1}(0)$ is the union of the compact curves through the critical points of $f$. Moreover, exactly one of the following holds:
\begin{enumerate}
\item[(E1)] $DT=4\pi$, the maximum set of $f$ is a $(-2)$-curve, and $h^{-1}(0)$ is of Kodaira type $I_0^\ast$, $IV^\ast$, $III^\ast$, $II^\ast$ for $k=2,3,4,6$, respectively.
\item[(E2)] $k\in\{3,4,6\}$, $DT=4\pi(k-1)$, the maximum of $f$ is attained at a single point, and $h^{-1}(0)$ is of type $IV$, $III$, $II$ for $k=3,4,6$, respectively.
\end{enumerate}
In particular, $(M,J)$ is an isotrivial elliptic surface over $\C$ with exactly one singular fiber.
\end{enumerate}
\end{theorem}
We call the end \emph{paraboloidal} if $\chi>0$ and \emph{cylindrical} if $\chi=0$. For Kodaira's table of singular fibers, see \cite{Kodaira,BHPV}. For the remaining results, we add a third standing assumption:
\begin{enumerate}[label=(S\arabic*),start=3]
	\item the scalar curvature $S$ tends to zero at infinity.
\end{enumerate}

The decay assumption (S3) is natural. The scalar curvature is non-negative by \cite[Corollary~2.5]{Chen}, and its lower limit at infinity is zero \cite{FLGR}. (S3) is also the steady counterpart of the decay assumed in the classification of shrinking soliton surfaces \cite{CDS} and the hypothesis of \cite[Theorem~3]{Chan}. By Lemma~\ref{geo:critset}(ii), it implies $b_2(M)<\infty$, so Theorem~\ref{thm:structure} applies. Our third result describes the geometry at infinity.

\begin{theorem}[Decay and asymptotic base]\label{thm:geometry}
Under the standing assumptions, with $JX$ periodic, the following bounds hold outside a compact set, for a constant $C$,
\begin{equation}\label{eq:mainbound}
S\le C/t,\qquad |\Rm|\le C/t.
\end{equation}
There are exactly two possible types of end, and the possible bases are listed in Table~\ref{tab:bases}.
\begin{enumerate}
\item If $\chi>0$, put $A=4\pi\chi$. There is a metric $g_B$ in the fixed conformal class of $\Sigma$ and a function $F_B$ such that
\[
\Ric(g_B)+\Hess_{g_B}F_B=\tfrac12g_B,
\qquad \Area(g_B)=A.
\]
Let $\Phi^Y$ be the flow of $Y=-\nabla^{g_B}F_B$. After pulling back $g_B$ and conjugating $\Phi^Y$ by one fixed holomorphic orbifold automorphism of $\Sigma$,
\begin{equation}\label{eq:baselimit}
\big(\Phi^Y_{-\log t}\big)^{*}\left(\frac{g_t}{\Area(g_t)}\right)
\longrightarrow \frac{g_B}{A}
\end{equation}
smoothly in orbifold charts. The error is $O(t^{-1})$ in every $C^m(g_B)$ norm; the norms are taken after the pullback by $\Phi^Y_{-\log t}$, in the fixed metric $g_B$. If $g_B$ has constant curvature, then $F_B$ is constant and $Y=0$.
\item If $\chi=0$, the area of $g_t$ is a positive constant. There is a flat metric $g_\infty$ in the fixed conformal class, of the same area, and for every $m$,
\begin{equation}\label{eq:cylstatement}
\|g_t-g_\infty\|_{C^m(g_\infty)}=O(e^{-t}),
\qquad C^{-1}e^{-t}\le S\le Ce^{-t}.
\end{equation}
\end{enumerate}
\end{theorem}

\begin{table}[ht]
\centering
\small
\begin{tabular}{@{}p{0.545\textwidth}p{0.425\textwidth}@{}}
\toprule
Reduced orbifold & Base metric\\
\midrule
$S^2$, $S^2(\alpha,\alpha)$, $S^2(2,2,\alpha)$, $S^2(2,3,3)$, $S^2(2,3,4)$, $S^2(2,3,5)$ & Constant positive curvature\\
$S^2(\alpha_1,\alpha_2)$ with $\alpha_1\ne\alpha_2$, allowing $\alpha_1=1$ & Shrinking soliton of non-constant curvature\\
$S^2(2,2,2,2)$, $S^2(3,3,3)$, $S^2(2,4,4)$, $S^2(2,3,6)$ & Flat\\
\bottomrule
\end{tabular}
\caption{The asymptotic bases. A cone point of order $\alpha$ has cone angle $2\pi/\alpha$, and unspecified genuine cone orders are at least two. }
\label{tab:bases}
\end{table}
Our fourth result determines the symmetry. Write $\mathcal A=\Aut_0(M,J,X)$ and $\mathcal I=\Isom_0(M,g)$ for the identity components. We call $g$ \emph{metrically toric} if it admits an effective isometric two-torus. Condition $(T')$ means that an effective Hamiltonian two-torus preserves $f$ and $S$. Non-degeneracy of $(M,\omega,f,S)$ refers to Williamson's normal form \cite[Section~2]{TranToric}.

\begin{theorem}[Symmetry and toricity]\label{thm:symmetry}
Under the standing assumptions, with $JX$ periodic, $\mathcal I$ is a maximal compact subgroup of $\mathcal A$. Its possibilities are given in Table~\ref{tab:groups}. Furthermore, the following statements are equivalent:
\begin{enumerate}
\item $(T')$ holds.
\item The metric $g$ is metrically toric.
\item Every regular reduced space has at most two cone points.
\item The reduced orbifold at infinity has at most two cone points.
\item A sufficiently distant level set of $f$ is a lens space (lens spaces include $S^3$).
\item There is an effective holomorphic two-torus whose Lie algebra contains $JX$.
\end{enumerate}
If $(M,\omega,f,S)$ is a non-degenerate integrable system, these conditions hold. The Hamiltonian torus supplied by \cite[Theorem~1.3]{TranToric} is then isometric.
\end{theorem}

\begin{table}[ht]
\centering
\small
\begin{tabular}{@{}p{0.64\textwidth}p{0.28\textwidth}@{}}
\toprule
Complex surface and field & Connected isometry group\\
\midrule
$\C^2$, equal weights & $U(2)$\\
$\mathcal O(-2)$, equal weights & $U(2)/\{\pm1\}$\\
Cyclic resolution, with $|G|\ge3$ or unequal weights & $T^2$\\
Non-cyclic resolution & $S^1$\\
Cylindrical end & $S^1$\\
\bottomrule
\end{tabular}
\caption{Effective connected groups, up to isomorphism; in the cyclic row, $G$ may be trivial for unequal weights.}
\label{tab:groups}
\end{table}

\begin{corollary}[The non-degenerate torus without periodicity]\label{cor:allnondegenerate}
Assume (S1)--(S3), without assuming that $JX$ is periodic. If $(M,\omega,f,S)$ is a non-degenerate integrable system, the Hamiltonian torus furnished by \cite[Theorem~1.3]{TranToric} acts by isometries. If $JX$ is not periodic, its closure is itself an isometric Hamiltonian two-torus, and its moment map is proper.
\end{corollary}

We now emphasize the main features of these results.

\begin{remark}
Theorem~\ref{thm:reduction} is a steady counterpart of a theorem of G.~La Nave and G.~Tian \cite[Theorem~3.7]{LaNaveTian16}, in which the symplectic quotients at varying levels solve the K\"ahler--Ricci flow after a change of time. S.~Sun and J.~Zhang also use K\"ahler reductions at the levels of a moment map, for shrinking solitons in every dimension, and their reductions satisfy an identity of the same type \cite[Lemma~3.2]{SunZhang}. They reduce by a rational circle close to the soliton field and use the positivity of the reduced log pairs; birational geometry then shows that every shrinker defines a polarized Fano fibration \cite[Theorem~1.1]{SunZhang}. Here, we reduce by the circle of $JX$ itself, so the identity is an exact evolution of the reduced metrics. This gives the area and mass laws and, through the analysis of the reduced flow, Theorem~\ref{thm:geometry}. Moreover, the reduced equation extends to any $\lambda$ (Subsection~\ref{geo:otherlambda}).
\end{remark}

\begin{remark}
Theorem~\ref{thm:structure} is a steady counterpart of the classification of shrinking soliton surfaces \cite{CDS,CCD,BCCD,LiWang}. The known examples, described at the end of this section, realize case (P) with equal weights for every $G$ and with every pair of coprime weights for $G$ trivial, and case (E1) for every $k$; whether case (E2) occurs is open. The surfaces in (P) are those of P.~Kronheimer's ALE gravitational instantons \cite{Kronheimer89a,Kronheimer89b}, and the dichotomy between (P) and (E) parallels that between ALE and ALG instantons \cite{Hein}. As in \cite[Section~3]{SunZhang}, the critical levels of the moment map govern how the reduced spaces change (Lemma~\ref{geo:crossing}); here, a crossing changes only cone points, since the reduced spaces are curves. For shrinkers, the trace of the soliton equation and Hamilton's conservation law tie the weights at a critical point to its critical value. For steady solitons, they only fix the sum of the weights, $DT/(4\pi)$ (Lemma~\ref{geo:Cstar}(iii)). Thus, nothing bounds the critical values, and we assume compactness of $\Crit(f)$ in the form $b_2(M)<\infty$ (Lemma~\ref{geo:critset}).
\end{remark}

\begin{remark}
Theorem~\ref{thm:geometry} proves linear curvature decay, which is an assumption in \cite{DengZhuJEMS,ChanZhu}. The rate is sharp for Cao's soliton; on cylindrical ends the decay is exponential, in agreement with the dichotomy of \cite{ChanZhu}. The convergence of the reduced spaces parallels that of the normalized Ricci flow on surfaces and orbifolds \cite{Hamilton88,Chow91,Wu91,ChowWu91}. Under non-collapsing assumptions, linear decay is also proved in \cite{BCDMZ}, and away from two edges in \cite{HebbarSesum}; \cite{MaMahmoudianSesum} assumes slower decay. Our solitons, however, are collapsed at infinity and lie outside these settings.
\end{remark}

\begin{remark}
Theorem~\ref{thm:symmetry} is the steady counterpart of the theorems of Y.~Matsushima on K\"ahler-Einstein metrics, E.~Calabi on extremal metrics, and their analogs for shrinking GKRS \cite{Matsushima,Calabi85,TianZhu00, CDS,ConlonDeruelleVF,EsparzaZhang}. All these results rest on a decomposition of the Lie algebra of holomorphic vector fields (for complete shrinkers, of those commuting with $X$). This decomposition fails for steady solitons, so Theorem~\ref{thm:symmetry} uses maximal compact subgroups instead. Precisely, in case (P) with $G$ trivial and $p=1<q$, the shears that add a constant multiple of $z_1^q$ to $z_2$ form a normal subgroup of $\mathcal A$ isomorphic to $\C$ (Proposition~\ref{prop:holgroups}), so $\mathcal A$ is not reductive.

Table~\ref{tab:groups} is also consistent with the dimension bounds of \cite{TranLarge,HaSearleTran}, by which the isometry group has dimension at most two, or dimension four and cohomogeneity one. Here, dimension four occurs exactly for $\C^2$ and $\mathcal O(-2)$ with equal weights. In particular, a soliton on $\C^2$ with equal weights is invariant under a conjugate of $U(2)$ in $GL(2,\C)$, which answers the equal-weight case of Cao's question positively, without a curvature assumption. The solitons of \cite{BiquardMacbeth,ConlonDeruelle} with $G$ binary polyhedral and those of \cite{Schafer} admit no isometric two-torus (Figure~\ref{fig:examples}). Finally, the Hamiltonian torus of \cite[Theorem~1.3]{TranToric} is isometric, also when $JX$ is not periodic, which answers \cite[Remark~1.7]{TranToric} for the present solitons.
\end{remark}

We now sketch the proofs. Theorem~\ref{thm:structure} is based on studying the induced $\C^\ast$-action and the orbit line bundle; its degree could be computed via the area law of Theorem~\ref{thm:reduction}, which replaces the Duistermaat--Heckman theorem used in \cite{CDS}. Negative degree leads to a quotient singularity, and degree zero to an elliptic fibration. The rest of the proof uses ingredients from algebraic geometry, but no asymptotic analysis of the metric.

For Theorem~\ref{thm:geometry}, the mass law controls only the average of $tS$ on a paraboloidal end. The circle quotients form an ancient solution of the reduced flow on $\Sigma$, and the end corresponds to its ancient limit. The classification of compact ancient solutions on the sphere \cite{DHS} does not cover orbifolds. Instead, an isoperimetric comparison in the spirit of \cite{HamiltonIso,AndrewsBryan} excludes thin regions. A curvature blow-up would then produce a non-compact ancient solution on a two-dimensional orbifold, non-collapsed at all scales, by the compactness theorem of B.~Kleiner and J.~Lott \cite{KL}. After lifting to a smooth cover, Perelman's classification of such solutions in dimension two, in the form proved by R.~Ye, excludes it \cite{Perelman02,Ye}. An entropy of Hamilton's type identifies the limit as a shrinking soliton $g_B$ on $\Sigma$ \cite{Hamilton88,ChowEntropy}. The rescaled metrics are conformal to $g_B$ and ingredients of surface geometry and flows in the spirit of \cite{Struwe02} give the rate. 

For Theorem~\ref{thm:symmetry}, we replace the Lie algebra decomposition by two ingredients: the rate of Theorem~\ref{thm:geometry}, in the base gauge, and a Liouville theorem for drift-harmonic functions growing more slowly than the square root of the distance, which follows from a gradient estimate of K.~Brighton \cite{Brighton}. Bryant's holomorphic volume form \cite{BryantGKRS} gives a measure invariant under every compact connected subgroup of $\mathcal A$, and averaging the K\"ahler form reduces the problem to a scalar equation. The argument is close in spirit to that of O.~Chodosh and F.~T.-H.~Fong, who showed that the Killing fields of the asymptotic cone of a conical expanding GRS are Killing for the soliton \cite{ChodoshFong}; compare also \cite{Brendle13,Brendle14,Fang26}. Here the asymptotic model is a shrinking orbifold soliton on the base rather than a cone, and no uniqueness theorem such as that of \cite{ConlonDeruelle} is used.

\subsection*{Examples}
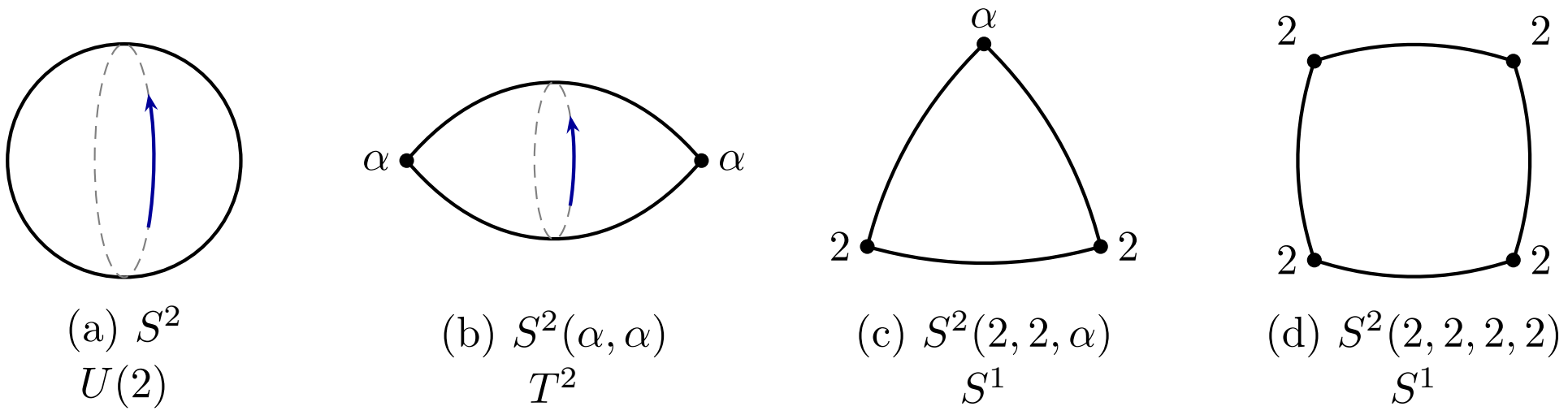
\begin{figure}[ht]
\centering
\begin{tikzpicture}[every node/.style={font=\small},
  orbit/.style={densely dashed,gray},
  spin/.style={thick,blue!60!black,-{Stealth[length=4pt]}}]
\begin{scope}
\draw[thick] (0,0) circle (0.95);
\draw[orbit] (0,0) ellipse (0.24 and 0.95);
\draw[spin] (-35:0.24 and 0.95) arc (-35:35:0.24 and 0.95);
\node[align=center] at (0,-1.6) {(a) $S^2$\\[1pt] $U(2)$};
\end{scope}
\begin{scope}[xshift=3.5cm]
\draw[thick] (-1.2,0) .. controls (-0.48,0.85) and (0.48,0.85) .. (1.2,0)
  .. controls (0.48,-0.85) and (-0.48,-0.85) .. (-1.2,0);
\draw[orbit] (0,0) ellipse (0.16 and 0.64);
\draw[spin] (-35:0.16 and 0.64) arc (-35:35:0.16 and 0.64);
\fill (-1.2,0) circle (1.7pt) node[left] {$\alpha$};
\fill (1.2,0) circle (1.7pt) node[right] {$\alpha$};
\node[align=center] at (0,-1.6) {(b) $S^2(\alpha,\alpha)$\\[1pt] $T^2$};
\end{scope}
\begin{scope}[xshift=7cm]
\draw[thick] (0,0.95) .. controls (-0.473,0.490) and (-0.789,-0.060) .. (-0.95,-0.7)
  .. controls (-0.317,-0.88) and (0.317,-0.88) .. (0.95,-0.7)
  .. controls (0.789,-0.060) and (0.473,0.490) .. (0,0.95);
\fill (0,0.95) circle (1.7pt) node[above] {$\alpha$};
\fill (-0.95,-0.7) circle (1.7pt) node[left] {$2$};
\fill (0.95,-0.7) circle (1.7pt) node[right] {$2$};
\node[align=center] at (0,-1.6) {(c) $S^2(2,2,\alpha)$\\[1pt] $S^1$};
\end{scope}
\begin{scope}[xshift=10.5cm]
\begin{scope}[shift={(-0.81,-0.81)},scale=0.9]
\draw[thick] (0,0) .. controls (0.6,-0.2) and (1.2,-0.2) .. (1.8,0)
  .. controls (2.0,0.6) and (2.0,1.2) .. (1.8,1.8)
  .. controls (1.2,2.0) and (0.6,2.0) .. (0,1.8)
  .. controls (-0.2,1.2) and (-0.2,0.6) .. (0,0);
\fill (0,0) circle (1.9pt) node[left] {$2$};
\fill (1.8,0) circle (1.9pt) node[right] {$2$};
\fill (1.8,1.8) circle (1.9pt) node[above right] {$2$};
\fill (0,1.8) circle (1.9pt) node[above left] {$2$};
\end{scope}
\node[align=center] at (0,-1.6) {(d) $S^2(2,2,2,2)$\\[1pt] $S^1$};
\end{scope}
\end{tikzpicture}
\caption{The reduced orbifold at infinity, with the connected isometry group of Table~\ref{tab:groups}, for (a) Cao's soliton, (b) the solitons on the minimal resolution of $\C^2/G$, with $G$ cyclic of order at least three and $\alpha=|G/(G\cap\{\pm1\})|$, (c) the same, with $G$ binary dihedral of order $4\alpha$, and (d) Sch\"afer's solitons with $k=2$. In (a) and (b), the dashed circle is an orbit of a circle action fixing the cone points. In (c) and (d), there is no such action, by Lemma~\ref{geo:spheres}(i), and the metric is not toric, by Theorem~\ref{thm:symmetry}. The ends are paraboloidal in (a)--(c) and cylindrical in (d).}
\label{fig:examples}
\end{figure}

The standing assumptions hold for the solitons below, and so does the periodicity of $JX$, except for an irrational weight ratio in the second item. 
\begin{itemize}
	\item Cao's soliton is $U(2)$-invariant; its scalar curvature decays like the inverse of the distance \cite{Cao96, CaoSurvey}; $X$ is a negative multiple of $2\,\mathrm{Re}(z_1\partial_{z_1}+z_2\partial_{z_2})$.

\item The solitons of Cao type of Apostolov and Cifarelli form a one-parameter family on $\C^2$, invariant under the standard two-torus \cite[Theorem~1.2 and Corollary~1.3]{ApostolovCifarelli}. They carry a hamiltonian $2$-form of order two and, up to an additive constant, $f$ is a negative multiple of the sum of its two eigenvalues. The smaller ranges over a compact interval and the larger over a closed half-line, so $f$ is proper. Moreover, $S$ is bounded by a multiple of the inverse of the larger eigenvalue, which gives (S3). In suitable holomorphic coordinates, $X$ is a negative multiple of the real part of a diagonal linear holomorphic field whose weights have ratio larger than one, and every such ratio occurs. Thus, $JX$ is periodic exactly when the ratio is rational, and then its weights are the coprime $p<q$. For an irrational ratio, the closure of the flow of $JX$ is the standard two-torus, as in Corollary~\ref{cor:allnondegenerate}.

\item The solitons of Conlon and Deruelle and of Biquard and Macbeth live on the minimal resolution $M$ of $\C^2/G$, for a finite subgroup $G\subset SU(2)$ \cite[Theorem~A]{ConlonDeruelle}, \cite[Theorem~1.1]{BiquardMacbeth}. The surface $M$ retracts onto its exceptional set, which is a point or a tree of rational curves, so it is simply connected. The solitons are asymptotic to Cao's soliton on $\C^2/G$, which gives (S2) and (S3), and $JX$ generates the lift of the scalar circle action.

\item Sch\"afer's solitons live on the minimal resolutions of $(\C\times E')/\Z_k$, $k=2,3,4,6$ \cite[Theorem~1.2]{Schafer}. Here $E'$ is an elliptic curve whose lattice is invariant under multiplication by $e^{2\pi i/k}$, and a generator of $\Z_k$ multiplies the two factors by $e^{2\pi i/k}$ and $e^{-2\pi i/k}$, respectively. The quotient retracts onto $E'/\Z_k\cong S^2$, and resolving its singular points preserves simple connectivity, by van Kampen's theorem. Up to a bounded function, the potential is a negative multiple of the logarithm of the modulus of the coordinate on $\C$ \cite[Section~4.2]{Schafer}, and the metric converges exponentially to a Ricci-flat cylinder \cite[Theorem~4.6]{Schafer}. This gives (S2) and (S3). Moreover, $JX$ generates the lift of the rotations of $\C$.
\end{itemize}
The reduced orbifold at infinity is $\PP^1/G$ for Cao's soliton, with $G$ trivial, and for the solitons of \cite{BiquardMacbeth,ConlonDeruelle}, $S^2(p,q)$ for the solitons of Cao type with weights $p<q$, and $E'/\Z_k$ for Sch\"afer's solitons. Thus, Cao's soliton and the solitons of \cite{BiquardMacbeth,ConlonDeruelle} realize case (P) of Theorem~\ref{thm:structure}, with $p=q=1$, for every $G$. The solitons of Cao type with a rational weight ratio realize case (P) with $G$ trivial and every pair of coprime weights $p<q$. By Theorem~\ref{thm:geometry}, their asymptotic bases are shrinking solitons of non-constant curvature. Since $\chi(E'/\Z_k)=0$ and the maximum set of $f$ is the central rational curve, Sch\"afer's solitons realize case (E1) for every $k$. Figure~\ref{fig:examples} shows four of these orbifolds, with the connected isometry groups of Table~\ref{tab:groups}.

Finally, there are steady GKRS which do not satisfy all the standing assumptions. For instance, the solitons of Taub-NUT type of Apostolov and Cifarelli on $\C^2$ \cite[Corollary~1.5]{ApostolovCifarelli} satisfy (S1) and (S3) but not (S2). The K\"ahler flying wings of Chan, Conlon, and Lai, which also exist on $\C^2$ \cite[Theorem~A]{ChanConlonLai}, satisfy (S1) and (S2), with $b_2(M)=0$: their Ricci curvature is positive, so $f$ is strictly concave, and $f$ has a critical point. Thus, Theorems~\ref{thm:reduction} and~\ref{thm:structure} apply to them when $JX$ is periodic. However, (S3) fails at one end of their family, the product of two cigars. We will address such solitons elsewhere.

\subsection*{Organization}
The rest of the paper is organized as follows. Section~\ref{geo:preliminary} fixes conventions, recalls preliminaries, and introduces the reduced spaces. Section~\ref{sec:exactreduction} proves Theorem~\ref{thm:reduction} and extends it to shrinking and expanding solitons. Section~\ref{geo:holomorphic} proves Theorem~\ref{thm:structure} and describes the commuting holomorphic automorphisms. Sections~\ref{sec:scalar} and~\ref{sec:asymptotic-limits} prove Theorem~\ref{thm:geometry}. Section~\ref{sec:groups} proves Theorem~\ref{thm:symmetry} and Corollary~\ref{cor:allnondegenerate}, using Sections~\ref{sec:scalar} and~\ref{sec:asymptotic-limits} only through the $C^1$ rate \eqref{sym:base}. Finally, the appendices prove the uniform isoperimetric inequality and treat shrinking solitons on two-orbifolds.

\section{Preliminaries}\label{geo:preliminary}

In this section, we recall preliminary results and certain observations which will be used throughout the article. We use the positive K\"ahler form $\omega=g(J\cdot,\cdot)$, the Laplacian $\Delta=\operatorname{div}\nabla$, and the Hamiltonian convention $\iota_{J\nabla u}\omega=-du$. Our curvature convention is
\[
R(U,V)=[\nabla_U,\nabla_V]-\nabla_{[U,V]},\qquad
R(U,V,W,Z)=g(R(U,V)W,Z).
\]
Thus, the sectional curvature is $\sect(U,V)=R(U,V,V,U)$ for orthonormal $U,V$.

We put $d^cu=-du\circ J$, so that $dd^cu=2i\partial\bar\partial u$. For a unit vector $U$,
\begin{equation}\label{geo:ddbar}
i\partial\bar\partial u(U,JU)
=\tfrac12\{\Hess u(U,U)+\Hess u(JU,JU)\}.
\end{equation}

The standard identities of a GKRS of real dimension four are
\begin{align}
S+\Delta f&=4\lambda,\label{geo:trace}\\
\Ric(X,\cdot)&=\tfrac12dS,\label{geo:nablaS}\\
S+|X|^2-2\lambda f&=D,\label{geo:conservation}\\
\Delta S-\langle X,\nabla S\rangle&=2\lambda S-2|\Ric|^2.
\label{geo:LaplaceS}
\end{align}
The conservation law \eqref{geo:conservation}, with a constant $D$, is due to Hamilton \cite{Hamilton95}. Also, the gradient field of a complete soliton is complete \cite{Zhang}. Consequently, if $\lambda\ge0$, its self-similar Ricci flow is ancient, and $S\ge0$ by \cite[Corollary~2.5]{Chen}. The strong maximum principle applied to \eqref{geo:LaplaceS} then gives $S>0$ unless the metric is Ricci-flat.

We recall the following facts; see \cite[Lemma 2.2, Lemma 3.1, Corollary 3.2, Proposition 4.4]{TranToric}.

\begin{lemma}\label{geo:recall}
Let $(M,g,J,f)$ be a complete GKRS of real dimension four.
\begin{enumerate}[label=(\roman*)]
\item  $J\nabla f$ is a Killing vector field, and $\nabla f$ is an infinitesimal automorphism of $J$;
\item $f$ is a Morse--Bott function with even indices; each connected component of its critical set is a totally geodesic submanifold of even codimension; it is a complex submanifold, since it is a component of the fixed point set of the holomorphic isometries generated by $J\nabla f$;
\item if $f$ is proper, then each level set of $f$ is connected, and every local maximum or minimum of $f$ is a global one;
\item  for all vectors $U,V$,
\[
\Hess S(U,V)=2\lambda\Hess f(U,V)-2\Hess^2f(U,V)-2R(U,J\nabla f,V,J\nabla f),
\]
where $\Hess^2f(U,V)=g(\nabla_U\nabla f,\nabla_V\nabla f)$.
\end{enumerate}
\end{lemma}

Part (ii) goes back to T.~Frankel's work \cite{Frankel59}.

\begin{lemma}\label{geo:standing}
Let $(M,g,J,f)$ be a complete steady GKRS of real dimension four satisfying \emph{(S1)} and \emph{(S2)}. Then the following hold.
\begin{enumerate}[label=(\roman*)]
\item $S>0$ on $M$;
\item $f$ is bounded above and attains its maximum; moreover, $f(x)\to-\infty$ as $x\to\infty$;
\end{enumerate}
\end{lemma}
\begin{proof}
(i) If $g$ were Ricci-flat, then $X$ would be parallel, and non-zero since $f$ is proper. By the K\"ahler de Rham decomposition \cite[Chapter~IX, Theorem~8.1]{KN}, $M$ would split off a factor $\C$, and $g$ would be flat, contrary to (S1).

(ii) By (i) and \cite[Corollary~1.5]{MW}, $M$ has one end. Since $f$ is proper, it is bounded below or above. In the former case, it would attain a minimum, where $\Ric=-\Hess f\le0$, contrary to (i). The rest follows from properness.
\end{proof}

\begin{lemma}\label{geo:critset}
Let $(M,g,J,f)$ be a complete steady GKRS of real dimension four satisfying \emph{(S1)} and \emph{(S2)}. Then the following hold.
\begin{enumerate}[label=(\roman*)]
\item the set $E_0:=f^{-1}(\max f)$ is a connected component of $\Crit(f)$, and it is a point or a smooth compact connected complex curve; every other critical point of $f$ is isolated and non-degenerate of index two, and we call these points the \emph{saddles} of $f$;
\item $\Crit(f)=\{S=D\}$, and it is compact if and only if $b_2(M)<\infty$; this holds if $\limsup S<D$ at infinity, in particular under \emph{(S3)};
\item if $\Crit(f)$ is compact and $f$ has $\ell$ saddles, then $M$ is homotopy equivalent to $E_0$ with $\ell$ two-cells attached, $b_2(M)=\ell+\chi(E_0)-1$, and there is $c_\ast$ such that every $c\leq c_\ast$ is a regular value of $f$.
\end{enumerate}
\end{lemma}
\begin{proof}
(i) By Lemma~\ref{geo:recall}(ii) and~(iii) and Lemma~\ref{geo:standing}(ii), $f$ is Morse--Bott with even indices, it has no local minimum, its local maxima are global, and $f^{-1}(\max f)$ is connected. Since a critical curve has index zero or two, (i) follows.

(ii) and (iii) By \eqref{geo:conservation}, $\Crit(f)=\{S=D\}$. If $\limsup S<D$ at infinity, then $S<D$ outside a compact set, so this closed set is compact; as $D>0$, this applies under (S3). 

We use real homology. For a regular value $c$, the set $\{f\geq c\}$ is compact, and, by Morse--Bott theory for $-f$ \cite{Bott54}, it is homotopy equivalent to $E_0$ with one two-cell attached for each saddle in it. Hence, its homology vanishes in degrees three and four, and its second Betti number is at least $\chi(E_0)-1$ plus the number of these saddles. For $c'<c$, the pair $(\{f\geq c'\},\{f\geq c\})$ has homology only in degree two, so $H_2(\{f\geq c\})$ injects into $H_2(\{f\geq c'\})$ and, as $M$ is the union of these sets, into $H_2(M)$. 

Thus, if $\Crit(f)$ is not compact, then $f$ has infinitely many saddles, and $b_2(M)=\infty$. Conversely, if $\Crit(f)$ is compact, then $f$ has finitely many saddles, and we take $c_\ast$ below every critical value. For $c\leq c_\ast$, the flow of $\nabla f/|\nabla f|^2$ retracts $M$ onto $\{f\geq c\}$. The formula for $b_2(M)$ follows from $\chi(M)=\chi(E_0)+\ell$ and $b_1(M)=0$, by (S1).
\end{proof}

Additionally, the soliton equation trivializes the canonical bundle, by Bryant's canonical holomorphic volume form \cite{BryantGKRS}. The idea is that rescaling the Hermitian metric of $K_M$ by $e^f$ makes its Chern connection flat. This volume form fixes the weights of both soliton flows, which is used in Section~\ref{geo:holomorphic}. In Section~\ref{sec:groups}, it also gives a volume measure invariant under compact groups of automorphisms. A proof of the following is provided for completeness.

\begin{lemma}[The canonical volume form]\label{geo:canonical}
On a simply connected steady GKRS surface there is a nowhere vanishing holomorphic $(2,0)$-form $\Omega$ such that
\[
|\Omega|^2=e^{-f},\qquad
\lie_X\Omega=-\tfrac D2\Omega,\qquad
\lie_{JX}\Omega=-\tfrac{iD}2\Omega.
\]
Moreover, $K_M\cdot V=0$ for every compact irreducible curve $V$. A smooth compact curve of genus $\mathfrak g$ has $V^2=2\mathfrak g-2$; in particular, $M$ has no $(-1)$-curve.
\end{lemma}
\begin{proof}
Bryant writes the steady equation as $\Ric=\Hess(-f)$. By \cite[Theorem~1 and (2.15)]{BryantGKRS}, there is a nowhere vanishing holomorphic $(2,0)$-form $\Omega$, unique up to a constant factor, such that $\Omega\wedge\bar\Omega$ is a constant multiple of $e^{-f}dV$. We scale it so that $|\Omega|^2=e^{-f}$.

Let $Z$ be the $(1,0)$-part of $-X$. By \cite[Proposition~4, (2.21) and Remark~3]{BryantGKRS}, $\lie_Z\Omega$ is a real constant multiple of $\Omega$, and the constant is $\tfrac12(S+|\nabla f|^2)=\tfrac D2$. Since $\Omega$ is a closed $(2,0)$-form, $\lie_{\bar Z}\Omega=0$. The identities $-X=Z+\bar Z$ and $-JX=i(Z-\bar Z)$ now give the two Lie derivatives.

Finally, triviality of $K_M$ gives $K_M\cdot V=0$. Let $V$ be a smooth compact curve of genus $\mathfrak g$. Contraction with $\Omega$ gives a nondegenerate pairing between $TV$ and the normal bundle $N_V=TM|_V/TV$, so $N_V\cong K_V$. Hence, $V^2=\deg N_V=2\mathfrak g-2$, which is the adjunction formula \cite{BHPV}. As $V^2$ is even, $M$ has no $(-1)$-curve.
\end{proof}

\subsection{Orbifolds and Seifert fibrations}\label{geo:orbifolds}
The main reference is \cite{Scott}. Let $\mathcal S$ be a compact connected orientable two-dimensional orbifold with only $n$ cone points. Its underlying surface $|\mathcal S|$ is a closed surface of genus $\mathfrak g$, with $n$ points $x_i$ marked by orders $\alpha_i\geq 2$. Near $x_i$, $\mathcal S$ is modeled on $\C/\Z_{\alpha_i}$. Its orbifold Euler characteristic is
\begin{equation}\label{geo:chi}
\chi(\mathcal S)=2-2\mathfrak g-\sum_{i=1}^n\Big(1-\frac1{\alpha_i}\Big).
\end{equation}
For any orbifold Riemannian metric, the Gauss--Bonnet formula $\int_{\mathcal S} K\,dA=2\pi\chi(\mathcal S)$ holds \cite{Satake}. The orbifolds with $\chi(\mathcal S)\ge0$ can be read off from \eqref{geo:chi}. Those of genus zero are listed in Table~\ref{tab:bases}, and Figure~\ref{fig:examples} shows four of them. For positive genus, the only one is a smooth torus. A sphere with two cone points is called a \emph{football}, and a sphere with one a \emph{teardrop}.

An orbifold metric is \emph{flat} if $K=0$ in orbifold charts, that is, if it is locally Euclidean away from the cone points and a Euclidean cone of angle $2\pi/\alpha_i$ near $x_i$. By the Gauss--Bonnet formula, this requires $\chi(\mathcal S)=0$. The four flat bases in Table~\ref{tab:bases} are the quotients $E'/\Z_k$ of a flat torus $E'=\C/\Lambda$, where $k=\max_i\alpha_i\in\{2,3,4,6\}$, and $\Z_k$ acts by a rotation $u\mapsto e^{2\pi i/k}u$ preserving $\Lambda$ \cite[Section~1 and Theorems~2.3--2.4]{Scott}. The flat metric $|du|^2$ is invariant under the rotation, so it descends to a flat orbifold metric. In the cylindrical case, $E'$ is a fiber of the map $h$ of Theorem~\ref{thm:structure}(E); see Step~5 of the proof of Proposition~\ref{geo:cylindrical}.

The following facts about symmetries of two-orbifolds are standard. Part~(i) follows from S.~Kobayashi's theorem that the zero set of a Killing field has the Euler characteristic of the manifold \cite{Kobayashi58}, applied on $|\mathcal S|$; see also \cite{LermanTolman97}. Parts~(ii) and~(iii) are about M\"obius maps. A proof is provided for completeness.

\begin{lemma}\label{geo:spheres} Let $\mathcal S$ be as above
\begin{enumerate}[label=(\roman*)]
\item If a non-trivial circle acts on $\mathcal S$ by orbifold diffeomorphisms, then it fixes every cone point and has exactly $\chi(|\mathcal S|)\le2$ fixed points; in particular, $n\le2$.
\item Suppose that $|\mathcal S|$ is $\PP^1$. Then, a holomorphic vector field on $\mathcal S$ is a holomorphic vector field on $\PP^1$ which vanishes at every cone point; in particular, it is zero if $n\ge3$.
\item In (ii), the identity component of the group of orbifold biholomorphisms of $\mathcal S$ fixes every cone point. After a M\"obius change of coordinate, it is $PGL(2,\C)$ ($n=0$), the affine group of $\C$ ($n=1$), the group $\C^*$ of scalings ($n=2$), or trivial ($n\ge3$). Thus, if $n\ge3$, the whole group is finite.
\end{enumerate}
\end{lemma}
\begin{proof}
Near a cone point of order $\alpha$, let $z$ be an orbifold chart, so that $w=z^\alpha$ is a coordinate of the underlying surface $|\mathcal S|$.

(i) We average an orbifold metric over the circle. Then, near a fixed point, the circle acts by rotations. The finite set of cone points is invariant, so the connected circle fixes each of them, and at a cone point it also acts by rotations in $w$. Therefore, the generator is a smooth vector field on $|\mathcal S|$ whose zeros are isolated; by the Poincar\'e--Hopf theorem, their number is $\chi(|\mathcal S|)\le2$.

(ii) An invariant field $a(z)\partial_z$ satisfies $a(\varepsilon z)=\varepsilon a(z)$ for $\varepsilon^\alpha=1$. Hence, $a(z)=z\,b(z^\alpha)$, and $a(z)\partial_z=\alpha w\,b(w)\partial_w$ is holomorphic and vanishes at $w=0$. Moreover, a non-zero holomorphic vector field on $\PP^1$ has at most two zeros, since $T \PP^1$ has degree two.

(iii) The identity component acts on the finite set of cone points through a connected group, so it fixes each of them. Conversely, a M\"obius map fixing every cone point is an orbifold biholomorphism. Indeed, if it is $w\mapsto w\,u(w)$ near a cone point, with $u(0)\ne0$, then $z\mapsto z\,u(z^\alpha)^{1/\alpha}$ is an equivariant lift. For $n\le2$, the M\"obius maps fixing the $n$ cone points form the listed connected groups. A M\"obius map fixing three points is the identity. If $n\ge3$, every biholomorphism permutes the cone points and is determined by the images of three of them.
\end{proof}

Next, we turn to Seifert fibrations. Let a circle act locally freely on a closed orientable three-manifold $P$. Then $P\to\mathcal S=P/S^1$ is a Seifert fibration over a two-dimensional orbifold, with a rational Euler number \cite[Section 3]{Scott}. If $\chi(\mathcal S)>0$ and the Euler number is non-zero, then $P$ has the geometry of $S^3$, so $\pi_1(P)$ is finite \cite[Theorem 5.3]{Scott}.

Let $L\to\mathcal S$ be an orbifold line bundle over $\mathcal S$. It has a rational degree $\deg L$. If $|\cdot|$ is a Hermitian metric on $L$ and $\varsigma$ is a local holomorphic frame, then the form $\Theta:=i\partial\bar\partial\log|\varsigma|^2$ does not depend on $\varsigma$, and
\begin{equation}\label{geo:chernweil}
\deg L=-\frac1{2\pi}\int_{\mathcal S}\Theta .
\end{equation}
The unit circle bundle of $L$ is a Seifert fibration over $\mathcal S$ with Euler number $\pm\deg L$ \cite[Section~3]{Scott}.

Intuitively, $\deg L$ counts the zeros of a section. Precisely, if $\varsigma$ is a non-zero meromorphic section of $L$, then $\deg L$ is the number of zeros of $\varsigma$ minus the number of its poles, counted with multiplicity. At a cone point of order $\alpha$, the multiplicity is measured in an orbifold chart and divided by $\alpha$, so the degree is rational. Geometrically, in the total space of $L$, $\deg L$ is the self-intersection number of the zero section, which can be contracted to a point if $\deg L<0$.

\subsection{The complexified action and the reduced spaces}\label{geo:reducedspaces}

Throughout, $(M,g,J,f)$ is a complete GKRS surface, with any $\lambda$ and $f$ proper, and $J\nabla f$ generates an effective circle action $S^1=\R/T\Z$, where $T>0$ is the period. By Lemma~\ref{geo:recall}(i), the fields $X$ and $JX$ commute, $X$ is real holomorphic, and $JX$ is a holomorphic Killing field. Both fields are complete: $X$ by \cite{Zhang}, and $JX$ since it is Killing on a complete manifold. For $\zeta=e^{s+i\theta}\in\C^\ast$, let
\begin{equation}\label{geo:lambda}
\Psi(\zeta):=\Phi^X_{Ts/2\pi}\circ\Phi^{JX}_{T\theta/2\pi},
\end{equation}
where $\Phi^V_\tau$ denotes the flow of a vector field $V$ at time $\tau$. This map is well-defined, since $\Phi^{JX}_T=\id$, and is an action of $\C^\ast$, since the two flows commute.

The action is linear near a critical point, and, for $\lambda=0$, its integer weights have a fixed sum. 

\begin{lemma}\label{geo:Cstar}
The map $\Psi$ is an effective holomorphic $\C^*$-action, with fixed set $\Crit(f)$, and
\[
\partial_s f(\Psi(e^{s+i\theta})x)
=\frac T{2\pi}|X|^2(\Psi(e^{s+i\theta})x).
\]
At a critical point $o$, there are holomorphic coordinates $(u,v)$ on an invariant polydisc and integer weights $a,b$ such that:
\begin{enumerate}
\item $\Psi(e^{i\theta})(u,v)=(e^{-ia\theta}u,e^{-ib\theta}v)$, and the real flow is locally $(e^{-as}u,e^{-bs}v)$;
\item $\Hess f(o)$ has eigenvalues $-2\pi a/T,-2\pi b/T$, each twice, on the coordinate axes;
\item if $\lambda=0$, then $a+b=N:=DT/(4\pi)$.
\end{enumerate}
\end{lemma}
\begin{proof}
The commuting flows in \eqref{geo:lambda} satisfy $\partial_\theta\Psi=J\partial_s\Psi$, so the action is holomorphic. The displayed monotonicity formula identifies its fixed set. It also forces the real part of any ineffective parameter to vanish. Then effectiveness of the original circle gives effectiveness of $\Psi$.

Bochner's holomorphic linearization \cite{Bochner} diagonalizes the circle by its two characters and, as $X=-J(JX)$, gives the stated real flow. This proves (i). At a zero of $X$, its derivative is $\Hess f$, which proves (ii). Finally, for (iii), if $\lambda=0$, then \eqref{geo:trace} and \eqref{geo:conservation} give
\[
\Delta f(o)=-D=-4\pi(a+b)/T.
\]
\end{proof}

We now describe the orbits of $\Psi$ through a regular level set. Let $c$ be a regular value of $f$, and let $P_c:=f^{-1}(c)$. It is compact, and $J\nabla f\neq0$ there. Hence, $S^1$ acts locally freely on $P_c$. The quotient $M_c:=P_c/S^1$, the reduced space, is then a compact two-dimensional orbifold, and $\pr:P_c\to M_c$ is a Seifert fibration. Let $\U_c:=\Psi(\C^\ast)P_c$ be the union of the orbits through $P_c$.

\begin{lemma}\label{geo:bundle}
The set $\U_c$ is open, and each orbit in $\U_c$ meets $P_c$ in exactly one $S^1$-orbit. The stabilizer of each point of $\U_c$ is a finite subgroup of $S^1$. Consequently, $M_c$ is the complex orbifold $\U_c/\C^\ast$, and $\U_c$ is biholomorphic to the punctured total space $L_c^\times$ of a holomorphic orbifold line bundle $L_c\to M_c$. Under this identification, $\Psi(\zeta)$ is multiplication by $\zeta^{-1}$.
\end{lemma}

\begin{proof}
Let $x\in P_c$. By Lemma \ref{geo:Cstar}, $f(\Psi(e^s)x)$ is strictly increasing in $s$, while $\Psi(e^{i\theta})$ preserves $f$. Thus, the orbit of $x$ meets $P_c$ exactly in the $S^1$-orbit of $x$. Consequently, the map
\[
\R\times P_c\to M,\qquad (s,x)\mapsto\Psi(e^s)x,
\]
is injective. It is a local diffeomorphism, since $X$ is transverse to $P_c$ and each $\Psi(e^s)$ is a diffeomorphism. Its image is $\U_c$, since $\Psi(S^1)$ preserves $P_c$. Hence, $\U_c$ is open and diffeomorphic to $\R\times P_c$, and $\U_c/\C^\ast=P_c/S^1=M_c$.

If $\Psi(\zeta)$ fixes a point of $\U_c$, then $|\zeta|=1$ by the monotonicity. Since the action is abelian and $S^1$ acts locally freely on $P_c$, the stabilizer is finite. Therefore, $\U_c\to M_c$ is a holomorphic principal $\C^\ast$-orbibundle, and $L_c$ is the associated orbifold line bundle.
\end{proof}

Next, we define the reduced metrics. At a point of $P_c$, let $\nu:=\nabla f/|\nabla f|$, and let $H$ be the orthogonal complement of $\mathrm{span}\{\nu,J\nu\}$. The reduced metric $g_c$ on $M_c$ is defined by requiring that $\pr_\ast:H\to TM_c$ be an isometry. It follows $\pr_\ast:H\to TM_c$ is complex linear for the complex structure of $M_c=\U_c/\C^\ast$ in Lemma~\ref{geo:bundle}. Hence, $g_c$ is a K\"{a}hler orbifold metric. Its K\"ahler form is the reduced symplectic form of the circle action, because $\omega(J\nabla f,\eta)=0$ for $\eta\in H$. We write
\[
F:=|\nabla f|^2=D+2\lambda f-S,\qquad \xi:=J\nabla f.
\]

For a unit vector $\eta\in H$, we put
\[
\rho_h:=\Ric(\eta,\eta) \text { and } \rho_\nu:=\Ric(\nu,\nu).
\]
Since $\Ric$ is $J$-invariant, $\rho_h$ and $\rho_\nu$ do not depend on choices, and
\begin{equation}\label{geo:traceS}
S=2\rho_\nu+2\rho_h .
\end{equation}
Let $\gamma$ denote the component of $\Ric(\nu)$ in $H$: $\Ric(\nu)=\rho_\nu\nu+\gamma$. And we obtain
\begin{equation}\label{geo:normRc}
|\Ric|^2=2\rho_\nu^2+2\rho_h^2+4|\gamma|^2 .
\end{equation}
Finally, by Lemma~\ref{geo:recall}(i), the flow of $J\nabla f$ consists of isometries preserving $f$. Hence, the functions $S$, $F$, $\rho_h$, $\rho_\nu$, and $|\gamma|$ are $S^1$-invariant and descend to $M_c$.

\subsection{Tools for the symmetry argument}\label{geo:tools}

We collect facts for the symmetry argument of Section~\ref{sec:groups}. We begin with the isometry group.

\begin{lemma}\label{geo:isom}
Let $(M,g,J,f)$ satisfy \emph{(S1)} and \emph{(S2)}. Then the following hold.
\begin{enumerate}[label=(\roman*)]
\item every isometry $\psi$ of $g$ satisfies $f\circ\psi=f$;
\item $\Isom(M,g)$ is compact;
\item every element of $\Isom_0(M,g)$ is holomorphic and commutes with $X=\nabla f$; thus, $\Isom_0(M,g)\subset\Aut_0(M,J,X)$;
\item the closure of the flow of $J\nabla f$ is a torus contained in $\Isom_0(M,g)$;
\item if $\Isom_0(M,g)$ contains a two-torus, then $(T')$ holds.
\end{enumerate}
\end{lemma}

\begin{proof}
	(i) For an isometry $\psi$, the soliton equation gives $\Hess u=0$ for $u:=f\circ\psi-f$; compare \cite[Section~2]{PetersenWylie09}. If $\nabla u\neq0$, then $\nabla u$ is parallel, so $\Ric(\nabla u,\cdot)=0$ and $d\langle\nabla f,\nabla u\rangle=-\Ric(\nabla u,\cdot)=0$. Along an integral curve of $\nabla u$, on which $u$ is unbounded, $f$ is then affine, which contradicts Lemma~\ref{geo:standing}(ii). Hence, $u$ is constant, and it vanishes since both functions have the same maximum.

(ii) By (i), every orbit lies in a compact level set of $f$, so (ii) follows from the Arzel\`a--Ascoli and Myers--Steenrod theorems \cite{MyersSteenrod}.

(iii) If $(M,g)$ is irreducible, every element of $\Isom_0(M,g)$ preserves $J$ by \cite[proof of Theorem~1.2]{TranLarge}, based on a theorem of A.~Lichnerowicz, since $\Ric\neq0$. Otherwise, $(M,g)$ is reducible. By an argument as in (i), $(M,g)$ has no flat de Rham factor, so it is a product of two complete Riemann surfaces \cite[Chapter~IX, Theorem~8.1]{KN}. Thus, $\Isom_0(M,g)$ is the product of their identity components \cite[Theorem~VI.3.5]{KNI}, which preserve the complex structures of the factors, and hence $J$. With (i), this gives (iii).  

(iv) and (v) are immediate: the closure of the flow of $JX$ is a compact connected abelian group; an isometric two-torus preserves $f$, $S$, and $\omega$, with Hamiltonian generators by (S1).
\end{proof}

Next, we turn to drift-harmonic functions. For a function $f$ on a Riemannian manifold $(W,g)$, we write $\Delta_f=\Delta-\nabla f\cdot\nabla$ for the drift Laplacian. The following is based on \cite{Brighton, ChengYau75}.

\begin{lemma}\label{sym:liouville}
Let $(W^n,g)$ be connected and complete, with $\Ric+\Hess f\ge0$. If $\Delta_fu=0$ and
\[
\sup_{B(o,R)}|u|=o(R^{1/2}),
\]
then $u$ is constant. In particular, this holds for logarithmic growth.
\end{lemma}
\begin{proof}
If $W$ is compact, the maximum principle gives the result. For a non-compact $W$, fix a point $o$ and let $\mu_R=\sup_{B(o,2R)}|u|$. Then $u_R:=u+2\mu_R+1$ is positive and $\Delta_f$-harmonic on $B(o,2R)$. Since $\Ric+\Hess f\ge0$, Brighton's gradient estimate \cite[Theorem~2]{Brighton} needs no bound on $f$ or $\nabla f$. We apply it to $u_R$, whose supremum on $B(o,2R)$ is at most $3\mu_R+1$, and obtain
\begin{equation}\label{sym:gradient}
\sup_{B(o,R)}|\nabla u|
\le C_oR^{-1/2}(3\mu_R+1),\qquad R\ge1,
\end{equation}
where $C_o$ depends only on $n$ and on the weighted Laplacian of the distance function on the unit sphere about $o$. The assumed growth makes the right side tend to zero. Since every fixed point eventually lies in $B(o,R)$, we obtain $\nabla u=0$. The result then follows.
\end{proof}

We then bound the dimension of Hamiltonian tori; see \cite[Theorem~1.5.3]{CannasdaSilva03}.

\begin{lemma}[The torus dimension bound]\label{geo:torusrank}
An effective Hamiltonian torus on a connected symplectic four-manifold has dimension at most two. Consequently, two commuting Hamiltonian tori, one of dimension two, have product image equal to that two-torus.
\end{lemma}

Finally, the direct symmetry argument will average K\"ahler forms. Their difference is exact, and the crepant resolution provides a global potential for it. Recall that, in case (P) of Theorem~\ref{thm:structure}, $M$ is the minimal resolution of $\C^2/G$. The following is a special case of \cite{ConlonDeruelle}.

\begin{lemma}\label{as:ddbar}
For the resolution $\Pi:M\to\C^2/G$, every exact real $(1,1)$-form on $M$ is $i\partial\bar\partial\phi$ for a real smooth function $\phi$.
\end{lemma}
\begin{proof}
The map $\Pi$ is a resolution of the affine surface $\C^2/G$, whose singular point is isolated and normal. By Lemma~\ref{geo:canonical}, $K_M$ is trivial. Hence, $\Pi$ is a crepant resolution, and the canonical bundle of $\C^2/G$ is trivial off the singular point. Therefore, the assertion follows from \cite[Lemmas~2.10 and~2.11]{ConlonDeruelle}, which hold in every complex dimension $n\ge2$.
\end{proof}

\section{The exact reduction}\label{sec:exactreduction}

In this section, we prove Theorem~\ref{thm:reduction}. Throughout, the setting of Subsection~\ref{geo:reducedspaces} is in force, and $I$ is an open interval of regular values of $f$. The field $\nabla f/F$ satisfies $(\nabla f/F)(f)=1$, so its flow $\Phi_s:=\Phi^{\nabla f/F}_s$ maps $P_c$ to $P_{c+s}$ whenever $c,c+s\in I$. Since $[\nabla f,\xi]=0$ and $\xi(F)=0$, this flow commutes with the circle action. Hence, $\Phi_s$ induces an orbifold diffeomorphism $M_c\to M_{c+s}$. Using these maps, we regard $\{g_c\}_{c\in I}$ as a family of metrics on a fixed orbifold, and we write $\partial_cg_c$ for the derivative of the pulled-back metrics.

\begin{proposition}\label{geo:variation}
In the above identification,
\[
\frac{\partial}{\partial c}g_c=-\frac{2(\rho_h-\lambda)}{F}\,g_c .
\]
\end{proposition}

\begin{proof}
Let $v$ be a tangent vector of $M_c$, and let $\eta\in H$ be a horizontal lift. Since $\Phi_s$ maps $P_c$ to $P_{c+s}$, the vector $d\Phi_s\eta$ is tangent to $P_{c+s}$, and it projects to the image of $v$ in $M_{c+s}$. By the definition of $g_{c+s}$, the squared norm of this image is that of the horizontal part of $d\Phi_s\eta$, namely
\[
|d\Phi_s\eta|^2-F^{-1}\langle d\Phi_s\eta,\xi\rangle^2 .
\]
The second term vanishes to second order at $s=0$, since $\langle\eta,\xi\rangle=0$, so it does not contribute to the first derivative. The derivative of the first term at $s=0$ is $(\lie_{X/F}g)(\eta,\eta)$, by the definition of the Lie derivative. Since $X$ is orthogonal to $H$, the terms of $\lie_{X/F}g$ containing derivatives of $F^{-1}$ vanish on $H$. Then the soliton equation and the $J$-invariance of $\Ric$ give
\[
(\lie_{X/F}g)|_H=F^{-1}(\lie_Xg)|_H
=-2F^{-1}(\Ric-\lambda g)|_H=-2(\rho_h-\lambda)F^{-1}g|_H.
\]
Since $c$ is arbitrary and $\Phi_{s+s'}=\Phi_s\circ\Phi_{s'}$, this proves the variation formula. It also shows that the conformal structure of the reduced metrics is fixed.
\end{proof}

Since $M_c$ is two-dimensional, Proposition~\ref{geo:variation} also gives $\partial_c\,dA_c=-(2(\rho_h-\lambda)/F)\,dA_c$ for the area forms. Both formulas involve the ambient quantity $\rho_h$. To compare them with the Ricci flow of the reduced metrics, it remains to express $\rho_h$ through the Gauss curvature of $g_c$. It is done by combining the Gauss equation for $P_c$, O'Neill's formula for $P_c\to M_c$, and $\Delta \log F$ on $M_c$.

Let $\BR:=\rho_\nu-\sect(\nu,J\nu)$. By the $J$-invariance of the curvature, for a unit $\eta\in H$,
\[\BR=\sect(\nu,\eta)+\sect(\nu,J\eta)=\sect(\eta,\nu)+\sect(\eta,J\nu).\]
Expanding $\Ric(\eta,\eta)$ in the frame $\{\nu,J\nu,\eta,J\eta\}$ gives
\begin{equation}\label{geo:rhoh}
\rho_h=\sect(\eta,J\eta)+\BR .
\end{equation}

\begin{lemma}\label{geo:laplacelogF}
At every point of $M_c$,
\[
\Delta_{g_c}\log F=-2\BR+\frac{4(\rho_h-\lambda)(\rho_h-\rho_\nu)}{F}.
\]
\end{lemma}

\begin{proof}
For an invariant function $u$, the hypersurface and submersion formulas give
\[
\Delta_{g_c}u=\Delta u-\Hess u(\nu,\nu)-\mathrm H\nu u
-\tfrac12\langle\nabla^{P_c}\log F,\nabla^{P_c}u\rangle .
\]
Here, by \eqref{geo:trace}--\eqref{geo:conservation}, the mean curvature of $P_c$ is $\mathrm H=\operatorname{div}\nu=(3\lambda+\rho_\nu-S)/\sqrt F$, and the last term accounts for the length $T\sqrt F$ of the fibers. We apply this to $u=\log F$. By \eqref{geo:nablaS} and \eqref{geo:conservation},
\[\nabla\log F=2((\lambda-\rho_\nu)\nu-\gamma)/\sqrt F.\] 
By Lemma~\ref{geo:recall}(iv),
\[
\Hess S(\nu,\nu)=2\rho_\nu(\lambda-\rho_\nu)-2|\gamma|^2+2F\sect(\nu,J\nu).
\]
With \eqref{geo:LaplaceS}, \eqref{geo:traceS}, and \eqref{geo:normRc}, the four terms are
\begin{align*}
\Delta\log F&=\frac{4(\rho_h-\lambda)^2+4|\gamma|^2}{F}-2\rho_\nu, &
\Hess\log F(\nu,\nu)&=\frac{2|\gamma|^2-2(\rho_\nu-\lambda)^2}{F}-2\sect(\nu,J\nu),\\
\mathrm H\nu\log F&=\frac{2(\rho_\nu-\lambda)(\rho_\nu+2\rho_h-3\lambda)}F, &
\tfrac12|\nabla^{P_c}\log F|^2&=\frac{2|\gamma|^2}F.
\end{align*}
When the last three are subtracted from $\Delta\log F$, the $|\gamma|^2$ terms cancel, and the claim follows on free orbits. By continuity, it holds at every point of the orbifold.
\end{proof}

We are now ready to derive the curvature identity behind Theorem~\ref{thm:reduction}.

\begin{proposition}\label{geo:curvid}
Let $x\in P_c$, and let $\eta\in H_x$ be a unit vector. Then the following hold at $\pr(x)$:
\begin{enumerate}[label=(\roman*)]
\item $K_c=\sect(\eta,J\eta)+4(\rho_h-\lambda)^2/F$;
\item $2K_c=2\lambda+2\phi(c)(\rho_h-\lambda)/F+\Delta_{g_c}\log F$, where $\phi(c):=D+2\lambda(c-2)$.
\end{enumerate}
\end{proposition}

\begin{proof}
(i) There are two corrections to the ambient sectional curvature $\sect(\eta,J\eta)$: one from the level set, and one from the circle quotient. First, the second fundamental form of $P_c$, restricted to $H$, is $\Hess f|_H/\sqrt F=-(\rho_h-\lambda)g/\sqrt F$, so the Gauss equation adds $(\rho_h-\lambda)^2/F$. Second, for horizontal extensions $E_1,E_2$ of $\eta,J\eta$,
\[
\langle[E_1,E_2],\xi\rangle
=-2\langle\nabla_\eta\xi,J\eta\rangle=-2\Hess f(\eta,\eta)
=2(\rho_h-\lambda),
\]
so O'Neill's formula \cite[Corollary~1]{ONeill} adds $\tfrac34|[E_1,E_2]^{\mathcal V}|^2=3(\rho_h-\lambda)^2/F$. The two corrections prove (i) on free orbits, and the formula extends continuously across cone points.

(ii) By (i), \eqref{geo:rhoh}, \eqref{geo:conservation}, and \eqref{geo:traceS},
\[
2K_c=2\rho_h-2\BR+8(\rho_h-\lambda)^2/F,
\qquad \phi(c)=F+2\rho_\nu+2\rho_h-4\lambda
\]
on $M_c$. Substituting these and Lemma~\ref{geo:laplacelogF} into the right side of (ii) proves it.
\end{proof}

\subsection{The steady case}\label{geo:steady}

Here, $\lambda=0$.

\begin{proof}[Proof of Theorem~\ref{thm:reduction}]
The identifications in (i) are biholomorphic, since they preserve the orientation and, by Proposition~\ref{geo:variation}, the conformal structure. The equation in (i) follows from Propositions~\ref{geo:variation} and~\ref{geo:curvid}(ii), since $\Ric(g_c)=K_cg_c$ and $F=D-S$. For (ii), we first prove the area law. We take the trace of (i) and integrate over the reduced space. The Gauss--Bonnet formula then gives
\[
D\frac{d}{dc}\Area(g_c)
=-\int_{M_c}(2K_c-\Delta_{g_c}\log F)\,dA_c=-4\pi\chi.
\]
Integrating in the level variable gives the area law. Next, we obtain the mass law without another curvature computation. Using $\partial_cF=-2\rho_\nu$, Proposition~\ref{geo:variation}, and \eqref{geo:traceS}, we find
\begin{equation}\label{geo:ellipticS}
\partial_c(F\,dA_c)=-S\,dA_c.
\end{equation}
Let $y(c)=\int_{M_c}S\,dA_c$. Integrating this identity over the reduced space gives $y'-y=D\Area'(g_c)=-4\pi\chi$. Solving this linear equation proves the mass law.
\end{proof}

We now turn to the geometry at infinity.

\begin{corollary}\label{cor:ends}
Let $(M,g,J,f)$ satisfy \emph{(S1)} and \emph{(S2)}, and suppose that $b_2(M)<\infty$ and that $J\nabla f$ generates an effective circle action of period $T$. Then $\chi=\chi(\Sigma)\geq 0$, and the following hold.
\begin{enumerate}[label=(\roman*)]
\item $\Sigma$ is one of the orbifolds listed in Table~\ref{tab:bases}, or a torus without cone points;
\item if $\chi=0$, then $\Area(M_c,g_c)$ is constant for $c$ below the critical values, and $\int_{M_c}S\,dA_c=Q_0\,e^{c}$ with $Q_0>0$.
\end{enumerate}
\end{corollary}

\begin{proof}
By Lemma~\ref{geo:critset}(ii) and~(iii), every $c<c_\ast$ is a regular value. Theorem~\ref{thm:reduction} applies to the interval $(-\infty,c_\ast)$.

(i) By Lemma~\ref{geo:standing}(i), $S>0$. Thus, $4\pi\chi+Q_0e^c=\int_{M_c}S\,dA_c>0$ for every $c<c_\ast$. Letting $c\to-\infty$ gives $\chi\geq0$. Then (i) follows from \eqref{geo:chi}, as noted in Subsection~\ref{geo:orbifolds}.

(ii) If $\chi=0$, then the area is constant, and $0<\int_{M_c}S\,dA_c=Q_0e^{c}$. Thus, $Q_0>0$.
\end{proof}

\subsection{Shrinking and expanding solitons}\label{geo:otherlambda}

In this subsection, $\lambda\neq0$. 
\begin{proposition}\label{geo:lambdareduction}
Let $\chi=\chi(M_c)$, $c\in I$. Then the following hold:
\begin{enumerate}[label=(\roman*)]
\item $\phi(c)\,\partial_cg_c=-2\Ric(g_c)+2\lambda g_c +\big(\Delta_{g_c}\log F\big)\,g_c$;
\item $\Area(M_c,g_c)$ is affine in $c$, with slope $b$, and there is a constant $Q_0$ such that
\[
2\lambda\Area(M_c,g_c)=4\pi\chi+b\,\phi(c),\qquad
\int_{M_c}S\,dA_c=4\pi\chi-4\lambda b+Q_0e^{c}.
\]
\end{enumerate}
\end{proposition}

\begin{proof}
We follow the proof of Theorem~\ref{thm:reduction}. First, (i) follows from Propositions~\ref{geo:variation} and~\ref{geo:curvid}(ii). Let $a(c)=\Area(M_c,g_c)$ and $y(c)=\int_{M_c}S\,dA_c$. The trace of (i) and the Gauss--Bonnet formula give $\phi a'=2\lambda a-4\pi\chi$. Since $\phi'=2\lambda$, differentiation gives $\phi a''=0$. As $\lambda\neq0$, $\phi$ has at most one zero, so $a''=0$, and the first identity follows. Next, $\partial_cF=2\Hess f(\nu,\nu)=2(\lambda-\rho_\nu)$ and Proposition~\ref{geo:variation} give $\partial_c(F\,dA_c)=(4\lambda-S)\,dA_c$. Since $F=\phi(c)+4\lambda-S$ on $M_c$, by \eqref{geo:conservation}, integration gives $y'-y=(\phi+4\lambda)a'-2\lambda a=4\lambda b-4\pi\chi$. Solving this linear equation proves the second identity.
\end{proof}

\begin{corollary}\label{geo:shrinkingends}
Let $\lambda>0$, suppose that $g$ is not Ricci-flat and that $S$ is bounded, and let $\Sigma$ be the reduced orbifold of the levels above all critical values of $f$. Then, for every $c$ above the critical values, $\int_{M_c}S\,dA_c=4\pi\chi(\Sigma)-4\lambda\Area'(c)$, $\chi(\Sigma)>0$, and $0\le\lambda\Area'(c)<\pi\chi(\Sigma)$.
\end{corollary}

\begin{proof}[Sketch of proof]
Since $|\nabla f|^2=D+2\lambda f-S$, the critical set is compact. Moreover, $S>0$, by \cite[Corollary~2.5]{Chen} and the strong maximum principle. On $M_c$, $0<S\le D+2\lambda c$, and the area is affine, so the mass law forces $Q_0=0$. Then the slope $b$ is non-negative, and $4\pi\chi(\Sigma)=\int_{M_c}S\,dA_c+4\lambda b>4\lambda b\ge0$.
\end{proof}

The upper bound is sharp: on the flat soliton of $\C^2$, the reduced spaces are round spheres of area $2\pi c/\lambda$, so $\lambda\Area'=\pi\chi(\Sigma)$. In contrast with Corollary~\ref{cor:ends}, a shrinking surface has no end with $\chi(\Sigma)=0$. For the simply connected non-compact shrinking surfaces of \cite{CDS,CCD,BCCD,LiWang}, $J\nabla f$ is periodic, and $\Sigma=\PP^1$ on $\C^2$, on $\mathrm{Bl}_0\C^2$ \cite{FIK}, and on $\C\times\PP^1$. On the blow-up of $\C\times\PP^1$ at a point \cite{BCCD}, the symmetry of the fan and the weighted volume functional of Tian and Zhu \cite[Section~1]{CifarelliToric} show that $J\nabla f$ generates the circle with weights $(2,1)$. Then $\Sigma=S^2(2,2)$, $\Area'=0$ on the end, and $\int_\Sigma S\,dA_c=4\pi$.

\section{Complex structure and soliton field}\label{geo:holomorphic}

In this section, we prove Theorem \ref{thm:structure}. The flows of $X=\nabla f$ and $JX$ combine into the holomorphic action \eqref{geo:lambda} of $\C^\ast$. In Subsection~\ref{geo:degreesection}, we compute the degree of its orbit line bundle, introduced in Lemma~\ref{geo:bundle}, and describe the exceptional set. In Subsection~\ref{sec:classification}, we treat the paraboloidal and cylindrical cases and prove Theorem~\ref{thm:structure}. In Subsection~\ref{sec:holgroups}, we describe the commuting holomorphic automorphisms and lift the automorphisms of the base.

\subsection{The degree and the exceptional set}\label{geo:degreesection}
Here, $\lambda=0$ and we resume the setting of Subsection~\ref{geo:reducedspaces}.
\begin{lemma}\label{geo:degree}
Let $c$ be a regular value of $f$, and let $\chi=\chi(M_c)$. Then
\[
\deg L_c=-\frac{4\pi\chi}{DT}.
\]
Moreover, the Seifert fibration $P_c\to M_c$ has rational Euler number of absolute value $4\pi|\chi|/(DT)$.
\end{lemma}

\begin{proof}
We define $\sigma$ on $\U_c$ by $\sigma(\Psi(e^{s+i\vartheta})y)=Ts/(2\pi)$ for $y\in P_c$; $\sigma(x)$ is the time the flow of $X$ takes to reach $x$ from the level set $P_c$. Then $X\sigma=1$, and $e^{-2\pi\sigma/T}$ is a Hermitian norm on $L_c$ with unit circle $P_c$. Let $\varpi:=\xi^\flat/F$ be the connection form on $P_c$ with $\varpi(\xi)=1$. Recall that the action on $L_c$ is the inverse fiber multiplication. Thus, the Chern--Weil formula reads, with $d\varpi$ the descended curvature form,
\[
\deg L_c=\frac1T\int_{M_c}d\varpi.
\]
For a horizontal unit vector $\eta$, we compute
\[
d\varpi(\eta,J\eta)=\frac2F\langle\nabla_\eta\xi,J\eta\rangle
=-\frac{2\rho_h}F.
\]

By the area law, $\int 2\rho_hF^{-1}dA_c=4\pi\chi/D$, which proves the degree formula. Finally, the absolute value of the Seifert Euler number is $|\deg L_c|$; see \eqref{geo:chernweil} and \cite[Section~3]{Scott}.
\end{proof}
\begin{remark}
	The slope of the area law is $T\deg L_c$, as in the Duistermaat--Heckman formula for the variation of the reduced symplectic form \cite{DH}. Here the circle acts only locally freely.
\end{remark}
Next, we describe the critical points and certain orbits. From now on, $(M,g,J,f)$ satisfies (S1) and (S2), $b_2(M)<\infty$, and $J\nabla f$ generates an effective circle action of period $T$. By Lemma~\ref{geo:critset}, $\Crit(f)$ consists of $E_0$ and finitely many saddles, which we label $o_j$. The analysis below, refining one in \cite{TranToric}, is inspired by symplectic geometry and Morse theory, particularly Y.~Karshon's study of Hamiltonian circle actions on compact four-manifolds; compare Lemma~\ref{geo:critset} with \cite[Lemma~2.1]{Karshon99}, and the curves in Lemma~\ref{geo:exceptional}(ii) with her gradient spheres \cite[Section~3.1]{Karshon99}. Here, the end of $M$ replaces the minimum of the moment map, and the gradient spheres are holomorphic.

At a critical point $o$, we denote by $\mathbb D$ an invariant polydisc with coordinates $(u,v)$ and weights $a,b$ (Lemma~\ref{geo:Cstar}). By Lemma~\ref{geo:Cstar}(ii) and Lemma~\ref{geo:critset}, we have:
\begin{itemize}
	\item If $E_0$ is a point, then both weights at $E_0$ are positive.
	\item If $E_0$ is a curve and $o\in E_0$, we may take $a=0<b$, and then $E_0\cap \mathbb D$ is the $u$-axis.
	\item At each $o_j$, we may take $a>0>b$.
\end{itemize}   The
effectiveness of the action gives more precise information.

\begin{lemma}\label{geo:weights}
\begin{enumerate}[label=(\roman*)]
\item if $E_0$ is a curve, then the weights at each point of $E_0$ are $(0,1)$, and $N=1$;
\item if $E_0$ is a point, then its weights $(a_0,b_0)$ are positive and coprime, $a_0+b_0=N\geq2$;
\item at each saddle $o_j$, the weights are $(N+b_j,-b_j)$ for an integer $b_j\geq1$ with $\gcd(N,b_j)=1$.
\end{enumerate}
In particular, $N$ is a positive integer, and $E_0$ is a curve if and only if $N=1$.
\end{lemma}

\begin{proof}
	By the discussion above, it suffices to show the weights $a,b$ at each critical point are coprime. Let $\delta$ be the greatest common divisor of $|a|$ and $|b|$. The element $\Psi(e^{2\pi i/\delta})$ acts trivially on the polydisc $\mathbb D$ of Lemma \ref{geo:Cstar} and it is an isometry, since it lies in the flow of $JX$. An isometry which fixes an open set is the identity and, since the circle acts effectively, $\delta=1$.
\end{proof}

For $x\in M$, the forward limit
\[
x_\infty:=\lim_{s\to\infty}\Psi(e^s)x
\]
exists and is a critical point. Indeed, the forward orbit stays in the compact set $\{f\geq f(x)\}$. Hence, the limits of $\Psi(e^{s_i})x$ along sequences $s_i\to\infty$ form a non-empty connected set of critical points in one level set. If this level is not $\max f$, this set is a single point $o_j$. Otherwise, it meets $E_0$ at a point $o$. Take a polydisc $\mathbb D$ at $o$ as in Lemma \ref{geo:Cstar}. Then $\mathbb D$ is invariant under $\Phi^X_\tau$ for $\tau\geq0$, and each flow line in $\mathbb D$ converges. Since the orbit enters $\mathbb D$, it converges. Finally, as $\Psi(e^{i\theta})$ fixes $x_\infty$, all points of the orbit of $x$ have the same forward limit.

\begin{lemma}\label{geo:exceptional}
Let $\U$ be the set of points $x$ with $f(\Psi(e^s)x)\to-\infty$ as $s\to-\infty$, and let $E:=M\setminus \U$.
\begin{enumerate}[label=(\roman*)]
\item for every $c\leq c_\ast$, we have $\U=\U_c$; thus, $\U/\C^\ast=\Sigma$, and $\U\cong L^\times$ with $L:=L_c$;
\item for each $j$, let $W^u(o_j)$ be the set of $x$ with $\Psi(e^s)x\to o_j$ as $s\to-\infty$; then $W^u(o_j)\setminus\{o_j\}$ is a single orbit, and its closure, which is $W^u(o_j)\cup\{o_j^+\}$ for a critical point $o_j^+$ with $f(o_j^+)>f(o_j)$, is an irreducible compact rational curve; similarly, $W^s(o_j):=\{x:x_\infty=o_j\}$ is the union of $o_j$ and a single orbit;
\item $E=E_0\cup\bigcup_j\overline{W^u(o_j)}$; thus, $E$ is a compact connected analytic subset of $M$ contained in $\{f>c_\ast\}$, and $\U$ is connected and dense.
\end{enumerate}
\end{lemma}

\begin{proof}
(i) Let $x\in \U$. Along its orbit, $f$ takes all values in $(-\infty,f(x_\infty))$, and $f(x_\infty)>c_\ast\geq c$. Thus, the orbit meets $P_c$, and $\U\subset \U_c$. Conversely, let $x\in P_c$. If $f(\Psi(e^s)x)$ were bounded below as $s\to-\infty$, the backward orbit would accumulate at a critical point with critical value less than $c$. This is impossible, so $P_c\subset \U$. Since $\U$ is invariant, we obtain $\U_c\subset \U$. The remaining assertions follow from Lemma \ref{geo:bundle}.

(ii) We first identify the unstable set near the saddle. Take a polydisc $\mathbb D$ at $o_j$ as in Lemma \ref{geo:Cstar}, with $a>0>b$. A flow line in $\mathbb D$ converges to $o_j$ as $s\to-\infty$ exactly when it lies on the $v$-axis. For small $v_0\neq0$, the points $\Psi(e^{s+i\theta})(0,v_0)=(0,e^{-b(s+i\theta)}v_0)$, $s\leq0$, cover a punctured neighborhood of $o_j$ in the $v$-axis. Hence, $W^u(o_j)\setminus\{o_j\}$ is the orbit $\Gamma$ of $(0,v_0)$.

Let $o_j^+$ be the common forward limit of its points. Then $f(o_j^+)>f(o_j)$, and the closure of $\Gamma$ is $\Gamma\cup\{o_j,o_j^+\}$. In the same way, a flow line in $\mathbb D$ converges to $o_j$ as $s\to\infty$ exactly when it lies on the $u$-axis. Thus, $W^s(o_j)\setminus\{o_j\}$ is the orbit of $(u_0,0)$ for small $u_0\neq0$.

It remains to show that the closure of the unstable orbit is an irreducible compact rational curve. The orbit $\Gamma$ is locally closed, and hence it is an embedded complex curve. Near $o_j$, its closure is the $v$-axis. Near $o_j^+$, we take a polydisc $\mathbb D'$ at $o_j^+$ as in Lemma \ref{geo:Cstar}, with weights $a',b'$, and we choose $y\in \Gamma\cap \mathbb D'$ with coordinates $(u_1,v_1)$. The end $\{\Psi(\zeta)y:|\zeta|\geq1\}$ of $\Gamma$ lies in $\mathbb D'$, and it is $\{(\zeta^{-a'}u_1,\zeta^{-b'}v_1):|\zeta|\geq1\}$. The closure of the rest of $\Gamma$ does not contain $o_j^+$.

There are two cases. If $o_j^+$ is not an isolated maximum, the convergence of the end forces it to lie on a coordinate axis of $\mathbb D'$. If $o_j^+$ is an isolated maximum, then $a',b'>0$, and the end lies on the curve $\{u^{b'}v_1^{a'}=u_1^{b'}v^{a'}\}$. In both cases, the closure of $\Gamma$ is analytic near $o_j^+$. Its normalization is a compact Riemann surface containing the orbit $\Gamma\cong\C^\ast$ as the complement of two points. Hence, the closure is a rational curve.

(iii) Let $x\in E\setminus\Crit(f)$. Then $f(\Psi(e^s)x)$ has a finite limit $\ell<f(x)$ as $s\to-\infty$. The backward orbit stays in $\{\ell\leq f\leq f(x)\}$, so it converges to a critical point of value $\ell<\max f$. Hence, $x\in W^u(o_j)$ for some $j$. Conversely, $W^u(o_j)\subset E$ and $\Crit(f)\subset E$.

Next, each $\overline{W^u(o_j)}$ is connected and contains the point $o_j^+$, with $f(o_j^+)>f(o_j)$. Hence, an induction on the critical values, from the top down, shows that $E$ is connected. Since $E\subset\{f\geq\min_j f(o_j)\}\cup E_0$, it lies in $\{f>c_\ast\}$. Finally, $E$ is a proper analytic subset of the connected manifold $M$, so $\U$ is connected and dense.
\end{proof}

We now follow the reduced spaces $M_c$ from the top level down. The next lemma describes how they change at a critical value and computes their Euler characteristics. For an isolated critical point $o$, let $(a_o,b_o)$ denote its weights, as in Lemma \ref{geo:weights}.

\begin{lemma}\label{geo:crossing}
\begin{enumerate}[label=(\roman*)]
\item let $c$ be a regular value with $f(o_j)<c<\max f$ for every $j$; if $E_0$ is a point with weights $(a_0,b_0)$, then $M_c$ is the orbifold $S^2(a_0,b_0)$, where an order one means no cone point; if $E_0$ is a curve, then $M_c$ is homeomorphic to $E_0$ and has no cone points;
\item let $c_-<c_+$ be regular values such that $[c_-,c_+]$ contains exactly one critical value, and suppose that it is less than $\max f$; then $M_{c_-}$ is obtained from $M_{c_+}$ as follows: for each saddle $o_j$ in $f^{-1}([c_-,c_+])$, a point of $M_{c_+}$ of order $b_j$ is replaced by a point of order $N+b_j$; here a point of order one is a smooth point;
\item the set $E_0$ is a point or a smooth rational curve; every regular reduced space $M_c$ is a sphere with cone points, and
\[
\chi(M_c)=2\,\epsilon_0+N\sum_{f(o)>c}\frac1{a_ob_o},
\]
where the sum is over the isolated critical points $o$ above $c$, and $\epsilon_0$ is $1$ if $E_0$ is a curve and $0$ otherwise; in particular, the underlying surface of $\Sigma$ is a sphere, $\chi(M_c)$ is non-decreasing in $c$, and $\chi(M_c)\geq\chi(\Sigma)\geq0$.
\end{enumerate}
\end{lemma}

\begin{proof}
The idea is to regard each reduced space as a space of orbits, and to follow these orbits as the level decreases. By Lemma \ref{geo:bundle}, $M_c$ is the space of orbits of $\Psi$ which meet $P_c$, with its quotient orbifold structure. The order of a point is the order of the stabilizer of the corresponding orbit. Let $\Gamma$ be an orbit which is not a fixed point. Along $\Gamma$, $f(\Psi(e^s)x)$ increases from the value of $f$ at the backward limit of $\Gamma$, or from $-\infty$ if $\Gamma\subset\U$, to the value at its forward limit. Thus, $\Gamma$ meets $P_c$ if and only if $c$ lies strictly between these values.

(i) Under the assumption, every orbit meeting $P_c$ converges forward to a point of $E_0$. There are two cases. Suppose first that $E_0=\{o\}$, and take the polydisc $\mathbb D$ at $o$ as in Lemma \ref{geo:Cstar}. Since $a_0,b_0>0$, the function $|u|^2+|v|^2$ is strictly decreasing along the flow lines of $X$ in $\mathbb D\setminus\{o\}$. Hence, for small $\epsilon$, every orbit converging to $o$ meets the sphere $\{|u|^2+|v|^2=\epsilon^2\}$ in exactly one $\Psi(S^1)$-orbit. Thus, $M_c$ is the quotient of the three-sphere by the circle action with weights $a_0,b_0$, that is, $S^2(a_0,b_0)$.

Suppose next that $E_0$ is a curve. On a polydisc $\mathbb D$ at a point of $E_0$, the weights are $(0,1)$ by Lemma \ref{geo:weights}(i), so $\Psi(\zeta)(u,v)=(u,\zeta^{-1}v)$ for $|\zeta|\geq1$. Thus, the points of $\mathbb D$ converging to $(u_0,0)$ form the punctured disc $\{u=u_0,\ v\neq0\}$, which lies in a single orbit with trivial stabilizer. Hence, $x\mapsto x_\infty$ induces a bijection from $M_c$ onto $E_0$. It is continuous. Indeed, each point has a neighborhood which the flow of $X$ carries, at some fixed time, into a polydisc $\mathbb D$ at a point of $E_0$. This polydisc is forward invariant, and on it the map is $(u,v)\mapsto(u,0)$. Since $M_c$ is compact, this bijection is a homeomorphism. Moreover, $M_c$ has no cone points.

(ii) An orbit meets $P_{c_+}$ but not $P_{c_-}$ exactly when its backward limit is a critical point in $f^{-1}([c_-,c_+])$. These are the orbits $W^u(o_j)\setminus\{o_j\}$ of the saddles at that critical value. Similarly, an orbit meets $P_{c_-}$ but not $P_{c_+}$ exactly when it is $W^s(o_j)\setminus\{o_j\}$ for such a saddle. All other orbits meeting $P_{c_-}$ or $P_{c_+}$ meet both. Thus, $M_{c_+}$ and $M_{c_-}$ share a common open subset, whose complements are given by the orbits $W^u(o_j)\setminus\{o_j\}$ and $W^s(o_j)\setminus\{o_j\}$, respectively.

It remains to compare the orders of the corresponding points. In the coordinates of Lemma \ref{geo:Cstar} at $o_j$, with weights $(N+b_j,-b_j)$, the first orbit contains the points $(0,v)$, whose stabilizer has order $b_j$. The second contains the points $(u,0)$, whose stabilizer has order $N+b_j$. The orbits through the points of $\mathbb D$ off the two axes form a punctured neighborhood of both points. Hence, $M_{c_-}$ is obtained from $M_{c_+}$ by replacing the first point by the second.

(iii) We use $\chi(\Sigma)\ge0$, from Corollary~\ref{cor:ends}. We first show that the maximum set has genus zero when it is a curve, and then we compute the Euler characteristics.

Suppose that $E_0$ is a curve. By (i) and (ii), the underlying surfaces of all regular $M_c$, and of $\Sigma$, are homeomorphic to $E_0$. Moreover, by (ii), each saddle crossing replaces a point by a cone point of order $N+b_j\ge2$. Hence, the number of cone points never decreases as the level goes down, and $\Sigma$ has a cone point if $f$ has a saddle.

We argue by contradiction. Suppose that $E_0$ has positive genus. Then \eqref{geo:chi} and $\chi(\Sigma)\ge0$ make $\Sigma$ a torus without cone points, so $f$ has no saddle. Thus, $\Crit(f)=E_0$, and $x\mapsto x_\infty$ is a retraction of $M$ onto $E_0$. As in (i), this map is continuous, and it is the identity on $E_0$. Since $\pi_1(M)=1$ by (S1), it follows that $E_0$ is simply connected. That is a contradiction. Thus, $E_0$ is a point or a smooth rational curve.

Next, an induction on the critical values from the top down, using (i) and (ii), shows that every regular $M_c$ is a sphere with cone points. Just below $\max f$, we have $\chi(M_c)=2$ if $E_0$ is a curve, and $\chi(M_c)=1/a_0+1/b_0=N/(a_0b_0)$ if $E_0$ is a point, by Lemma \ref{geo:weights}(ii). By (ii), crossing a saddle $o_j$ downwards changes $\chi(M_c)$ by
\[
\Big(1-\frac1{b_j}\Big)-\Big(1-\frac1{N+b_j}\Big)=-\frac{N}{(N+b_j)b_j}=\frac{N}{a_{o_j}b_{o_j}}<0 .
\]
This proves the formula, and the remaining statements follow from $\chi(\Sigma)\geq0$.
\end{proof}

\begin{figure}[ht]
\centering
\begin{tikzpicture}[yscale=0.6,every node/.style={font=\small},
  lab/.style={font=\scriptsize,inner sep=1.5pt},
  down/.style={densely dashed,-{Stealth[length=4pt]}}]
\draw[->,gray] (-2.3,0.1) -- (-2.3,3.6) node[above] {$f$};
\begin{scope}
\fill (0,3) circle (2pt) node[above] {$E_0$, $(1,1)$};
\fill (-0.8,2.1) circle (2pt) node[left,font=\scriptsize] {$(3,-1)$};
\fill (0.8,1.5) circle (2pt) node[right,font=\scriptsize] {$(3,-1)$};
\draw (-0.8,2.1) -- node[lab,above left] {$1$} (0,3);
\draw (0.8,1.5) -- node[lab,above right] {$1$} (0,3);
\draw[down] (-0.8,2.1) -- node[lab,left] {$3$} (-0.8,0.25);
\draw[down] (0.8,1.5) -- node[lab,right] {$3$} (0.8,0.25);
\node at (0,-0.3) {(a) $\Sigma=S^2(3,3)$};
\end{scope}
\begin{scope}[xshift=4.8cm]
\draw[line width=2.4pt] (-0.9,3) -- (0.9,3);
\node[above] at (0,3.05) {$E_0$, $(0,1)$};
\foreach \x/\y in {-1/2.2,0/1.7,1/1.2} {
  \fill (\x,\y) circle (2pt);
  \draw (\x,\y) -- node[lab,left] {$1$} ({0.6*\x},3);
  \draw[down] (\x,\y) -- node[lab,left] {$2$} (\x,0.25);
}
\node[right,font=\scriptsize] at (1.05,1.2) {$(2,-1)$};
\node at (0,-0.3) {(b) $\Sigma=S^2(2,2,2)$};
\end{scope}
\begin{scope}[xshift=9.6cm]
\draw[line width=2.4pt] (-0.9,3) -- (0.9,3);
\node[above] at (0,3.05) {$E_0$, $(0,1)$};
\foreach \x/\y in {-1/2.3,0/2.1,1/1.9} {
  \fill (\x,\y) circle (2pt);
  \fill (\x,\y-1.0) circle (2pt);
  \draw (\x,\y) -- node[lab,left] {$1$} ({0.6*\x},3);
  \draw (\x,\y-1.0) -- node[lab,left] {$2$} (\x,\y);
  \draw[down] (\x,\y-1.0) -- node[lab,left] {$3$} (\x,0.25);
}
\node[right,font=\scriptsize] at (1.05,1.9) {$(2,-1)$};
\node[right,font=\scriptsize] at (1.05,0.9) {$(3,-2)$};
\node at (0,-0.3) {(c) $\Sigma=S^2(3,3,3)$};
\end{scope}
\end{tikzpicture}
\caption{The graphs for the solitons on the minimal resolutions of (a) $\C^2/\Z_3$ and (b) $\C^2/Q_8$, and (c) for Sch\"afer's solitons with $k=3$. Dots are isolated critical points, bars are curves of maxima, and pairs of integers are weights. }
\label{fig:graphs}
\end{figure}
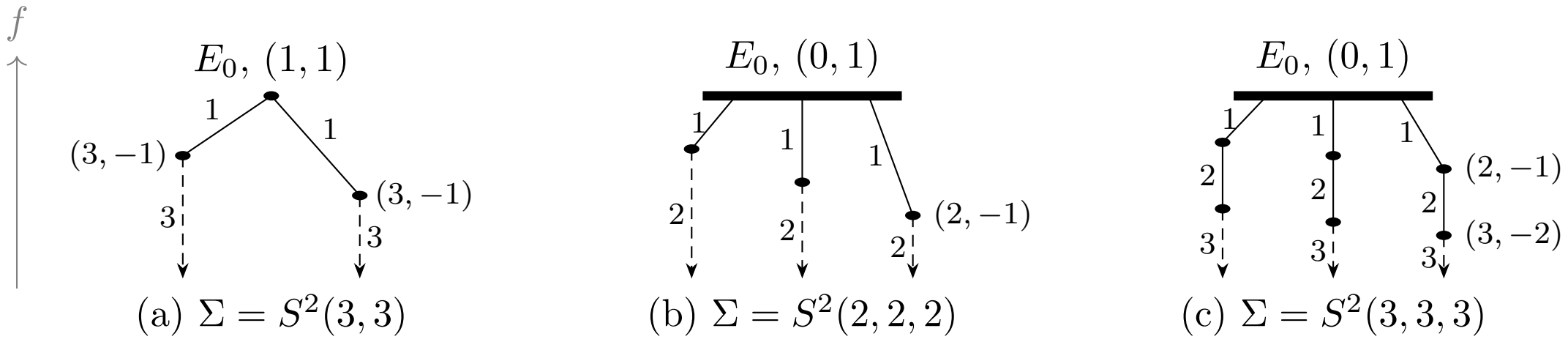

We summarize Lemma~\ref{geo:critset} and Lemmas~\ref{geo:weights}--\ref{geo:crossing} in a graph, a variant of that in \cite[Section~2.1]{Karshon99}; see Figure~\ref{fig:graphs}. Its vertices are the components of $\Crit(f)$, arranged by the values of $f$. Its edges are the curves $\overline{W^u(o_j)}$, and its arrows are the orbits in $\U$ with non-trivial stabilizer, drawn down from their forward limits. We label each edge and arrow by the order of its stabilizer. Then $E$ is the union of $E_0$ and the edges, and the cone points of a regular $M_c$ are the edges and arrows with labels at least two that cross the level $c$. In particular, the arrows carry the cone orders of $\Sigma$. Below each saddle, the label increases by $N$.

\subsection{Negative and zero degree}\label{sec:classification}

In this subsection, we treat the two cases separately. In the paraboloidal case, the orbit line bundle is negative, so it contracts to one point, and Mumford's criterion recovers $\C^2/G$. In the cylindrical case, the degree is zero, the bundle is torsion, and a trivial power of it supplies a holomorphic map to $\C$ with elliptic fibers. As usual, a holomorphic section of $L_c^{-\ell}$ is identified with a holomorphic function $\varphi$ on $\U_c$ such that $\varphi(\Psi(\zeta)x)=\zeta^{-\ell}\varphi(x)$.

\begin{proposition}\label{geo:paraboloid}
Suppose that $\chi(\Sigma)>0$. Then the conclusions of Theorem \ref{thm:structure}(P) hold.
\end{proposition}

\begin{proof}
We divide the proof into several steps. 

\textit{Step 1: the line bundle is negative.} By Lemmas~\ref{geo:degree} and~\ref{geo:exceptional}(i), $\deg L<0$. Thus, the Seifert fibration $P_c\to\Sigma$, $c\leq c_\ast$, has non-zero Euler number $\pm\deg L$, and $\pi_1(P_c)$ is finite, since $\chi(\Sigma)>0$ \cite[Theorem~5.3]{Scott}. As $\U\cong P_c\times\R$, by Lemmas~\ref{geo:exceptional} and~\ref{geo:bundle}, $G:=\pi_1(\U)$ is finite.

\textit{Step 2: the universal cover.} Let $\pr:\tilde\U\to\U$ be the universal covering. The time-$T$ map of the lift of $JX$ is a deck transformation, so the lift has period $nT$ for some $n\geq1$. Hence, as in \eqref{geo:lambda}, the lifts of $X$ and $JX$ generate an effective holomorphic $\C^\ast$-action $\tilde\Psi$, which commutes with $G$ and satisfies $\pr\circ\tilde\Psi(\zeta)=\Psi(\zeta^n)\circ\pr$. As in Lemma~\ref{geo:bundle},
\[
\tilde\U\cong\tilde L^\times \text{ over } \tilde\Sigma:=\tilde\U/\C^\ast.
\]
With $\sigma$ as in the proof of Lemma~\ref{geo:degree}, $\rho:=(e^{-2\pi\sigma/T}\circ\pr)^{1/n}$ is a Hermitian norm on $\tilde L$. By \eqref{geo:chernweil} and the finite covering $\tilde\Sigma\to\Sigma$, $\deg\tilde L<0$.

\textit{Step 3: $\tilde \U\cup\{0\}=\C^2$.} We add one point at the top of the orbits and show that the result is $\C^2$ with a linear action. The level set $\{\rho=1\}=\pr^{-1}(P_c)$ is the universal cover of $P_c$, which is compact and simply connected, since $\pi_1(P_c)$ is finite. Let $\hat\U:=\tilde\U\cup\{0\}$, where the sets $\{\rho<\epsilon\}\cup\{0\}$ form a basis of neighborhoods of $0$. Since $\rho(\tilde\Psi(\zeta)x)=|\zeta|^{-1}\rho(x)$, we have $\tilde\Psi(\zeta)x\to0$ as $|\zeta|\to\infty$, and $\hat\U$ is the cone over $\{\rho=1\}$. Since $\deg\tilde L<0$, the zero section of $\tilde L$ can be contracted to a point; thus, $\hat\U$ is a normal complex surface, on which $\tilde\Psi$ extends by $\tilde\Psi(\zeta)0=0$; see the cone construction of \cite{Dolgachev,Pinkham,Demazure} and \cite[Section~2]{FZ}. Near $0$, its holomorphic functions are the convergent sums of homogeneous functions, $\varphi(\tilde\Psi(\zeta)x)=\zeta^{-\ell}\varphi(x)$ with $\ell\geq0$, that is, of sections of $\tilde L^{-\ell}$. Since the link of $0$, $\{\rho=1\}$, is simply connected, by Mumford's theorem \cite[Section~III]{Mumford}---a normal surface singularity with simply connected link is a smooth point---$\hat\U$ is a complex manifold.

Finally, we linearize. The deck group $G$ preserves $\rho$ and commutes with $\tilde\Psi$, so it extends to $\hat\U$ and fixes $0$. Hence, $G$ and the circle $\tilde\Psi(S^1)$ generate a compact group of biholomorphisms fixing $0$. By Bochner's theorem \cite{Bochner}, as in Lemma~\ref{geo:Cstar}, there are holomorphic coordinates $(w_1,w_2)$ near $0$ in which this group acts linearly and the circle is diagonal. Since $\tilde\Psi$ is holomorphic in $\zeta$,
\[
\tilde\Psi(\zeta)(w_1,w_2)=(\zeta^{-p}w_1,\zeta^{-q}w_2)
\]
near $0$, and $p,q\geq1$, because every orbit converges to $0$ as $|\zeta|\to\infty$. Every orbit enters this chart, so the chart extends to the equivariant biholomorphism
\[
\hat\U\to\C^2,\qquad
y\mapsto\big(\zeta^pw_1(\tilde\Psi(\zeta)y),\,\zeta^qw_2(\tilde\Psi(\zeta)y)\big)
\quad(|\zeta|\text{ large}).
\]
Thus, $\hat\U=\C^2$, and $G$ acts linearly on $\C^2$ and freely on $\C^2\setminus\{0\}$. As $\tilde\Psi$ is effective, $p$ and $q$ are coprime.

\textit{Step 4: the resolution.} We now extend the quotient map over the exceptional set. By Step 3, there is an equivariant biholomorphism $\Pi:\U\to(\C^2\setminus\{0\})/G$. We put $\Pi(E)=0$. Recall that the holomorphic functions on an open subset of $\C^2/G$ are the $G$-invariant holomorphic functions on its preimage in $\C^2$ \cite{Cartan57}. First, $\Pi$ is continuous. Indeed, for $c_0<c_\ast$, every point of $\U\cap\{f\geq c_0\}$ is $\Psi(\zeta)y$ with $y\in P_{c_0}$ and $|\zeta|\geq1$. Let $x_l=\Psi(\zeta_l)y_l\to x\in E$, with $y_l\in P_{c_0}$. Since $x\notin\U$, we have $|\zeta_l|\to\infty$. Moreover, $\tilde\Psi(\zeta)y\to0$ as $|\zeta|\to\infty$, uniformly for $y$ in the compact set $\pr^{-1}(P_{c_0})$, since $p,q\geq1$. Hence, $\Pi(x_l)\to0$.

Next, $\Pi$ is holomorphic. Let $\varphi$ be a $G$-invariant holomorphic function near $0$ in $\C^2$. Then $\varphi\circ\Pi$ is continuous near $E$ and holomorphic off $E$, so it is holomorphic by the Riemann extension theorem. Thus, $\Pi:M\to\C^2/G$ is holomorphic, biholomorphic from $\U$ onto $(\C^2\setminus\{0\})/G$, and $\Pi(E)=0$. It is also proper, by the homogeneity and the compactness of $P_{c_0}$. Hence, $\Pi$ is a resolution of the normal surface singularity $\C^2/G$, with exceptional set $E$.

\textit{Step 5: $G\subset SU(2)$, and $\Pi$ is minimal.} By Lemma \ref{geo:canonical}, $M$ has a nowhere vanishing holomorphic two-form $\Omega$. Its pullback by $\pr$ to $\tilde\U\cong\C^2\setminus\{0\}$ is a $G$-invariant form $\kappa\,dw_1\wedge dw_2$, with $\kappa$ nowhere zero. By Hartogs' theorem, $\kappa$ extends to $\C^2$ and its zero set is contained in $\{0\}$ and, hence, empty. Evaluating the invariance at $0$ shows that every element of $G$ has determinant one.

The group generated by $G$ and the circle $\tilde\Psi(S^1)$ is compact. Averaging a Hermitian inner product over it, we find unitary coordinates $(z_1,z_2)$ in which
\[
G\subset SU(2) \text{ and } \tilde\Psi(\zeta)(z_1,z_2)=(\zeta^{-p}z_1,\zeta^{-q}z_2).
\]
Indeed, if $p\neq q$, the coordinate axes are eigenlines of a unitary circle, and hence they are orthogonal.

We now consider binary polyhedral groups. The linear $\C^\ast$-action of weights $(p,q)$ commutes with $G$. If $p\neq q$, every matrix commuting with $\mathrm{diag}(\zeta^p,\zeta^q)$ for all $\zeta$ is diagonal. In that case, $G$ is abelian, and a finite abelian subgroup of $SU(2)$ is cyclic. Hence, $p=q$ if $G$ is binary polyhedral, and then $p=q=1$, since $p$ and $q$ are coprime.

Next, we show that the resolution is minimal. The holomorphic functions on $\C^2/G$ separate points, since $G$ is finite. Their pullbacks by $\Pi$ are constant on every compact connected curve, so $\Pi$ maps such a curve to a point. Since $\Pi$ is injective on $\U$, every compact curve in $M$ lies in $E$. By Lemma~\ref{geo:canonical}, $M$ contains no $(-1)$-curve, so $\Pi$ is the minimal resolution \cite[Section~III.6]{BHPV}. If $G$ is trivial, $\Pi$ is a biholomorphism onto $\C^2$. Compare the shrinking case, where the soliton equation leaves only $(-1)$-curves in the exceptional set of the resolution \cite{CDS}.

\textit{Step 6: the vector field.} By Step 3, the lift $\tilde X$ of $X$ to $\tilde \U=\C^2\setminus\{0\}$ generates $s\mapsto\tilde\Psi(e^s)$ up to the factor $\tilde T/2\pi$. Thus,
\[
\tilde X=-\frac{2\pi}{\tilde T}\cdot2\,\mathrm{Re}\big(pz_1\partial_{z_1}+qz_2\partial_{z_2}\big).
\]
Next, the canonical form determines the period. By Step 5, $\Omega$ pulls back to $\kappa'\,dz_1\wedge dz_2$, where $\kappa'$ is holomorphic on $\C^2$ with $\kappa'(0)\neq0$. By Lemma \ref{geo:canonical},
\[
\lie_{\tilde X}(\kappa'\,dz_1\wedge dz_2)=-\frac D2\,\kappa'\,dz_1\wedge dz_2.
\]
At $z=0$, the field $\tilde X$ vanishes, and $\lie_{\tilde X}(dz_1\wedge dz_2)=-\frac{2\pi}{\tilde T}(p+q)\,dz_1\wedge dz_2$. Hence, $2\pi(p+q)/\tilde T=D/2$, which gives the multiple in Theorem \ref{thm:structure}(P).
\end{proof}
Steps~2 and~3 follow E.~Brieskorn's proof that a normal surface singularity with finite local fundamental group is a quotient singularity \cite[Satz~2.8]{Brieskorn68}. Here, the $\C^\ast$-action completes the universal covering by a single point, and it makes the linearization global.

We now turn to the cylindrical case.

\begin{proposition}\label{geo:cylindrical}
Suppose that $\chi(\Sigma)=0$. Then $\Sigma$ is one of the four orbifolds in Theorem~\ref{thm:structure}(E). There is a map $h$ with all the properties stated there before (E1) and (E2), except that its action weight is an integer $k_0\ge1$.
\end{proposition}

\begin{proof}
The idea is to show that a power of the orbit line bundle is trivial. A nowhere vanishing section of this power then gives the required map.

\textit{Step 1: the orbifold $\Sigma$.} By Lemma~\ref{geo:crossing}(iii), $\Sigma$ is a sphere with cone points, and $E_0$ is a point or a smooth rational curve. Since $\chi=0$, Corollary~\ref{cor:ends}(i) shows that $\Sigma$ is one of $S^2(2,2,2,2)$, $S^2(3,3,3)$, $S^2(2,4,4)$, $S^2(2,3,6)$.

\textit{Step 2: $L$ is torsion.} Let $k\in\{2,3,4,6\}$ be the largest cone order of $\Sigma$. By Step 1, $k$ is divisible by every cone order. We show that $L^{-k}$ is trivial, using a flat metric and its holonomy. By Lemma~\ref{geo:degree}, $\deg L=0$. Take any Hermitian metric on $L$. By \eqref{geo:chernweil}, its curvature form satisfies $\int_\Sigma\Theta=0$. Hence, solving a Poisson equation on the compact orbifold $\Sigma$, we find a function $u$ with $i\partial\bar\partial u=\Theta$, and the metric $e^{-u}|\cdot|^2$ is flat.

Let $\Sigma^\ast$ be the complement of the cone points. Parallel transport for the flat Chern connection defines a homomorphism $\mathrm{hol}:\pi_1(\Sigma^\ast)\to U(1)$. By Step 1, the underlying surface of $\Sigma$ is a sphere. Hence, $\pi_1(\Sigma^\ast)$ is generated by small loops $\gamma_i$ around the cone points $x_i$. If $x_i$ has order $\alpha_i$, then $\gamma_i^{\alpha_i}$ lifts to a closed loop in an orbifold chart, where the connection is smooth and flat. Thus, $\mathrm{hol}(\gamma_i)^{\alpha_i}=1$. Since $U(1)$ is abelian and every $\alpha_i$ divides $k$, the flat bundle $L^{-k}$ has trivial holonomy. Its parallel sections extend across the cone points in orbifold charts, and they are holomorphic and nowhere vanishing. Hence, $L^{-k}$ is trivial. Let $k_0\geq1$ be minimal with $L^{-k_0}$ trivial. Then $k_0$ divides $k$.

\textit{Step 3: the map $h$.} Let $h$ be the holomorphic function on $\U$ given by a nowhere vanishing section of $L^{-k_0}$. Then $h(\Psi(\zeta)x)=\zeta^{-k_0}h(x)$, and $h$ has no zero on $\U$. As in the proof of Proposition \ref{geo:paraboloid}, $h$ extends holomorphically to $M$, with
\[
h^{-1}(0)=E, \text{ and } h:M\to\C  \text{ is proper.}
\]
It is also surjective, since its image is invariant under $w\mapsto \zeta^{-k_0}w$. On $\U$, we have
\[
\partial_s\,h(\Psi(e^s)x)=-k_0h\neq0,
\]
so $h$ has no critical point on $\U$. Hence, for $w\neq0$, the fiber $\mathcal F_w:=h^{-1}(w)$ is a smooth compact curve, and $\Psi(\zeta)$ maps $\mathcal F_w$ biholomorphically onto $\mathcal F_{\zeta^{-k_0}w}$.

\textit{Step 4: the fibers are connected.} We use the minimality of the exponent in Step 2. Let $\mathcal F_1^0$ be a component of $\mathcal F_1$. The subgroup of $\mu_{k_0}=\{\zeta:\zeta^{k_0}=1\}$ preserving it is $\mu_{k'}$ for some $k'$ dividing $k_0$. The map $\C^\ast\times_{\mu_{k'}}\mathcal F_1^0\to \U$ is an injective local biholomorphism. Its image is open and closed in $\U$, since the images of the other components are either equal or disjoint. As $\U$ is connected, the map is a biholomorphism.

Then $h_0(\Psi(\zeta)x):=\zeta^{-k'}$, for $x\in \mathcal F_1^0$, is a well-defined holomorphic function on $\U$ without zeros, homogeneous of degree $k'$. It gives a nowhere vanishing section of $L^{-k'}$. By minimality, $k'=k_0$, so $\mathcal F_1=\mathcal F_1^0$ is connected.

\textit{Step 5: the fibers are elliptic.} The group $\mu_{k_0}$ acts on $\mathcal F_1$ by $\Psi$. It acts effectively, since an element acting trivially on $\mathcal F_1$ acts trivially on $\U=\Psi(\C^\ast)\mathcal F_1$, contradicting Lemma \ref{geo:Cstar}. Each orbit in $\U$ meets $\mathcal F_1$ in one $\mu_{k_0}$-orbit, and its stabilizer in $\C^\ast$ lies in $\mu_{k_0}$. Moreover, $\mathcal F_1$ is transverse to the orbits. Hence, $\Sigma=\mathcal F_1/\mu_{k_0}$ as orbifolds, and $\chi(\mathcal F_1)=k_0\chi(\Sigma)=0$ by the Riemann--Hurwitz formula. Being connected, $\mathcal F_1$ is a smooth elliptic curve. So is every $\mathcal F_w$, $w\neq0$.

\textit{Step 6: conclusion.} The map $h$ is proper, surjective, and equivariant for $\Psi$ and the action $w\mapsto \zeta^{-k_0}w$ on $\C$. Its fibers are connected, since $h^{-1}(0)=E$ is connected by Lemma \ref{geo:exceptional}(iii). Next, we identify the zero fiber. A holomorphic function is constant on a compact connected curve. Thus, a compact curve through a critical point lies in $h^{-1}(0)$. Conversely, by Lemma \ref{geo:exceptional}, every component of $E$ is a compact curve through a critical point. Hence, $h^{-1}(0)$ is the union of the compact curves through the critical points. Its components are rational, by Lemmas \ref{geo:exceptional}(ii) and \ref{geo:crossing}(iii). Therefore, $h^{-1}(0)$ is not a smooth elliptic curve, and $h$ has exactly one singular fiber. Finally, $h$ is isotrivial, since the $\mathcal F_w$, $w\neq0$, are biholomorphic to one another.
\end{proof}

Next, the cone orders of $\Sigma$ determine the smooth fibers of $h$ while Lemma~\ref{geo:crossing} determines the singular fiber. Recall that a compact Riemann surface of genus one is $\C/\Lambda$ for a lattice $\Lambda$, unique up to complex scaling, so its complex structure is the shape of its flat metric. With $\Lambda=\Z+\tau\Z$ and $\mathrm{Im}\,\tau>0$, the $j$-invariant is a holomorphic function of $\tau$ that identifies the shapes, $\tau$ modulo $SL(2,\Z)$, with $\C$. The square and hexagonal tori, $\C/\Z[i]$ and $\C/\Z[e^{2\pi i/3}]$, with $j=1728$ and $j=0$, are exactly the flat tori with a rotation of order greater than two \cite[Theorem~III.10.1]{Silverman}. Also the types below refer to Kodaira's classification \cite{Kodaira} \cite[Section~V.7]{BHPV}.

\begin{proposition}\label{geo:rigidE}
Suppose that $\chi(\Sigma)=0$, and let $k\in\{2,3,4,6\}$ be the largest order of a cone point of $\Sigma$. Then $k_0=k$ in Proposition \ref{geo:cylindrical}, and the smooth fibers of $h$ are biholomorphic to the hexagonal torus $\C/\Z[e^{2\pi i/3}]$ if $k\in\{3,6\}$ and to the square torus $\C/\Z[i]$ if $k=4$. Moreover, exactly one of the following holds.
\begin{enumerate}
\item[(E1)] $DT=4\pi$. Then $E_0$ is a $(-2)$-curve of multiplicity $k$ in $h^{-1}(0)$. For each cone point of $\Sigma$ of order $\alpha$, there is a chain of $\alpha-1$ saddles with weights $(2,-1),(3,-2),\dots,(\alpha,1-\alpha)$. Their unstable curves form a chain attached to $E_0$, in which the $i$-th curve, counted from $E_0$, has multiplicity $k(\alpha-i)/\alpha$. Hence, $h^{-1}(0)$ is of type $I_0^\ast$, $IV^\ast$, $III^\ast$, $II^\ast$ for $k=2,3,4,6$, respectively.
\item[(E2)] $k\in\{3,4,6\}$ and $DT=4\pi(k-1)$. Then $E_0$ is a point with weights $(1,1)$, $(1,2)$, $(2,3)$ for $k=3,4,6$, respectively. The other critical points are $3$, $2$, $1$ saddles, respectively, all with weights $(k,-1)$, and $h^{-1}(0)$ is of type $IV$, $III$, $II$, respectively.
\end{enumerate}
\end{proposition}

\begin{proof}
\textit{Step 1: $k_0=k$, and the smooth fibers.} The element $\Psi(e^{2\pi i/k_0})$ restricts to an automorphism $\gamma_0$ of $\mathcal F_1$ which generates the effective $\mu_{k_0}$-action of Step 5 of Proposition \ref{geo:cylindrical}. Since $\Sigma=\mathcal F_1/\langle\gamma_0\rangle$ has cone points, $\gamma_0$ is not a translation. Hence, it has a fixed point, and it is conjugate to $z\mapsto\psi_0z$ with $\psi_0$ of order $k_0$. Its fixed point gives a cone point of order $k_0$, and every cone order divides $k_0$. Hence, $k_0$ is the largest order of a cone point, that is, $k_0=k$.

Next, we identify the smooth fibers. By Step 3 of Proposition \ref{geo:cylindrical}, they are biholomorphic to $\mathcal F_1$. Write $\mathcal F_1=\C/\Lambda$ with $\gamma_0(z)=\psi_0z$, so that $\psi_0\Lambda=\Lambda$, and let $\nu\in\Lambda$ be a shortest non-zero vector. If $k=4$, then $\psi_0=\pm i$, and $\Lambda$ contains the square lattice $\Z\nu+\Z i\nu$. If $k\in\{3,6\}$, then $\psi_0$ or $\psi_0^2$ is $e^{\pm2\pi i/3}$, and $\Lambda$ contains the hexagonal lattice $\Z\nu+\Z e^{2\pi i/3}\nu$. Every point of $\C$ lies within distance $|\nu|/\sqrt2$ of this sublattice. Thus, a point of $\Lambda$ outside it would give a non-zero vector shorter than $\nu$, and the sublattice is $\Lambda$.

\textit{Step 2: the critical points.} We recover the critical points from the cone orders, using Lemma~\ref{geo:crossing}. If $E_0$ is a curve, then $N=1$ by Lemma~\ref{geo:weights}, and there is no cone point just below $\max f$. Thus, each cone point of order $\alpha$ of $\Sigma$ arises from a smooth point through $\alpha-1$ saddles, with weights $(2,-1),\dots,(\alpha,1-\alpha)$. If $E_0$ is a point, the two top points have orders $a_0,b_0$, with $a_0+b_0=N\geq2$. The final orders are those of $\Sigma$; they are at most $6$, and there are three or four of them. If $N\geq6$, every other point has order $1$ or at least $N+1\geq7$, so $\Sigma$ would have at most two cone points. The remaining cases are as follows.
\begin{itemize}
	\item If $N=2$, then $(a_0,b_0)=(1,1)$, all orders are odd, and $\Sigma=S^2(3,3,3)$ with three saddles of weights $(3,-1)$.
	\item  If $N=3$, then $(a_0,b_0)=(1,2)$, the orders lie in $\{1,2,4,5\}$, and $\Sigma=S^2(2,4,4)$ with two saddles of weights $(4,-1)$.
	\item  If $N=4$, then $(a_0,b_0)=(1,3)$, the orders lie in $\{1,3,5\}$, and only one point has order $3$. Hence, no orbifold in the list occurs.
	\item If $N=5$ and $(a_0,b_0)=(1,4)$, the orders lie in $\{1,4,6\}$, which again excludes the list. If $N=5$ and $(a_0,b_0)=(2,3)$, then $\Sigma=S^2(2,3,6)$ with one saddle of weights $(6,-1)$.
\end{itemize}
 In each case which occurs, $N=k-1$.

\textit{Step 3: the fiber types.} Let $\mathbb D$ be a polydisc as in Lemma \ref{geo:Cstar} at a critical point, with weights $(a,b)$. Since $h(\Psi(\zeta)x)=\zeta^{-k}h(x)$, comparing the power series of both sides for $\zeta$ near $1$ shows that $h$ is a combination of monomials $u^iv^j$ with $ai+bj=k$ on $\mathbb D$. In case (E1), the weights on $E_0$ are $(0,1)$, so $h=\phi(u)v^k$ near $E_0$, and $E_0$ has multiplicity $k$. At a saddle with weights $(a,-b')$, the zero set of $h$ near the saddle is contained in the union of the two axes. Thus, $h=u^{m_1}v^{m_2}$ times a unit. Here $m_1\ge1$ is the multiplicity of $\overline{W^u}$, the closure of the $v$-axis. The integer $m_2$ is the multiplicity of $\overline{W^s}$, the closure of the $u$-axis; it is zero if $W^s$ is not contained in $E$. Consequently,
\[am_1-b'm_2=k.\]

Next, consider a chain of saddles with weights $(i+1,-i)$, $i=1,\dots,\alpha-1$. Along it, the stable orbit of the $i$-th saddle is the unstable orbit of the $(i+1)$-th, and the stable orbit of the last saddle lies in $\U$. Solving these equations from the last saddle up gives the multiplicity $k(\alpha-i)/\alpha$ of the $i$-th curve. The curves of a chain are smooth and meet transversally, and the first one meets $E_0$ transversally in one point.

Thus, $h^{-1}(0)$ consists of $E_0$ and chains of lengths $\alpha-1$ attached to it, one for each cone point of order $\alpha$, with the multiplicities above. For $\Sigma=S^2(2,2,2,2)$, $S^2(3,3,3)$, $S^2(2,4,4)$, $S^2(2,3,6)$, these are the configurations of type $I_0^\ast$, $IV^\ast$, $III^\ast$, $II^\ast$ in Kodaira's table \cite{Kodaira}; see \cite[Section~V.7]{BHPV}. By Lemma \ref{geo:canonical}, $E_0$ is a $(-2)$-curve.

In case (E2), every component of $h^{-1}(0)=E$ is the closure of $W^u(o_j)$ for a saddle $o_j$. The unstable orbits of the saddles have trivial stabilizers, while their stable orbits have stabilizers of order $k$. Hence, no stable orbit is an unstable orbit, the stable orbits lie in $\U$, and $m_1=k/k=1$ at each saddle. Near the point $E_0$, the map $h$ is a weighted homogeneous polynomial of degree $k$ with respect to the weights $(a_0,b_0)$, with reduced zero set. There are three cases. For $k=3$, it is a binary cubic form with three distinct linear factors, so $h^{-1}(0)$ consists of three smooth rational curves through one point, which is of type $IV$. For $k=4$, it is
\[\beta(v-r_1u^2)(v-r_2u^2) \text{ with } \beta\neq0 \text{ and } r_1\neq r_2,\]
so $h^{-1}(0)$ consists of two smooth rational curves tangent at one point, which is of type $III$. For $k=6$, it is $\beta_1u^3+\beta_2v^2$ with $\beta_1\beta_2\neq0$, so $h^{-1}(0)$ is a rational curve with a cusp, which is of type $II$.
\end{proof}
Compare \cite[Theorem~2.3.1]{OrlikWagreich}, where the canonical equivariant resolution of a singularity with a good $\C^*$-action is also a star of rational chains around a central curve, and the action is trivial exactly on that curve. We are now ready to prove our next main result.

\begin{proof}[Proof of Theorem \ref{thm:structure}]
By Corollary \ref{cor:ends}, $\chi(\Sigma)\geq0$. If $\chi(\Sigma)>0$, the result follows from Proposition \ref{geo:paraboloid}. If $\chi(\Sigma)=0$, it follows from Propositions \ref{geo:cylindrical} and \ref{geo:rigidE}.
\end{proof}

\begin{remark}\label{geo:levelsets}
Let $c\leq c_\ast$. In case (P), $P_c$ is diffeomorphic to $S^3/G$, Seifert fibered by the circle action of weights $(p,q)$. Indeed, $\U\cong(\C^2\setminus\{0\})/G$, and $P_c$ meets each orbit of $\Psi(\R_{>0})$ exactly once, as does $S^3/G$, since $|z|^2$ is strictly monotone along the orbits of $\zeta\mapsto(\zeta^{-p}z_1,\zeta^{-q}z_2)$, $\zeta>0$.
\end{remark}

\subsection{Commuting holomorphic automorphisms}\label{sec:holgroups}
We study the group $\mathcal A=\Aut_0(M,J,X)$.

\begin{lemma}\label{geo:autcircle}
	Every $\varphi\in\Aut_0(M,J,X)$ commutes with $\Psi$ and preserves $\U$ and $E$. If $\Sigma$ has at least three cone points, then $\Aut_0(M,J,X)=\Psi(\C^\ast)$.
\end{lemma}

\begin{proof}
	Let $\varphi\in\Aut_0(M,J,X)$. Since $\varphi_\ast(JX)=J\varphi_\ast X=JX$, $\varphi$ commutes with the flows of $X$ and $JX$, and thus with $\Psi$. Next, since $f$ is proper and bounded above, a point $x$ lies in $\U$ exactly when $\Psi(e^s)x$ leaves every compact set as $s\to-\infty$. This property is preserved by $\varphi$, so $\varphi$ preserves $\U$ and $E$. Consequently, $\varphi$ induces a biholomorphism $\bar\varphi$ of $\Sigma=\U/\C^\ast$. It preserves the stabilizers, so it is an orbifold biholomorphism and the map $\varphi\mapsto\bar\varphi$ is continuous. By Lemma~\ref{geo:crossing}(iii), $|\Sigma|$ is $\PP^1$, so $\bar\varphi$ lies in the identity component of Lemma~\ref{geo:spheres}(iii).
	
	If $\Sigma$ has at least three cone points, then $\bar\varphi=\id$ by Lemma~\ref{geo:spheres}(iii). It remains to show that such a map is given by an element of the action. Let $\U'$ be the set of points of $\U$ with trivial stabilizer. For $x\in \U'$, there is a unique $\tau(x)\in\C^\ast$ with $\varphi(x)=\Psi(\tau(x))x$. The function $\tau$ is holomorphic and invariant under $\Psi$, so it descends to a holomorphic function on the complement of the cone points in $\Sigma$. Since the action on $\U$ is proper and $\varphi$ is continuous, $\tau$ is bounded and bounded away from zero near the exceptional orbits.
	
	By the Riemann extension theorem, $\tau$ extends to a holomorphic function on $|\Sigma|$. Hence, $\tau$ is a constant $\tau_0$, and $\varphi=\Psi(\tau_0)$ on $\U'$, hence on $M$. The same argument shows that every biholomorphism of $M$ which commutes with $\Psi$ and induces the identity on $\Sigma$ equals $\Psi(\tau_0)$ for some $\tau_0\in\C^\ast$. Conversely, $\Psi(\C^\ast)$ is a connected group of biholomorphisms commuting with $X$.
\end{proof}

We now describe the group in the paraboloidal case, together with its maximal compact subgroups. This supplies the coordinate changes used in the symmetry argument.

\begin{proposition}[The commuting groups]\label{prop:holgroups}
	In case (P) of Theorem~\ref{thm:structure}, the group $\mathcal A$ is the effective image of the following connected groups of automorphisms of $\C^2$ commuting with $G$:
	\begin{enumerate}
		\item if $p=q=1$, the group is $GL(2,\C)$ for $|G|\le2$, the diagonal $(\C^*)^2$ for cyclic $G$ of order at least three, and the scalar $\C^*$ for non-cyclic $G$;
		\item if $p<q$, its maps have the form
		\[
		(z_1,z_2)\longmapsto(a_1z_1,a_2z_2+bz_1^q),
		\qquad a_1,a_2\in\C^*,\quad b\in\C.
		\]
		Here $b=0$ unless $p=1$, and equivariance under $G$ may also force $b=0$.
	\end{enumerate}
	Every compact subgroup of $\mathcal A$ is contained in a maximal compact subgroup. The maximal compact subgroups are connected and conjugate, with effective types in the first four rows of Table~\ref{tab:groups}.
\end{proposition}
\begin{proof}
	By Lemma~\ref{geo:autcircle}, an automorphism preserves the exceptional set and descends to the normal surface $\C^2/G$. It lifts from the punctured quotient to $\C^2\setminus\{0\}$, and Hartogs' theorem extends the lift and its inverse across the origin. The commutator with any weighted dilation is a deck transformation. It depends continuously on that dilation and is trivial at the identity. Hence, the lift commutes with the weighted action.
	
	Next, lift a path of automorphisms starting at the identity. Its lifts centralize $G$, since the induced automorphism of the finite deck group is constant along the path. Conversely, a path of equivariant maps descends and lifts to the unique minimal resolution \cite[Section~III.6]{BHPV}. These lifts commute with $X$ on a dense open set, and hence everywhere.
	
	For equal weights, the Taylor series is linear, and the connected centralizers are the three groups in (i). To see this, we diagonalize a cyclic group, and we use Schur's lemma for a non-cyclic group. For $p<q$, a monomial $z_1^iz_2^j$ in a component of weight $r$ satisfies $pi+qj=r$. The coprimality of the weights gives exactly the triangular maps in (ii). The equivariance condition either allows every shear or excludes it, so the displayed groups are connected.
	
	Since $\mathcal A$ is a connected Lie group, the theorem of \'E.~Cartan, A.~Malcev, and K.~Iwasawa \cite{Iwasawa49} applies. Thus, every compact subgroup lies in a maximal compact subgroup, and the maximal compact subgroups are connected and conjugate. It remains to identify one of them. In the three cases of (i), $U(2)$, the diagonal torus, and the scalar circle are maximal compact subgroups. In (ii), averaging an orbit shows that a compact subgroup fixes a point of its affine action on the shear parameter. Hence, a shear conjugates it into the diagonal torus. The kernel of the effective quotient is finite, so the effective maximal compact groups are $U(2)$, $U(2)/\{\pm1\}$, $T^2$, or $S^1$, as in the first four rows of Table~\ref{tab:groups}.
\end{proof}

Next, we lift the automorphisms of the base. We write $\Aut_0(\Sigma,J)$ for the identity component of the group of orbifold biholomorphisms of $\Sigma$. By Lemma~\ref{geo:spheres}(iii), it is the M\"obius, affine, scaling, or trivial group for zero, one, two, or at least three cone points, respectively.

\begin{lemma}\label{as:baselift}
	Each map in $\Aut_0(\Sigma,J)$ lifts to $\Aut_0(M,J,X)$. This holds for every paraboloidal model of Theorem~\ref{thm:structure}(P). These lifts preserve every de Rham class.
\end{lemma}
\begin{proof}
	We use the lifting construction of Proposition~\ref{prop:holgroups}, and it suffices to exhibit the required equivariant maps on $\C^2$. Write $(p,q)$ for the coprime linear weights. There are two cases.
	
	First, let $p=q=1$. If $|G|\le2$, the base is the smooth sphere, and $GL(2,\C)$ acts on it through the surjection onto $PGL(2,\C)$. If $G$ is cyclic with $|G|\ge3$, we diagonalize it. Then the base has two cone points of order $|G|/\gcd(|G|,2)$. Its identity automorphism group is $\C^*$, and diagonal maps of $\C^2$ induce all its scalings. For binary polyhedral $G$, the base has three cone points, so its identity automorphism group is trivial by Lemma~\ref{geo:spheres}(iii).
	
	Now, let $p<q$. Then the group is cyclic and diagonal, and we write $G=\langle\operatorname{diag}(\zeta,\zeta^{-1})\rangle$ of order $\ell$. The ineffective subgroup of the weighted action on the quotient has order $\delta=\gcd(\ell,p+q)$. Indeed, its elements $\tau$ satisfy $\tau^{p+q}=1$ and $\tau^{p\ell}=1$, and $\gcd(p,p+q)=1$. Therefore, at the two coordinate axes, the stabilizer orders of the effective action are
	\[
	\ell p/\delta,\qquad \ell q/\delta.
	\]
	Suppose first that both exceed one. Then every connected base automorphism is a scaling fixing the two poles. Diagonal maps induce a non-trivial character of $(\C^*)^2$ onto this $\C^*$, and hence they give every such scaling.
	
	The only remaining possibility is a teardrop. Then $\ell p/\delta=1$ forces $p=1$ and $\delta=\ell$, so $\ell\mid(q+1)$. Its coarse affine coordinate is $w=z_2/z_1^q$, and its cone point is at infinity. Every map $w\mapsto aw+b$, $a\ne0$, lifts explicitly to
	\[
	(z_1,z_2)\longmapsto(z_1,az_2+bz_1^q).
	\]
	The divisibility condition gives $\zeta^q=\zeta^{-1}$, so this polynomial automorphism commutes with $G$. It also commutes with the weighted action, and the family of these maps is connected. This proves surjectivity, including the affine directions. Finally, each resulting surface map is isotopic to the identity, so it acts trivially on de Rham cohomology.
\end{proof}

Finally, the number of cone points also decides whether $JX$ lies in a holomorphic two-torus.

\begin{proposition}[Cyclic quotients and holomorphic tori]\label{geo:dichotomy}
	In case (P) of Theorem~\ref{thm:structure}, the following are equivalent: $\Sigma$ has at most two cone points; $G$ is cyclic; and an effective holomorphic two-torus has $JX$ in its Lie algebra.
\end{proposition}
\begin{proof}
	We show that each condition implies the next one, and that the last one implies the first. If $G$ is non-cyclic, then the linear weights are equal. The projective image of the group is a dihedral, tetrahedral, octahedral, or icosahedral rotation group. The quotient of $\PP^1$ by this image has cone orders $(2,2,\alpha)$, $(2,3,3)$, $(2,3,4)$, or $(2,3,5)$, respectively \cite[Section~1]{Scott}. Hence, it has three cone points, which proves the first implication by contraposition.
	
	Next, if $G$ is cyclic, we diagonalize it in coordinates preserving the weighted action. The diagonal torus commutes with $G$ and the field. It descends to $\C^2/G$ and lifts to the minimal resolution. Dividing by its finite kernel gives the required effective two-torus.
	
	Finally, such a torus commutes with $X$ and acts on $\Sigma$. By the end of the proof of Lemma~\ref{geo:autcircle}, the kernel of the base action is contained in $\Psi(\C^*)$. Therefore, the induced quotient action contains a non-trivial circle, so $\Sigma$ has at most two cone points by Lemma~\ref{geo:spheres}(i).
\end{proof}

\section{Scalar curvature decay}\label{sec:scalar}

In this section, we assume (S1)--(S3) and that $J\nabla f$ is periodic, and we prove the decay of the scalar curvature. The reduced equation retains the angular variables and the second derivative in the radial variable. We first obtain geometric control from this full equation. Then we use it to rule out curvature blow-up at the natural scale. From now on, we use the normalization \eqref{eq:normalization} and $t=-f$. Generic constants in estimates are denoted by $C$. All quotient metrics are expressed on the fixed holomorphic orbit quotient; see Lemmas~\ref{geo:bundle} and~\ref{geo:exceptional}(i).

Theorem~\ref{thm:reduction} becomes
\begin{align}
	\label{eq:laws}
\Area(g_t) &=At+A_0,\qquad
\int_\Sigma S\,dA_{g_t}=A+Q_0e^{-t},\qquad A=4\pi\chi,\\
\label{eq:reducedflow}
\partial_tg_t &=(2K(g_t)-\Delta_{g_t}\log(1-S))g_t.
\end{align}
We fix a smooth positive orbifold metric $g_\circ$ in the conformal class and, for $t\geq-c_\ast$ of Lemma~\ref{geo:critset}(iii), define the following smooth  functions in uniformizing charts,
\begin{equation}\label{eq:variables}
g_t=ag_\circ,\qquad F=1-S,\qquad w=Fa,\qquad u=\log w,
\qquad v=u_t=\frac{S}{1-S}.
\end{equation}
Here, an orbifold integral includes division by the local group order.

\begin{proposition}[The global equation]\label{prop:equation}
The quantities in \eqref{eq:variables} satisfy
\begin{equation}\label{eq:global}
w_{tt}+w_t+\Delta_\circ\log w=2K_\circ,
\qquad w_t=aS>0,\qquad a=w+w_t.
\end{equation}
Moreover, \emph{(S3)} implies $\max_\Sigma v(t,\cdot)\to0$.
\end{proposition}
\begin{proof}
Changing $c$ to $-t$ in \eqref{geo:ellipticS} gives $w_t=aS$. Since $w=(1-S)a$, we obtain $a=w+w_t$ and $u_t=S/(1-S)$. Next, the conformal curvature formula and \eqref{eq:reducedflow} give
\[
a_t=2aK(g_t)-\Delta_\circ\log(1-S)
=2K_\circ-\Delta_\circ\log((1-S)a).
\]
Substituting $a=w+w_t$ proves the equation. The final assertion restates (S3).
\end{proof}

We put $\gh_t:=Fg_t=wg_\circ$. Since $2FK(\gh_t)=2K(g_t)-\Delta_{g_t}\log F$, the reduced flow \eqref{eq:reducedflow} reads
\[
\partial_tg_t=2\Ric(\gh_t),\qquad \partial_t\gh_t=v\,\gh_t.
\]
Next, we collect Chan's curvature estimate and its local derivative consequences.
\begin{lemma}[Ambient and quotient estimates]\label{lem:derivatives}
There is a constant $C_0$ such that $|\Rm|\le C_0S$. All ambient curvature derivatives are bounded. Let $0<\sigma\le1$, and suppose that $S\le2\sigma$ on a slab $\{t_1\le t\le t_2\}$. Then, at the points with $t_1+2/\sigma\le t\le t_2-2/\sigma$, for each derivative order $j$,
\begin{align}
|\nabla^j\Rm| &\le C_j\sigma^{1+j/2}, 	\label{eq:shi}\\
|\nabla_{\gh_t}^j v|&\le C_j\sigma^{1+j/2},&
|\nabla_{\gh_t}^j v_t|&\le C_j\sigma^{3/2+j/2},\label{eq:vderivatives}\\
|\nabla_{\gh_t}^jK(\gh_t)|&\le C_j\sigma^{1+j/2}.\label{eq:Kderivatives}
\end{align}
The constants $C_j$ do not depend on $\sigma$, $t_1$, or $t_2$.
\end{lemma}

\begin{proof}
	The first estimate is \cite[Theorem~3]{Chan}. Since $S\le1$, the soliton Ricci flow $g(\tau)=(\Phi^X_\tau)^*g$ has bounded curvature, so Shi's global estimates \cite{Shi} bound all curvature derivatives. For \eqref{eq:shi}, we use Shi's local estimates \cite{Shi} in the form of \cite[Section~13]{Hamilton95}, which needs no injectivity radius bound; see also \cite[Theorem~8]{Kotschwar} for $j=1$. If $|\Rm|\le K_0$ on the $g(0)$-ball of radius $r_0$ about $x$ for $\tau\in[0,\tau_0]$, then
	\[
	|\nabla^j\Rm|(x,\tau_0)\le C(j)\,K_0\big(r_0^{-2}+\tau_0^{-1}+K_0\big)^{j/2}.
	\]
	Given $y$ with $t_1+2/\sigma\le t(y)\le t_2-2/\sigma$, we apply this at $x=\Phi^X_{-\tau_0}(y)$, with $K_0=2C_0\sigma$, $r_0=\sigma^{-1/2}$, and $\tau_0=\sigma^{-1}$. Since $|\nabla f|\le1$ and $f$ changes at speed $|X|^2\le1$ along the flow, $0\le t(x)-t(y)\le\sigma^{-1}$, and, as $\sigma\le1$, the parabolic neighborhood lies in $\{|t-t(y)|\le2/\sigma\}$, inside the slab. There, $|\Rm|\le2C_0\sigma$. As $\Phi^X_{\tau_0}$ is an isometry from $g(\tau_0)$ to $g$, the estimate at $(x,\tau_0)$ is \eqref{eq:shi} at $y$.
	
	For the quotient, the horizontal lift of the quotient connection is the ambient connection followed by the projection $P_H=\mathrm{Id}-\nu\otimes\nu-J\nu\otimes J\nu$. Since $F\ge1/2$ on the tail and $\nabla X=-\Ric$, \eqref{eq:shi} controls all quotient derivatives of invariant functions, without an injectivity radius bound. With $Z=-X/F$, we have $S_t=Z(S)$, $|Z|\le\sqrt2$, and $|\nabla^jZ|=O(\sigma^{(j+1)/2})$ for $j\ge1$. Differentiating $v=S/F$ gives \eqref{eq:vderivatives} for $g_t$, and the conformal connection formula transfers it to $\gh_t$. Finally, \eqref{eq:global} gives $2K(\gh_t)=v_t+v+v^2$, and hence \eqref{eq:Kderivatives}. All computations lift to orbifold charts.
\end{proof}

\subsection{A uniform isoperimetric inequality}\label{sec:isoperimetry}

In this subsection, we state a uniform isoperimetric inequality. It rules out a large region attached through a very short neck. For a compact orbifold metric $\eta$, let $I_\eta(a)$ be the least perimeter of a region of area $a$ (regions are sets of finite perimeter).

\begin{theorem}[Uniform isoperimetry]\label{thm:isoperimetry}
Suppose that $\chi>0$. There are $t_*$ and $c_I>0$ such that every region ${\mathcal Q}\subset\Sigma$ and every $t\ge t_*$ satisfy
\begin{equation}\label{eq:isoperimetry}
|\partial{\mathcal Q}|_{\gh_t}^2
\ge c_I\min\{|{\mathcal Q}|_{\gh_t},|\Sigma\setminus{\mathcal Q}|_{\gh_t}\}.
\end{equation}
\end{theorem}

Theorem~\ref{thm:isoperimetry} is a two-sided version of Hamilton's isoperimetric estimate for the Ricci flow on the two-sphere \cite{HamiltonIso}. Hamilton bounded the ratio
\[
|\partial{\mathcal Q}|^2\bigl(|{\mathcal Q}|^{-1}
+|\Sigma\setminus{\mathcal Q}|^{-1}\bigr)
\]
from below along the flow, forward in time. Here, forward Ricci time is backward in $t$, and we need the bound as $t\to\infty$, that is, toward the past. There, the flow alone cannot give such a bound. Indeed, the King--Rosenau solutions are ancient solutions on the sphere which, in the past, consist of two caps joined by a long thin neck, so their ratio tends to zero \cite{DHS}. Our reduced equation contains $\partial_{tt}$, and this allows a comparison at an interior time.

The proof occupies Appendix~\ref{app:isoperimetry}, and its idea is as follows. We regard the isoperimetric profile $I(t,a)$ of $\gh_t$ as a function of time and area. By the exact area and length equations for $\gh_t$, the profile is a viscosity supersolution for a family of operators that are elliptic in $(t,a)$, with principal part $(\partial_t+B\partial_a)^2+\ell^2\partial_a^2$; see Lemma~\ref{lem:contact}. We compare it with the barrier
\[
\varepsilon\sqrt{W/(1+\delta W)}\,b(a/W).
\]
Here, $W(t)=\Area(\gh_t)$, and $b$ is a fixed concave profile with square-root ends and a flat middle. By the identity $W''+W'=A$, the time factor of the barrier is strictly subharmonic for $\partial_{tt}+\partial_t$, so the barrier is a strict subsolution. It remains to compare near the boundary of the time-area domain. At the initial level and for small areas, a nearby metric $\eta_t$ of positive curvature gives the inequality at the curvature scale; see Lemmas~\ref{lem:positive} and~\ref{lem:rough}. At late times, (S3) makes the profile large in the middle range, while $\delta$ keeps the barrier bounded. We obtain the inequality uniformly in $\delta$, once $\varepsilon$ is small and the time is late.

Without cone points, the same argument works with the round profile $b(z)=2\sqrt{z(1-z)}$, up to a minor change at the end of Step~4 of the proof, and it gives a lower bound for Hamilton's ratio. Cone points require two changes. The flat middle of $b$ avoids imposing a positive topological contribution on a disk containing several cone points. The boundary of such a disk is almost geodesic, by a one-sided time estimate (Lemma~\ref{lem:time}), and this is the only use of that estimate.

Geometrically, Theorem~\ref{thm:isoperimetry} says that the levels develop no thin waist. Indeed, let $\eta$ be a metric of positive curvature. Keeping the geodesic-curvature term in Step~3 of the proof of Lemma~\ref{lem:rough} gives, in the support sense,
\[(I_\eta^2)''\le-(2/I_\eta)\int_{\partial{\mathcal Q}}K\dd s\le0.\]
Thus, $I_\eta^2$ is concave and, for $a\le V/2$, where $V=\Area(\eta)$,
\[I_\eta(a)^2\ge(2a/V)\,I_\eta(V/2)^2.\] 
Since $\gh_t$ is uniformly equivalent to such a metric $\eta_t$ (Lemma~\ref{lem:positive}), \eqref{eq:isoperimetry} amounts, up to constants, to a lower bound $C^{-1}\sqrt{W(t)}$ for the lengths of curves dividing $(\Sigma,\gh_t)$ into two parts of comparable area. The King--Rosenau solutions have such a thin waist in the past.

\subsection{The scalar bound on paraboloidal ends}\label{sec:blowup}

We prove the scalar bound on paraboloidal ends by a blow-up argument. The idea is as follows. If $tS$ were unbounded, then rescaling at levels whose curvature scale is much smaller than their area scale would make the total area diverge. The isoperimetric estimate prevents collapse. Thus, the limit would be an impossible non-compact ancient solution. Hamilton used his isoperimetric estimate in this way on the two-sphere, where it excludes the cigar as a blow-up limit \cite{HamiltonIso}.

\begin{theorem}\label{thm:paraboloidbound}
If $\chi>0$, then $\sup_{t\ge t_*}t\max_\Sigma S(t,\cdot)<\infty$.
\end{theorem}
\begin{proof}
Put $\sigma(t)=\max_\Sigma S(t,\cdot)$. We argue by contradiction. Suppose that $t\sigma(t)$ is unbounded.

\textit{Step 1: choice of the levels.} Choose $a_j\to\infty$ with $a_j\sigma(a_j)>j^3$. Starting at $a_j$, we move to a height within $j/\sigma$ of the current one whenever its scalar maximum exceeds $2\sigma$, and repeat. The successive displacements sum to at most $2j/\sigma(a_j)=o(a_j)$. The procedure terminates because $S\le1$. Thus, there are $t_j$, $\sigma_j=\sigma(t_j)$, and $x_j\in\Sigma$ such that
\begin{equation}\label{eq:picking}
\begin{gathered}
\sigma_j\to0,\qquad t_j\sigma_j\to\infty,\qquad S(t_j,x_j)=\sigma_j,\\
\sigma(t)\le2\sigma_j\quad\hbox{when }|t-t_j|\le j/\sigma_j.
\end{gathered}
\end{equation}
These slabs remain in the regular tail as their points differ from $a_j$ by at most $3j/\sigma(a_j)=o(a_j)$.

\textit{Step 2: the rescaled flows.} On every fixed rescaled interval, Lemma~\ref{lem:derivatives}, applied to the slab in \eqref{eq:picking}, gives \eqref{eq:shi}--\eqref{eq:Kderivatives} with $\sigma_j$ in place of $\sigma$ for large $j$. We use the forward Ricci-flow time $\tau=-\sigma_j(t-t_j)$ and define
\[
\tilde g_j(\tau):=\sigma_j\gh_{t_j-\tau/\sigma_j},\qquad
\rho_j(\tau):=\sigma_j^{-1}v(t_j-\tau/\sigma_j).
\]
Then
\begin{equation}\label{eq:approxRF}
\partial_\tau \tilde g_j=-\rho_j\tilde g_j,\qquad
0<\rho_j\le3,\qquad
2K(\tilde g_j)=\rho_j+\frac{v_t+v^2}{\sigma_j}
=\rho_j+O(\sqrt{\sigma_j}).
\end{equation}
All spatial covariant derivatives of $K(\tilde g_j)$ and $\rho_j$ are uniformly bounded on compact time intervals.

\textit{Step 3: a lower bound for the area of balls.} By \eqref{eq:Wlaw}, the total areas tend to infinity, uniformly on these intervals:
\begin{equation}\label{eq:areadiverge}
\Area(\tilde g_j(\tau))
=\sigma_jW(t_j-\tau/\sigma_j)=At_j\sigma_j-A\tau+o(1)\longrightarrow\infty.
\end{equation}
The isoperimetric inequality is invariant under constant metric scaling. To apply it to balls, we first check that they have less than half the total area. For large $j$, $K(\tilde g_j)\ge-1$ by \eqref{eq:approxRF}. Hence, orbifold Bishop--Gromov comparison \cite[Section~2.5]{KL} bounds the area of a ball of radius $R$ by $2\pi(\cosh R-1)$, the area of the hyperbolic disk. Consequently, such a ball has less than half the total area for large $j$.

Let $V_j(r)$ be the area of a ball of radius $r$ in $\tilde g_j(\tau)$. The coarea formula and \eqref{eq:isoperimetry} give, for almost every $r$ in a fixed bounded interval,
\[
V_j'(r)\ge\sqrt{c_IV_j(r)}.
\]
Here, smooth approximation of sets of finite perimeter justifies the application of \eqref{eq:isoperimetry} to distance balls. Integrating the inequality for $\sqrt{V_j}$ from zero yields
\begin{equation}\label{eq:balllower}
|B_{\tilde g_j(\tau)}(x,r)|\ge(c_I/4)r^2.
\end{equation}

\textit{Step 4: the limit flow.} At time zero, \eqref{eq:balllower} and the curvature derivative bounds give pointed smooth orbifold compactness \cite[Proposition~4.1]{KL}. To obtain convergence at the other times, we use the resulting coordinate embeddings there. $0<\rho_j\le3$ makes the metrics uniformly equivalent on every compact time interval. In the fixed charts, covariant bounds on $\rho_j$ give coordinate bounds once the corresponding metric derivatives are bounded. We differentiate $\partial_\tau \tilde g_j=-\rho_j\tilde g_j$ in space and integrate from time zero. Induction gives bounds on all coordinate spatial derivatives and on their first time derivatives. Therefore, the Arzel\`a--Ascoli theorem gives a limit $\tilde g_\infty(\tau)$, continuous in time and smooth in space, with all spatial derivatives converging.

Next, we show that the limit is a Ricci flow. The convergence of spatial derivatives implies $K(\tilde g_j)\to K(\tilde g_\infty)$ and, using \eqref{eq:approxRF}, $\rho_j\to2K(\tilde g_\infty)$ uniformly on compact sets. In the fixed charts, the metric equation in \eqref{eq:approxRF} integrates, componentwise, to
\[
\tilde g_j(\tau)=\tilde g_j(0)-\int_0^\tau\rho_j(s)\,\tilde g_j(s)\,ds.
\]
The integrands converge uniformly to $2K(\tilde g_\infty(s))\,\tilde g_\infty(s)$, so
\[
\tilde g_\infty(\tau)=\tilde g_\infty(0)-\int_0^\tau2K(\tilde g_\infty(s))\,\tilde g_\infty(s)\,ds.
\]
The new integrand is continuous in $s$, since $K(\tilde g_\infty(s))$ involves only spatial derivatives of order at most two. Hence, $\tilde g_\infty$ is $C^1$ in time and, as $\Ric=Kg$ in dimension two,
\[
\partial_\tau\tilde g_\infty=-2K(\tilde g_\infty)\,\tilde g_\infty=-2\Ric(\tilde g_\infty).
\]
This equation and the spatial bounds give smooth time regularity. 

The limit exists for every $\tau\in\R$ and is complete at each time. It has bounded non-negative curvature and $K(\tilde g_\infty(0))(x_\infty)=1/2$. Moreover, the curvature is strictly positive on $\tau\le0$. Otherwise, the strong maximum principle would make an earlier slice flat. Then forward uniqueness for the bounded scalar equation $K_\tau=\Delta K+2K^2$ would keep it flat up to time zero. That contradicts the value at $x_\infty$. Here, the maximum principles apply in uniformizing charts and, at infinity, by the cutoff argument for complete flows of bounded curvature.

\textit{Step 5: the limit is non-compact and non-collapsed.} The lower volume estimate \eqref{eq:balllower} passes to the limit for every center, radius, and time:
\begin{equation}\label{eq:limitarea}
\Area_{\tilde g_\infty(\tau)}B(x,R)\ge(c_I/4)R^2
\qquad(x\in N,\ R>0,\ \tau\in\R),
\end{equation}
where $N$ denotes the limit orbifold. Thus, $N$ is non-compact, and the flow is $\kappa$-non-collapsed at all scales, with $\kappa=c_I/4$.

\textit{Step 6: the limit orbifold is good.} Recall that every bad two-dimensional orbifold without boundary is compact \cite[Theorem~2.3]{Scott}. Since $N$ is non-compact and has only cone points, it is good. That is, some orbifold covering of $N$ is a surface. Passing to the universal cover of that surface, we obtain an orbifold covering $\tilde N\to N$ by a simply connected, hence orientable, surface.

\textit{Step 7: conclusion.} We lift $\tilde g_\infty(\tau)$ to $\tilde N$ and restrict to $\tau\le0$. The lift is a complete ancient Ricci flow on an orientable surface with bounded positive curvature. The covering map sends the ball $B(\tilde x,R)$ onto $B(x,R)$ and is a local isometry off the cone points. Hence, \eqref{eq:limitarea} holds for the lift as well. Thus, the lift is $\kappa$-non-collapsed on all scales, and it is a two-dimensional orientable $\kappa$-solution in the sense of Perelman; see \cite[Definition~2]{Ye}. By \cite[Theorem~4.1]{Ye}, the only such solutions are the round shrinking spheres. Ye's proof covers the non-compact case, which Perelman's original argument \cite[Corollary~11.3]{Perelman02} omits. Consequently, $\tilde N$, and therefore $N$, is compact. This contradicts \eqref{eq:limitarea}, and the proof is finished.
\end{proof}

\subsection{Cylindrical ends}\label{sec:cylindrical}

We treat cylindrical ends, where $\chi=0$. A Green-function estimate on a flat elliptic cover prevents degeneration of the conformal factor. The mass law then turns a comparison of the scalar curvature on each level into a pointwise exponential estimate.

\begin{proposition}\label{prop:cylindrical}
If $\chi=0$, the conclusions \eqref{eq:cylstatement} hold and $|\nabla^j\Rm|=O(e^{-t})$ for every $j$.
\end{proposition}
\begin{proof}
By the proof of Proposition~\ref{geo:cylindrical}, the fiber $E':=\mathcal F_1$ is an elliptic curve, and $\Sigma=E'/\mu_{k_0}$ as orbifolds, where $\mu_{k_0}$ acts effectively by $\Psi$. Thus, the quotient map is a finite holomorphic orbifold cover $\psi:E'\to\Sigma$, of degree $k_0$.

Choose the flat K\"ahler metric $g_E$ on $E'$ of area $k_0A_0$. That is, $g_E$ is a constant multiple of $|du|^2$, where $E'=\C/\Lambda$ for a lattice $\Lambda$, and $u$ is the linear coordinate on $\C$. It is the only flat metric of area $k_0A_0$ in its conformal class, because $E'$ is compact. The deck transformations are holomorphic, so they map $g_E$ to a flat metric of area $k_0A_0$ in the same conformal class. Hence, they preserve $g_E$, and $g_E$ descends to a flat K\"ahler metric $g_\infty$ of area $A_0$ on $\Sigma$. Thus, $g_\infty$ lies in the fixed conformal class and it is the only flat metric of area $A_0$ there.

Next, we show that the lifted metrics converge smoothly to the flat metric. Since $\psi$ is holomorphic and each $g_t$ is K\"ahler, $\psi^*g_t$ is conformal to $g_E$. Write $\psi^*g_t=e^{2z_t}g_E$. The Gauss equation and the area normalization give
\begin{equation}\label{eq:flatgauss}
\Delta_Ez_t=-K(g_t)e^{2z_t},\qquad
\int_{E'}e^{2z_t}\dd A_E=k_0A_0.
\end{equation}
Proposition~\ref{geo:curvid}(i) and Lemma~\ref{lem:derivatives} give
\[
|K(g_t)|\le|\Rm|+4|\Ric|^2/F\le CS
\]
on the tail. Hence, $\epsilon(t):=\|K(g_t)\|_\infty\to0$ and
\[
\theta(t):=\|\Delta_Ez_t\|_{L^1(g_E)}\le k_0A_0\epsilon(t)\to0.
\]

Let $\bar z_t$ be the $g_E$-mean of $z_t$, and set $y_t=z_t-\bar z_t$. The mean-zero Green function satisfies
\[
|\Gamma(x,y)|\le C+(2\pi)^{-1}\log(\delta_E/d_E(x,y)),
\]
where $\delta_E$ is the $g_E$-diameter of $E'$ and $d_E$ is the $g_E$-distance. Its integral representation gives $\|y_t\|_{L^r(g_E)}\le C_r\theta(t)$ for every finite $r$. As in \cite[Theorem~1]{BrezisMerle}, for fixed $\beta>0$ and large $t$,
\begin{equation}\label{eq:greenexp}
\int_{E'}e^{\beta|y_t|}\dd A_E\le C_\beta.
\end{equation}
Indeed, if $\theta(t)>0$, Jensen's inequality for the probability measure $|\Delta_Ey_t|\dd A_E/\theta(t)$ bounds the integrand by an average of kernels $C\,d_E(x,y)^{-\beta\theta(t)/(2\pi)}$. The integrals of these kernels are uniformly bounded once $\beta\theta(t)\le2\pi$. If $\theta(t)=0$, then $y_t=0$. Next, H\"older's inequality and $|e^{2y}-1|\le2|y|e^{2|y|}$ give $e^{2y_t}\to1$ in every finite $L^r$ space. The area identity in \eqref{eq:flatgauss} then implies $\bar z_t\to0$. Therefore, the right side of \eqref{eq:flatgauss} tends to zero in every finite $L^r$ space. Elliptic estimates give $z_t\to0$ in $W^{2,r}$, and hence in $C^{1,\gamma}$ for $r>2$ and suitable $\gamma>0$.

We now upgrade this convergence to smooth convergence. The same projection argument as in Lemma~\ref{lem:derivatives} bounds every quotient covariant derivative of $K(g_t)$. Indeed, the quotient curvature formula uses the ambient curvature and the horizontal projection, all of whose derivatives are bounded. Starting from the $C^{1,\gamma}$ bound on $z_t$, Schauder estimates in \eqref{eq:flatgauss} give bounds in every $C^m$ norm. Compactness and the convergence already established then give $z_t\to0$ smoothly.

Consequently, the diameters of $(\Sigma,g_t)$ are bounded. The soliton identity and Chan's estimate give $|\nabla\log S|\le C$. Two points on a level can be joined by a horizontal lift of a base path and an arc of a circle orbit. The orbit length is at most the fixed circle period, because $|JX|=\sqrt F\le1$. Thus, $\sup_{f=-t}S\le C\inf_{f=-t}S$.

Since $\int_\Sigma S\dd A_{g_t}=Q_0e^{-t}$ and $Q_0>0$, this comparison gives
\[
C^{-1}e^{-t}\le S\le Ce^{-t}.
\]
Next, Chan's estimate and local Shi estimates on balls of fixed radius and time intervals of fixed length give $|\nabla^j\Rm|=O(e^{-t})$. The variation formula $\partial_tg_t=(2\rho_h/F)g_t$ of Proposition~\ref{geo:variation} then gives $\partial_tg_t=O(e^{-t})$ in every fixed $C^m(g_\infty)$ norm. Finally, integration to infinity proves the stated exponential metric rate.
\end{proof}

Combining Theorem~\ref{thm:paraboloidbound}, Proposition~\ref{prop:cylindrical}, and Chan's estimate, we obtain \eqref{eq:mainbound} in both cases.

\section{Limiting bases and quantitative convergence}\label{sec:asymptotic-limits}

In this section, we identify the limiting base and prove the convergence rate used in the symmetry argument. Until the proof of Theorem~\ref{thm:geometry} at the end, we assume $\chi>0$. The strategy is based on \cite{Hamilton88,ChowEntropy,ChowWu91, Struwe02} for surface Ricci flows. First, we show that the error in the rescaled flow is integrable and that the rescaled metrics are precompact modulo holomorphic automorphisms. In Subsection~\ref{sec:asymptotic-identification}, an entropy identity shows that every limit is a shrinking soliton. In Subsection~\ref{sec:asymptotic-rate}, a spectral gap gives the rate in a fixed holomorphic gauge, and we complete the proof of the geometric theorem.

We rescale to resemble a normalized Ricci flow:
\[
s=\log t,\qquad
\eta(s)=t^{-1}(1-S)g_t= t^{-1}\gh_t.
\]
We work in the holomorphic orbit gauge with coordinate $z$, in which the reduced spaces are identified with $\Sigma$ along the flow lines of $X$,
\[
g_t=e^{\zeta}|dz|^2,\qquad \eta(s)=e^{\varphi}|dz|^2,
\qquad \Theta=s+\varphi.
\]

While these functions depend on the chosen coordinate, their differences and derivatives in $s$ are globally defined. Set $\mathcal W=(1-S)^{-1}$. Then Proposition~\ref{prop:equation} and \eqref{eq:laws} give
\begin{align}
\varphi_s&=2K_\eta-1-e^{-s}
(\varphi_{ss}+\varphi_s+\varphi_s^2),\label{as:rescaled}=2K_\eta-1-\epsilon \\
\epsilon:&=t^{-1}(\varphi_{ss}+\varphi_s+\varphi_s^2), \qquad \Theta=\log\bigl((1-S)e^{\zeta}\bigr),\qquad
\mathcal W=1-\Theta_f,\label{as:scalar}\\
\operatorname{Area}(\eta(s))&=A+(A_0-A)t^{-1}-Q_0t^{-1}e^{-t}\rightarrow A.
\label{as:mass}
\end{align}

For the error term $\epsilon$, the key is the estimate for radial derivatives. Generic gradient estimates lose half a power of $t$, while the soliton equation gives a full power. Precisely, for $\mathsf D:=\partial_s$, on invariant scalars, we have
\begin{equation}\label{as:Didentity}
\mathsf D=-\frac t{1-S}X,\qquad b:=1+\varphi_s=\frac{tS}{1-S}.
\end{equation}
The scalar bound and local Shi estimates imply
\begin{equation}\label{as:ambientdecay}
|\nabla^j\Rm|_g\le C_j t^{-1-j/2}.
\end{equation}
Indeed, for a fixed small $\delta>0$, a ball of radius $\delta\sqrt t$ and a soliton-flow time interval of length $\delta t$ stay at comparable heights. We then apply the same local estimates as in Lemma~\ref{lem:derivatives}.

\begin{lemma}[Radial improvement]\label{as:radial2}
Under the standing assumptions, for all integers $j,m\ge0$,
\begin{align}\label{as:radialest2}
|\nabla^j(X^mS)|_g &\le C_{j,m}t^{-1-m-j/2},\\
\label{as:XS2}
XS &=\Delta_gS+2|\Ric|_g^2=O(t^{-2}).
\end{align}

Moreover, on sufficiently distant reduced spaces,
\begin{equation}\label{as:reducedder2}
|\nabla_\eta^j\mathsf D^mS|_\eta\le C_{j,m}t^{-1},\qquad
|\nabla_\eta^j\mathsf D^mb|_\eta\le C_{j,m}.
\end{equation}

\end{lemma}
\begin{proof}
Recall that $S>0$ by Lemma~\ref{geo:standing}(i). We use $S\le C/t$ and take $t$ so large that $1-S\ge1/2$. Let $\Phi^X_\tau$ be the flow of $X$. The pullback $g(\tau)=(\Phi^X_\tau)^*g$ satisfies $\partial_\tau g=-2\Ric$. For a natural scalar invariant, pullback and differentiation commute. Thus, $\partial_\tau^mS(g(\tau))|_{\tau=0}=X^mS$. The evolution of the curvature and the variation of the connection have the schematic forms
\[
\partial_\tau\mathrm{Rm}=\Delta\mathrm{Rm}+\mathrm{Rm}*\mathrm{Rm},
\qquad \partial_\tau\Gamma=g^{-1}*\nabla\Ric,
\]
where $*$ denotes finite contractions with universal coefficients \cite{Hamilton82}.

We assign weight $2+\ell$ to $\nabla^\ell\mathrm{Rm}$. Then each time derivative raises the weight of a complete contraction by $2$. This also holds for differentiated tensors, since the variation of the connection replaces one spatial derivative by $\nabla\Ric$. Since $S$ has weight $2$, induction shows that $X^mS$ is a sum of contractions of total weight $2m+2$. Taking $j$ spatial derivatives gives weight $2m+2+j$. By \eqref{as:ambientdecay}, each contraction is bounded by $C_{j,m}t^{-1-m-j/2}$. This proves \eqref{as:radialest2} and \eqref{as:XS2}.

For the reduced derivatives, we use $P_H$ from the proof of Lemma~\ref{lem:derivatives}. Now \eqref{as:ambientdecay}, together with $\nabla X=-\Ric$ and $|X|^2=1-S\ge1/2$, gives $|\nabla^\ell P_H|_g=O(t^{-(\ell+1)/2})$ for $\ell\ge1$. Thus, every correction term decays at least as fast as the required derivative weight. Rescaling $g_t$ by $t^{-1}$ multiplies the norm of a $j$th derivative by $t^{j/2}$. The additional conformal factor $1-S$ has a uniformly bounded inverse, and its derivatives have the indicated weights. Finally, $Xt=-(1-S)$ and \eqref{as:Didentity} express every $\mathsf D^mS$ as a finite sum involving $t^\ell X^\ell S$, factors of $(1-S)^{-1}$, and products of lower derivatives. Differentiating these expressions horizontally proves \eqref{as:reducedder2}.
\end{proof}

\begin{proposition}[Intrinsic estimates and an integrable error]\label{as:error2}
The following identities are exact:
\begin{align}
\mathsf Db&=b-\frac{t^2XS}{(1-S)^3},\label{as:bder2}\\
\epsilon&=\frac{tS^2}{(1-S)^2}
-\frac{tXS}{(1-S)^3},\label{as:eps2}\\
2K_\eta&=\frac{tS}{(1-S)^2}
-\frac{tXS}{(1-S)^3},\label{as:curv2}\\
\eta_s&=(2K_\eta-1-\epsilon)\eta=(b-1)\eta.\label{as:approx2}
\end{align}
For every $j,m\ge0$,
\begin{equation}\label{as:bounds2}
|\nabla_\eta^j\mathsf D^m\epsilon|_\eta\le C_{j,m}e^{-s},\qquad
|\nabla_\eta^j\mathsf D^mK_\eta|_\eta\le C_{j,m},\qquad
K_\eta\ge-Ce^{-s}.
\end{equation}

\end{proposition}
\begin{proof}
We differentiate $b=tS/(1-S)$ using $\mathsf Dt=t$ and $\mathsf DS=-tXS/(1-S)$. Substituting $\varphi_s=b-1$ then gives $\epsilon=t^{-1}(\mathsf Db+b^2-b)$, and hence \eqref{as:eps2}. The rescaled equation says that $2K_\eta=b+\epsilon$, which gives \eqref{as:curv2}. All the derivative bounds follow from Lemma~\ref{as:radial2}. Finally, the first term in \eqref{as:curv2} is non-negative, and the absolute value of its second term is at most $C/t$. This gives the lower bound for the curvature.
\end{proof}

We now prove that the rescaled metrics are precompact modulo holomorphic automorphisms. The isoperimetric estimate rules out a long narrow neck in a reduced surface and gives the compactness scale directly. We also keep track of the complex structure, since a limiting metric in arbitrary diffeomorphism coordinates is not yet a limit in our holomorphic orbit coordinates.

\begin{lemma}[Diameter and local area]\label{as:diameterclosed}
There are constants $d_0,c_0>0$ such that, for all large $s$,
\[
\operatorname{diam}(\Sigma,\eta(s))\le d_0,\qquad
\operatorname{Area}_{\eta(s)}B(x,\rho)
\ge\min\{c_0\rho^2,A/4\}\quad(\rho>0).
\]
\end{lemma}
\begin{proof}
The estimate of Theorem~\ref{thm:isoperimetry} is invariant under constant rescaling of the metric. Thus, the profile of $\eta(s)$ satisfies $I(a)^2\ge c_I\min\{a,W_s-a\}$, where $W_s=\operatorname{Area}(\eta(s))$. By \eqref{as:mass}, $A/2\le W_s\le2A$ on a late tail. Let $V(\rho)$ be the area of a ball with any center. As in Step~3 of the proof of Theorem~\ref{thm:paraboloidbound}, for almost every radius with $V(\rho)\le W_s/2$,
\[
V'(\rho)\ge I(V(\rho))\ge\sqrt{c_I V(\rho)}.
\]
Hence, $V(\rho)\ge c_I\rho^2/4$ until the ball reaches half the total area. Thereafter, $V\ge W_s/2\ge A/4$. This proves the local area estimate.

Next, we bound the diameter. Choose $R>\sqrt{4A/c_I}$. Then every radius-$R$ ball has more than half the total area. Any two such balls intersect, so the diameter is at most $2R$.
\end{proof}

\begin{proposition}[Compactness from diameter control]\label{as:compact2}
Assume the standing assumptions and $\chi>0$. Then $\eta(s)$ is smoothly precompact modulo orbifold diffeomorphisms. It is also smoothly precompact modulo $\Aut(\Sigma,J)$, preserving the cone orders. For any $s_i\to\infty$ there are holomorphic maps $\gamma_i$ and a subsequence for which,  on the same complex orbifold,
\[
\eta_i(\tau):=\gamma_i^*\eta(s_i+\tau)\longrightarrow \eta_\infty(\tau)
\]
smoothly on every compact $\tau$-interval. The limit is eternal and satisfies
\begin{equation}\label{as:eternal2}
\partial_\tau \eta_\infty=(2K_\infty-1)\eta_\infty,
\quad K_\infty\ge0,
\quad \operatorname{Area}(\eta_\infty)=A.
\end{equation}

All these limits are compact, and their diameters have a common bound.
\end{proposition}
\begin{proof}
The area identity \eqref{as:mass} gives $A/2\le\operatorname{Area}(\eta(s))\le2A$ on a sufficiently distant end, and Lemma~\ref{as:diameterclosed} gives bounds on the diameter and the local area. Together with \eqref{as:bounds2}, these verify the hypotheses of \cite[Proposition~4.1]{KL}, which gives smooth orbifold compactness. The diameter bound makes the convergence global. In particular, the identifications are orbifold diffeomorphisms, so marked singularities do not merge.

\textit{Step 1: holomorphic identifications.} Let $\psi_i$ be the resulting orientation-preserving diffeomorphisms from the limit orbifold, and set $J_i=\psi_i^*J$. In real dimension two, the oriented metric determines $J_i$. Hence, $J_i\to J_\infty$ smoothly. Since the orders of the genuine cone points are at least two and $\chi>0$, there are at most three of them. The underlying Riemann surface has genus zero, so it is biholomorphic to $\mathbb P^1$ by the uniformization theorem. Moreover, a M\"obius map identifies any prescribed set of at most three distinct marked points with another such set. Thus, $(\Sigma,J)$ and the limiting marked complex orbifold are biholomorphic; we fix such a map $H$.

We claim that there are also orbifold diffeomorphisms $\sigma_i\to\mathrm{id}$ with $\sigma_i^*J_i=J_\infty$. Indeed, the Beltrami coefficients of $J_i$ with respect to $J_\infty$ tend to zero smoothly in uniformizing charts. The measurable Riemann mapping theorem \cite{AhlforsBers} gives homeomorphisms $\sigma_i$ of the coarse sphere with
\[
\sigma_i^*J_i=J_\infty.
\]
They fix the cone points and, if there are fewer than three cone points, further regular points. Moreover, $\sigma_i\to\mathrm{id}$ uniformly. Since $\sigma_i$ fixes the cone points, it lifts to uniformizing charts and solves a Beltrami equation with smooth coefficients tending to zero; elliptic regularity gives $\sigma_i\to\mathrm{id}$ smoothly. Now $\gamma_i=\psi_i\circ \sigma_i\circ H$ is holomorphic, and $\gamma_i^*\eta(s_i)\to H^*\eta_\infty(0)$ smoothly.

\textit{Step 2: bounded time intervals.} We use the same $\gamma_i$ on a bounded time interval. The equation $\eta_s=(b-1)\eta$ and \eqref{as:reducedder2} give uniform equivalence to the metric at the central time, together with bounds for every coordinate derivative. For spatial derivatives, this follows by differentiating the conformal equation and using the intrinsic bounds inductively. Radial derivatives follow from the bounds for $\mathsf D^mb$. The Arzel\`a--Ascoli theorem and a diagonal subsequence now give smooth convergence on all bounded intervals. The error in \eqref{as:approx2} tends to zero there. The curvature and area conclusions follow from \eqref{as:bounds2} and \eqref{as:mass}.
\end{proof}

\subsection{Identification of the limit}\label{sec:asymptotic-identification}
Here, we prove that every limit is a shrinking GRS, and we deduce that the rescaled metrics converge modulo holomorphic automorphisms. We obtain rigidity from an entropy whose error is integrable. Its limiting dissipation vanishes, which gives the soliton equation. We first show that the curvature is uniformly positive, so that the entropy is defined.

\begin{lemma}[Uniform positivity]\label{as:positive2}
Under the standing assumptions with $\chi>0$, there are $s_1$ and $c_1>0$ such that $K_{\eta(s)}\ge c_1$ for all $s\ge s_1$.
\end{lemma}
\begin{proof}
We argue by contradiction. Suppose that the lemma fails. Then we can choose $s_i\to\infty$ and points where the curvature tends to zero or is negative. Proposition~\ref{as:compact2} gives a smooth eternal limit and a limiting point of zero curvature. In the forward time $-\tau$, the limiting curvature solves $-\partial_\tau K=\Delta K+2K^2-K$, and it is non-negative everywhere. The strong maximum principle, applied in orbifold charts and then by connectedness, forces it to vanish on an earlier time slice. This contradicts $\int K\,dA>0$.
\end{proof}

\begin{proposition}[Every limit is a gradient shrinker]
\label{as:entropy2}
Assume the standing assumptions with $\chi>0$. Every limit in Proposition~\ref{as:compact2} is a shrinking GRS at every time slice, normalized by
\[
\Ric+\nabla^2F_B=\tfrac12\eta_\infty.
\]
\end{proposition}
\begin{proof}
We run Hamilton's entropy argument with time reversed and an integrable error.

\textit{Step 1: the normalized flow.} Set $\mu(s)=A/\operatorname{Area}(\eta(s))$ and $\bar \eta(s)=\mu(s)\eta(s)$, and write $R=2K_{\bar \eta}$. The exact identity \eqref{as:mass} and all its derivatives give $\mu-1=O(e^{-s})$ and $\mathsf D^m\mu=O(e^{-s})$ for $m\ge1$. The normalized metric has area $A$ and satisfies
\begin{equation}\label{as:normalizederror2}
\bar \eta_s=(R-1+E)\bar \eta,\qquad
E=(\mu-1)R+\frac{\mu'}{\mu}-\epsilon,
\qquad \int E\,dA_{\bar \eta}=0.
\end{equation}
All intrinsic derivatives of $E$ are $O(e^{-s})$. By Lemma~\ref{as:positive2}, $R$ is bounded above and below by positive constants on the tail.

\textit{Step 2: the entropy formula.} Define
\[
\mathcal N(s)=\int R\log R\,dA_{\bar \eta},\qquad
\Delta_{\bar \eta}\psi=R-1,\qquad \int\psi\,dA_{\bar \eta}=0.
\]
Here and below, all integrals use $\bar \eta$. If $\bar \eta_s=V\bar \eta$, then $R_s=-\Delta V-VR$ and $(dA)_s=V\,dA$. Hence, $\mathcal N'=-\int V(\Delta\log R+R)$. We put
\[
\mathcal D=\int R|\nabla\log R+\nabla\psi|^2
+2\int|\nabla^2\psi-\tfrac12(\Delta\psi)\bar \eta|^2.
\]
The identity $-\int(R-1)(\Delta\log R+R)=\mathcal D$ is the computation behind Hamilton's entropy formula \cite[Section~7]{Hamilton88}, with time reversed; see also \cite{ChowEntropy,ChowWu91} on compact orbifolds. This computation uses only $R>0$, $\Delta\psi=R-1$, and the integrated Bochner identity. Thus, it holds at each $s$. The only modification is the error $E$ in $V=R-1+E$, which contributes the term $\mathcal R$:
\[
\mathcal N'=\mathcal D+\mathcal R,
\qquad \mathcal D\ge0,
\qquad \mathcal R=-\int E(\Delta\log R+R),
\qquad |\mathcal R|\le Ce^{-s}.
\]
The function $\mathcal N$ is bounded, since $R$ and the area are bounded. After increasing $C$, $\mathcal N-Ce^{-s}$ is non-decreasing and bounded above. Consequently, $\mathcal N$ has a finite limit, and $\int_{s_1}^\infty\mathcal D(s)\,ds<\infty$.

\textit{Step 3: the limit.} Along any translated sequence of Proposition~\ref{as:compact2}, the normalized metrics have the same limit. The normalized solutions of the Poisson equation for $\psi$ also converge smoothly. This follows from elliptic estimates on the compact convergent family, where the mean-zero condition removes the constants. By Step 2, for each $\tau_0>0$, the integral of $\mathcal D$ over $[s_i-\tau_0,s_i+\tau_0]$ tends to zero. Hence, the limiting dissipation vanishes identically on $[-\tau_0,\tau_0]$. In particular, $\nabla^2\psi=\tfrac12(R-1)\bar \eta$ on the limit. Taking $F_B=-\psi$ gives the asserted equation.
\end{proof}

We now deduce that the rescaled metrics converge modulo holomorphic automorphisms.

\begin{proposition}[Convergence modulo automorphisms]\label{as:orbitconv}
Assume the standing assumptions with $\chi>0$. By Propositions~\ref{as:compact2} and~\ref{as:entropy2}, $\Sigma$ carries a compact gradient shrinker $g_B$ of area $A$, which is unique as in Lemma~\ref{as:baseunique2}. Then, for every $m\ge0$,
\begin{equation}\label{as:orbitconv2}
\inf_{\gamma\in\Aut(\Sigma,J)}\|\gamma^*\eta(s)-g_B\|_{C^m(g_B)}\longrightarrow0.
\end{equation}
\end{proposition}
\begin{proof}
We argue by contradiction. Suppose that \eqref{as:orbitconv2} fails. Then we can choose a sequence separated from the holomorphic orbit of $g_B$ in some $C^m$ norm. After holomorphic pullback, Proposition~\ref{as:compact2} produces a smoothly convergent sequence. Proposition~\ref{as:entropy2} identifies its central slice as a gradient shrinker, and Lemma~\ref{as:baseunique2} identifies that slice with $g_B$ by one further holomorphic map. This contradicts the separation.
\end{proof}

\subsection{The convergence rate}\label{sec:asymptotic-rate}
Before completing the proof of Theorem~\ref{thm:geometry}, we follow the strategy of \cite{Struwe02} and prove the convergence rate in three steps. First, we choose coordinates at each height by an orthogonality condition. Second, the spectral gap and the exact area identity \eqref{as:mass} give a rate in these moving coordinates. Third, we integrate the coordinate motion. In \cite{Struwe02}, the M\"obius gauge is fixed by a center of mass condition. On a round base, this condition agrees to first order with our orthogonality condition. The affine teardrop case requires a separate calculation, because its drift dilates translation errors.

We begin by writing the rescaled equation in moving holomorphic coordinates and identifying its linearization. The leading limit is defined only up to holomorphic automorphisms. To control its rate, we therefore separate changes of coordinates from genuine changes of the metric. The linearized operator has one decaying area direction. Its remaining non-positive directions come from holomorphic coordinate changes. We use the notation $K$, $\langle v,w\rangle_B=\int vw e^{-F_B}dA_B$, $Y=-\nabla F_B$, and $d_Y=\operatorname{div}_{g_B}Y$ of Appendix~\ref{app:twoorbifolds}, together with the Friedrichs realizations described there. As in Theorem~\ref{thm:geometry}, $\Phi^Y_s$ denotes the flow of $Y$.

We start from the exact first-order identity \eqref{as:approx2}, with the error $\epsilon$ estimated in Proposition~\ref{as:error2}. Let $\gamma_s$ be a family of holomorphic base maps, and write $\gamma_s^*\eta(s)=e^u g_B$. Differentiating and using the conformal curvature formula, we obtain
\begin{equation}\label{as:movingfirst}
	u_s=2e^{-u}(K-\tfrac12\Delta u)-1-Z_su-d_{Z_s}-E_s, 
\end{equation}
where $Z_s=-\gamma_s^*((\partial_s\gamma_s)\circ \gamma_s^{-1})$ is the velocity of $\gamma_s$, $d_{Z_s}=\operatorname{div}_{g_B}Z_s,$ and $E_s=\gamma_s^*\epsilon$. When $Z_s=Y$, the linearization of the leading part of \eqref{as:movingfirst} at $u=0$ is $u_s=\mathsf Lu$, with the operators \eqref{as:operators} of Appendix~\ref{app:twoorbifolds}. Therefore, the metric operator $\mathsf A$ governs the rate. In Appendix~\ref{app:twoorbifolds}, we compare its spectrum with that of the drift Laplacian $\mathsf H$ and prove the spectral gap, Theorem~\ref{as:gap}.

For the first step, we construct a slice for the holomorphic action. We begin with the directions that the slice removes and let $\mathfrak e$ be the real space of conformal factors $\operatorname{div}_{g_B}V$ of holomorphic vector fields. On a round base, $\mathfrak e$ is the $1$ eigenspace of $\mathsf A$. On a non-round football, it is spanned by $d_Y=2K-1$. On a non-round teardrop, it is the direct sum of this eigenspace and the two affine directions with $\mathsf A$ eigenvalue $1-a$ (see Theorem~\ref{as:gap}). Thus, $\mathfrak e$ is $\mathsf L$-invariant and orthogonal to $K$, and contains every zero eigendirection of $\mathsf L=\mathsf A-1$. By Lemma~\ref{as:ground}, the only negative eigendirection is $\R K$, with eigenvalue $-1$. On $(\R K\oplus \mathfrak e)^\perp$, we have, for a fixed $c_*>0$,
\begin{equation}\label{as:slicecoercive}
\langle v,\mathsf Lv\rangle_B\ge c_*\|v\|_{H^1}^2.
\end{equation}
Indeed, the spectral gap gives a positive $L^2$ bound; integration by parts gives a gradient bound minus a bounded multiple of $\|v\|_2^2$. A positive linear combination of those gives (\ref{as:slicecoercive}).

\begin{lemma}[Smooth slice along the end]\label{as:smoothslice}
There are smooth holomorphic maps $\gamma_s$ on a sufficiently distant end, with $\gamma_s^*\eta(s)=e^{u(s)}g_B$, such that $u(s)\to0$ in every $C^m$, $u(s)\perp \mathfrak e$, and
\[
Z_s=-\gamma_s^*((\partial_s \gamma_s)\circ \gamma_s^{-1})=Y+V_s.
\]

Here $V_s$ belongs to a fixed complement of the Killing fields in the holomorphic Lie algebra. In this gauge $V_s\to0$, all space-time coefficients are bounded, and the pulled-back error $E_s=\gamma_s^*\epsilon$ has $C^m$ spatial norm $O(e^{-s})$. Moreover
\begin{equation}\label{as:modbound}
|V_s|\le C\bigl(\|u(s)\|_{H^1}^2+e^{-s}\bigr).
\end{equation}

\end{lemma}
\begin{proof}
We choose a Killing-invariant complement of the Killing algebra on which the map $V\mapsto d_V=\operatorname{div}_{g_B}V$ is an isomorphism onto $\mathfrak e$. The derivative at zero of the map imposing the equations $\langle \log(\gamma^*\eta/g_B),d_j\rangle_B=0$ is the Gram matrix $\langle d_i,d_j\rangle_B$, which is invertible. Therefore, the finite-dimensional implicit function theorem gives a slice for metrics near $g_B$, unique modulo its compact holomorphic isometry group. Indeed, the action is proper near this orbit. If $g_i,\widetilde g_i\to g_B$ and $\gamma_i^*g_i=\widetilde g_i$, then $\gamma_i,\gamma_i^{-1}$ are uniformly Lipschitz. Holomorphicity in finitely many orbifold charts upgrades this to smooth compactness, and the limit is an isometry.

Consequently, two sufficiently small slice representatives differ only by a small group element modulo the isometry group, and the implicit function theorem identifies that element. These local slices define a bundle over the time half-line, which admits a smooth lift. We choose the Killing velocity of the lift so that $Z_s-Y$ lies in the chosen complement. This choice is compatible with the slice, since the isometry group is compact and commutes with $Y$. By the orbit convergence of Proposition~\ref{as:orbitconv}, $u\to0$ in every spatial $C^m$.

Putting $Z_s=Y+V_s$ in \eqref{as:movingfirst}, we obtain the exact equation
\begin{equation}\label{as:sliceeq}
u_s=\mathsf Lu+\mathsf Q(u)-d_{V_s}-V_su-E_s,
\qquad
\mathsf Q(u)=2K(e^{-u}-1+u)-(e^{-u}-1)\Delta u.
\end{equation}
Projecting onto $\mathfrak e$ and differentiating the slice conditions, we obtain
\[
\langle d_{V_s}+V_su,d_j\rangle_B
=\langle \mathsf Q(u)-E_s,d_j\rangle_B.
\]
The matrix on the left is a small perturbation of the same invertible Gram matrix. Integrating $\Delta u$ on the right by parts gives $|\langle \mathsf Q(u),d_j\rangle_B|\le C\|u\|_{H^1}^2$. This proves \eqref{as:modbound}. In particular, $V_s\to0$.

Equation \eqref{as:sliceeq} gives bounds for $u_s$ of every spatial order. To obtain successive bounds for time derivatives, we differentiate the finite-dimensional projection equations and then the evolution equation. The intrinsic bounds for $\mathsf D^m\epsilon$ in \eqref{as:bounds2} suffice. Indeed, differentiation after pullback replaces $\mathsf D$ by $\partial_s+Z_s$ on scalars, and only previously bounded coefficients enter at each step. This also proves that all mixed derivatives of $E_s$ are $O(e^{-s})$, once the corresponding derivatives of $Z_s$ have been bounded. All arguments are local on finite covers at the orbifold points.
\end{proof}

For the second step, we prove the rate in the moving slice, without discarding radial derivatives.

\begin{proposition}[Rate in a moving slice]\label{as:slicerate}
The slice of Lemma~\ref{as:smoothslice} satisfies
\[
\|\partial_s^j u(s)\|_{C^m}+|\partial_s^j V_s|
\le C_{j,m}e^{-s}\qquad(j,m\ge0).
\]
\end{proposition}
\begin{proof}
Write $u=\nu K+v$ with $v\perp\R K\oplus \mathfrak e$. Since $Ke^{-F_B}$ is constant by Lemma~\ref{as:ground}, the exact area identity \eqref{as:mass} and Taylor's formula give, for $s$ large,
\begin{equation}\label{as:alphabound}
|\nu|\le C(e^{-s}+\|v\|_2^2).
\end{equation}
Indeed, $\int u\,dA=\nu\int K\,dA$, while $\int(e^u-1-u)dA=O(\|u\|_2^2)$. The small $\nu^2$ term can then be absorbed into the left side.

We then take the inner product of \eqref{as:sliceeq} with $v$. The $d_{V_s}$ term is zero. Integration by parts in $\mathsf Q(u)$, together with $u\to0$ in $C^2$, bounds its contribution by
\[
o(1)\|v\|_{H^1}^2+C\nu^2\|v\|_2.
\]
Terms containing derivatives of the fixed smooth $K$ obey the same bound, with an additional $o(1)\|v\|_2^2$ if needed. Also,
\[
|\langle v,V_sv\rangle_B|\le C|V_s|\|v\|_2^2,\qquad |\nu\langle v,V_sK\rangle_B|\le C|\nu||V_s|\|v\|_2.
\]
Using $V_s=o(1)$, \eqref{as:alphabound}, and Young's inequality, and absorbing the small multiples with \eqref{as:slicecoercive}, we deduce that $y:=\|v\|_2^2$ satisfies
\[
y'\ge c_1y-Ce^{-2s}.
\]
We then multiply by $e^{-c_1s}$, integrate over $[s,\bar s]$, and let $\bar s\to\infty$. The terminal term vanishes, since $y$ is bounded. Thus, $y(s)\le C e^{-2s}$, and \eqref{as:alphabound} gives $\|u(s)\|_2=O(e^{-s})$.

Uniform spatial $H^4$ bounds and Sobolev interpolation now give
\[
\|u\|_{H^1}=O(e^{-3s/4}).
\]
Hence, \eqref{as:modbound} implies $V_s=O(e^{-s})$. In reversed time on each interval $[s,s+2]$, equation \eqref{as:sliceeq}, written with principal part $e^{-u}\Delta u$, is uniformly forward parabolic. Its coefficients have uniform smooth spatial bounds, and its inhomogeneous term $-d_{V_s}-E_s$ is $O(e^{-s})$ in every spatial Sobolev norm. Therefore, interior parabolic estimates yield, for every $m$,
\[\|u(s)\|_{C^m}=O(e^{-s}).\]

Next, the evolution equation gives $u_s=O(e^{-s})$ in all spatial norms. For higher time derivatives, we first note that
\[
\partial_s E_s=\gamma_s^*(\mathsf D\epsilon)-Z_sE_s=O(e^{-s}).
\]
Then we differentiate the finite-dimensional projection equations. Their coefficient matrix remains invertible, and their right sides contain only products of already estimated derivatives and derivatives of $E_s$. This gives $V_s'=O(e^{-s})$. The evolution equation then gives $u_{ss}=O(e^{-s})$. Repeating these two steps inductively gives every order.
\end{proof}

For the third step, we integrate the coordinate motion, using Proposition~\ref{as:slicerate}.

\begin{proposition}[Fixed-flow centering]\label{as:fixedrate}
Let $g_B$ be as in Proposition~\ref{as:orbitconv}, and let $\Phi^Y_s$ be the flow of $Y=-\nabla F_B$. There is a holomorphic orbifold automorphism $\gamma_\infty$ of $\Sigma$ such that
\[
(\gamma_{\infty}\circ\Phi^Y_{-s})^*\eta(s)=e^{\widetilde u(s)}g_B,
\qquad \|\partial_s^j\widetilde u(s)\|_{C^m}=O(e^{-s}).
\]
In particular $(\Phi^Y_{-s})^*S=O(e^{-s})$ with all mixed derivatives after this fixed identification.
\end{proposition}
\begin{proof}
	Let $\gamma_s$, $u$, and $V_s$ be as in Lemma~\ref{as:smoothslice}. By Proposition~\ref{as:slicerate}, $u$ and $V_s$ are $O(e^{-s})$, with all derivatives. Thus, it suffices to find $\gamma_\infty$ such that the relative map $\rho_s=\gamma_s^{-1}\circ\gamma_\infty\circ\Phi^Y_{-s}$ is $\mathrm{id}+O(e^{-s})$, with all derivatives. By Proposition~\ref{as:orbitconv} and Lemma~\ref{as:baseunique2}, there are three cases.
	
	\textit{Case (i): a round base.} Here $d_Y=0$, so $F_B$ is constant and $Y=0$. Thus, $\partial_s\gamma_s=-d\gamma_s(V_s)$, so $-V_s$ is the left-trivialized velocity of the curve $\gamma_s$ in the finite-dimensional group $\Aut(\Sigma,J)$. In a left-invariant metric on this group, which is complete, the length of the curve on $[s,\infty)$ is $\int_s^\infty|V_\sigma|\,d\sigma=O(e^{-s})$. Hence, $\gamma_s\to\gamma_\infty$, and $\rho_s=\gamma_s^{-1}\circ\gamma_\infty=\mathrm{id}+O(e^{-s})$. Since $\partial_s\rho_s=V_s\circ\rho_s$, the same bound holds for all derivatives. If $\Sigma$ has three genuine cone points, the group is finite, $\gamma_s$ is constant, and we take $\gamma_\infty=\gamma_s$.
	
	For non-round bases, recall the coordinate $z=\exp(\sigma+i\theta)$ in the proof of Lemma~\ref{as:baseunique2}, which puts the pole $\xi=0$, of order $\alpha_1$, at zero and the pole $\xi=\ell$, of order $\alpha_2$, at infinity. Since $d\sigma=d\xi/\varphi$, we have $\nabla\xi=\varphi\partial_\xi=\partial_\sigma=z\partial_z+\bar z\partial_{\bar z}$. By \eqref{as:momentum}, $F_B=a\xi+\mathrm{const}$, and $a<0$ by the proof of Lemma~\ref{as:baseunique2}. Thus,
	\[
	Y=\beta(z\partial_z+\bar z\partial_{\bar z}),\qquad \beta=-a>0,\qquad \Phi^Y_{-s}(z)=e^{-\beta s}z.
	\]
	
	\textit{Case (ii): a non-round football.} Every holomorphic orbifold automorphism fixes both cone points, since their orders differ. Hence, $\gamma_s(z)=\kappa_sz$, and $V_s=v_sz\partial_z$ plus its conjugate, with $v_s\in\C$. The equation for $\partial_s\gamma_s$ becomes $\kappa_s'=-(\beta+v_s)\kappa_s$. Since $v_s=O(e^{-s})$, the limit $\kappa_\infty=\lim\kappa_se^{\beta s}$ exists and is non-zero, with error $O(e^{-s})$. For $\gamma_\infty(z)=\kappa_\infty z$, we obtain $\rho_s(z)=\kappa_\infty e^{-\beta s}\kappa_s^{-1}z=(1+O(e^{-s}))z$. The logarithmic derivative of this coefficient is $v_s$, so the same bound holds for all derivatives.
	
	\textit{Case (iii): a teardrop.} Every holomorphic orbifold automorphism fixes the genuine cone point at infinity, so it is affine. Hence, $\gamma_s(z)=\kappa_sz+d_s$, and $V_s=(v_sz+w_s)\partial_z$ plus its conjugate, with $v_s,w_s\in\C$. The equation for $\partial_s\gamma_s$ becomes
	\[
	\kappa_s'=-(\beta+v_s)\kappa_s,\qquad d_s'=-\kappa_sw_s.
	\]
	As in Case~(ii), $\kappa_s=e^{-\beta s}(\kappa_\infty+O(e^{-s}))$ with $\kappa_\infty\neq0$. Since $w_s=O(e^{-s})$, we have $d_s'=O(e^{-(\beta+1)s})$. As $\beta>0$, this is integrable, and $d_s=d_\infty+O(e^{-(\beta+1)s})$. For $\gamma_\infty(z)=\kappa_\infty z+d_\infty$,
	\[
	\rho_s(z)=\frac{\kappa_\infty e^{-\beta s}}{\kappa_s}z+\frac{d_\infty-d_s}{\kappa_s}=\mathrm{id}+O(e^{-s}),
	\]
	with all derivatives. These estimates also hold smoothly in the orbifold chart at infinity.
	
	Finally, put $\widetilde\gamma_s=\gamma_\infty\circ\Phi^Y_{-s}=\gamma_s\circ\rho_s$. Then $\widetilde\gamma_s^*\eta(s)=\rho_s^*(e^ug_B)$. Since $\rho_s$ is holomorphic, $\rho_s^*g_B=e^{\lambda_s}g_B$, where $\lambda_s=O(e^{-s})$ with all derivatives. Hence, $\widetilde u=u\circ\rho_s+\lambda_s$, which has the asserted bounds. For the scalar curvature, note that $\partial_s\widetilde\gamma_s=-d\widetilde\gamma_s(Y)$. Thus, the computation behind \eqref{as:movingfirst}, applied to $\widetilde\gamma_s$ with $Z_s=Y$, gives,  for $\mathcal T=\partial_s+Y$,
\[
\widetilde\gamma_s^*\varphi_s=\mathcal T\widetilde u+d_Y=\mathcal T\widetilde u+2K-1.
\]
	By \eqref{as:Didentity}, $\mathcal W=(1-S)^{-1}=1+t^{-1}(1+\varphi_s)$. Hence,
	\[
	\widetilde\gamma_s^*\mathcal W=1+t^{-1}(2K+\mathcal T\widetilde u),
	\]
	and $\widetilde\gamma_s^*S=O(e^{-s})$, with all derivatives. Since $g_t/t=\mathcal W\eta$, the same rate holds for $g_t/t$. In the original coordinates, the fixed base is $(\gamma_{\infty}^{-1})^*g_B$, and the drift is $\gamma_{\infty}\circ\Phi^Y_s\circ\gamma_{\infty}^{-1}$.
\end{proof}

We are now ready to prove the geometric theorem.

\begin{proof}[Proof of Theorem~\ref{thm:geometry}]
By Corollary~\ref{cor:ends}, $\chi\ge0$. The bounds \eqref{eq:mainbound} were proved at the end of Section~\ref{sec:scalar}. If $\chi=0$, the conclusion follows from Proposition~\ref{prop:cylindrical}.

Suppose that $\chi>0$. By Proposition~\ref{as:orbitconv}, $\Sigma$ carries a gradient shrinker $g_B$ of area $A$. If $g_B$ has constant curvature, then $\Delta F_B=1-2K=0$, so $F_B$ is constant and $\Phi^Y_s$ is the identity. It follows from Proposition~\ref{as:fixedrate} that $(\Phi^Y_{-s})^*(t^{-1}(1-S)g_t)=e^{\widetilde u(s)}g_B$, with $\widetilde u(s)=O(t^{-1})$ in every $C^m$ norm. The pulled-back scalar curvature has the same bound. Using \eqref{eq:laws}, we obtain
\[
(\Phi^Y_{-s})^*\left(\frac{g_t}{\Area(g_t)}\right)
=\frac{e^{\widetilde u(s)}}
{A(1-(\Phi^Y_{-s})^*S)(1+A_0/(At))}\,g_B.
\]
Every factor converges with $O(t^{-1})$ error in each $C^m$ norm. This proves \eqref{eq:baselimit} and its rate.
\end{proof}

\section{Symmetry inheritance and toricity}
\label{sec:groups}

In this section, we prove the theorem on symmetry and toricity and its corollary. First, we consider the case $\chi>0$. For the base marking of Proposition~\ref{as:fixedrate}, Theorem~\ref{thm:geometry} and the area law give
\begin{equation}\label{sym:base}
(\Phi^Y_{-\log t})^*(t^{-1}g_t)=g_B+O(t^{-1})
\quad\hbox{in }C^1(g_B).
\end{equation}

\begin{theorem}[Symmetry inheritance]\label{sym:inheritance}
Suppose $\chi>0$ and let $\mathcal K\subset\mathcal A$ be a compact connected subgroup. If its induced action on $\Sigma$ preserves $g_B$, then $\mathcal K$ acts by isometries of $g$.
\end{theorem}

The proof has two parts. First, the invariant volume measure gives $Vf=O(t^{-1})$ for each group generator. Second, we average the K\"ahler form over the group. For each generator, this produces a drift-harmonic function whose complex Hessian is the Lie derivative of the K\"ahler form. The first part gives its logarithmic growth, and the Liouville lemma makes it constant. Hence, the group preserves the K\"ahler form.

\begin{lemma}\label{sym:height}
Each $V\in\operatorname{Lie}(\mathcal K)$ satisfies $Vf=O(t^{-1})$ uniformly on the end.
\end{lemma}
\begin{proof}
We first show that the group preserves a weighted volume measure. For $\varphi\in \mathcal K$, the ratio $\varphi^*\Omega/\Omega$ is holomorphic and $X$-invariant by Lemma~\ref{geo:canonical}. On the end, it descends to a holomorphic function on $\Sigma$. Hence, it is constant there and on $M$. These constants define a character $\varepsilon:\mathcal K\to\C^*$. Compactness gives $|\varepsilon(\varphi)|=1$. Consequently, the positive measure
\begin{equation}\label{sym:mu}
\mu_f=e^{-f}dV_g
\end{equation}
is $\mathcal K$-invariant. Indeed, it is a fixed positive multiple of the volume form associated with $\Omega$.

Next, we compute in local coordinates $(t,z,\theta)$ near a regular level. Here $t=-f$, and $z=(x,y)$ is a coordinate on a uniformizing chart of $\Sigma$, pulled back by the orbit map. The angle $\theta$ is the time of the flow of $JX$ from a local section on one level, transported to the other levels along $-X/F$. Then $X=-F\partial_t$ and $JX=\partial_\theta$. If $dA_{g_t}=a(t,z)\,dx\,dy$, cancellation of the normal factor $F^{-1/2}$ and the circle-length factor $F^{1/2}$ gives
\begin{equation}\label{sym:coordinates}
dV_g=a\,dt\,dx\,dy\,d\theta,\qquad X=-F\partial_t.
\end{equation}

We now derive a differential equation for $b=Vf$. Since $V$ commutes with $JX=\partial_\theta$ and with $X$, and since $[V,\partial_t]=(VF/F^2)X$ is a multiple of $\partial_t$, in these coordinates
\[
V=-b\partial_t+\bar V(z)+v_\theta(z)\partial_\theta,
\]
where $\bar V$ is the field induced by $V$ on the orbit quotient. Since $\mu_f=e^{-f}dV_g$, its invariance means
\[
\operatorname{div}_gV=Vf=b.
\]
In the coordinates \eqref{sym:coordinates}, $\operatorname{div}_gV=a^{-1}\partial_j(aV^j) =-b_t-b\,\partial_t\log a+\operatorname{div}_{g_t}\bar V$. Hence,
\begin{equation}\label{sym:ode}
b_t+(1+\partial_t\log a)b=\operatorname{div}_{g_t}\bar V.
\end{equation}
This formula is invariant under base-chart transitions, and therefore it holds across cone points on their finite covers.

Next, we estimate the divergence term. The idea is to pull it back by the drift flow. Every isometry of the compact shrinker preserves its gradient drift \cite{PetersenWylie09, DungTran}. Thus, $\bar V$ is Killing for $g_B$ and commutes with $\Phi^Y_s$. Pulling back the divergence in \eqref{sym:ode} by $\Phi^Y_{-\log t}$ and using \eqref{sym:base} yield
\[
\operatorname{div}_{g_t}\bar V=O(t^{-1}).
\]

Finally, we bound the coefficient on the left side and integrate. Proposition~\ref{geo:variation} gives $\partial_t\log a=2\rho_h/F$. This tends to zero by $|\Ric|\le CS$ \cite[Theorem~3]{Chan} and (S3). Choose $t_0$ so that the coefficient of $b$ in \eqref{sym:ode} is at least $1/2$ for $t\ge t_0$. Then the integrating-factor estimate gives
\[
|b(t,z)|\le e^{-(t-t_0)/2}\sup_\Sigma|b(t_0,\cdot)|
+C\int_{t_0}^t e^{-(t-t')/2}\,\frac{dt'}{t'}=O(t^{-1}).
\]
The initial supremum is finite by compactness of the regular level.
\end{proof}

\begin{proof}[Proof of Theorem~\ref{sym:inheritance}]
The proof follows the strategy of \cite[Section~5]{ChodoshFong} and \cite[Section~7]{Brendle13}, with a K\"ahler potential in place of the Lie derivative of the metric; compare \cite[Lemma~2.15]{ConlonDeruelle}.

\textit{Step 1: averaging.} With normalized Haar measure, we define
\[
\omega_0=\int_{\mathcal K} \varphi^*\omega\,d\varphi,\qquad
f_0=\int_{\mathcal K} f\circ \varphi\,d\varphi.
\]
These are $\mathcal K$-invariant, and $\iota_{JX}\omega_0=-df_0$. Since the group is connected, every $\varphi$ is isotopic to the identity. Hence, $[\omega_0]=[\omega]$. Since $\chi>0$, $M$ is the minimal resolution of $\C^2/G$ by Theorem~\ref{thm:structure}(P), and Lemma~\ref{as:ddbar} gives a real smooth potential $u$ with
\[
\omega-\omega_0=i\partial\bar\partial u.
\]
We further average $u$ over the soliton circle and then subtract its $\mathcal K$-average. These operations preserve its complex Hessian and give
\begin{equation}\label{sym:normalization}
JXu=0,\qquad \int_{\mathcal K} \varphi^*u\,d\varphi=0.
\end{equation}
Contracting the potential identity of Step 1 with $JX$ gives $Xu=2(f-f_0)+\kappa$ for a real constant $\kappa$. Averaging this identity over $\mathcal K$ gives $\kappa=0$. Here $\varphi_*X=X$ allows $X$ to commute with the averaging operation.

\textit{Step 2: scalar equations.} Fix $V\in\operatorname{Lie}(\mathcal K)$ and put $\mathfrak h=Vu$. Since $Vf_0=0$ and $[V,X]=0$,
\begin{equation}\label{sym:radial}
X\mathfrak h=2Vf.
\end{equation}
Because $\omega_0$ is invariant and $V$ is real holomorphic, $\lie_V\omega=i\partial\bar\partial \mathfrak h$. Since $\lie_VdV_g=(Vf)dV_g$, taking the complex trace of the identity of two-forms and using \eqref{geo:ddbar} and \eqref{sym:radial} yield
\begin{equation}\label{sym:harmonic}
\tfrac12\Delta_g \mathfrak h=Vf \text{ and }(\Delta_g-X)\mathfrak h=0.
\end{equation}

\textit{Step 3: the Liouville argument.} Lemma~\ref{sym:height} and $\partial_t=-X/F$ give $|\partial_t \mathfrak h|\le C/t$. Integrating from a compact regular level gives $|\mathfrak h|\le C\log(2+t)$ on $M$. Since $|\nabla f|\le1$, this is also logarithmic growth in distance. As $\mathfrak h$ satisfies \eqref{sym:harmonic}, Lemma~\ref{sym:liouville} makes $\mathfrak h$ constant. Hence, $\lie_V\omega=i\partial\bar\partial \mathfrak h=0$ and, consequently, every generator of the connected group $\mathcal K$ preserves $\omega$ and $J$. Therefore, $\mathcal K$ preserves $g$.
\end{proof}
\begin{remark} In \cite[Proposition~4.2]{ChodoshFong}, \cite[Section~6]{Brendle13},
	and \cite[Section~4]{Brendle14}, the step corresponding to the Liouville lemma is a rigidity theorem for decaying solutions of a Lichnerowicz-type equation, whereas here $\mathfrak h$ need not decay. Also, the same argument applies if the error in \eqref{sym:base} is only $O(t^{-\beta})$ for some $\beta>1/2$.
\end{remark}

We now apply the inheritance theorem to maximal compact subgroups and complete the proofs of the theorem on symmetry and toricity and its corollary.

\begin{proposition}\label{prop:maximal}
The group $\mathcal I$ is a maximal compact subgroup of $\mathcal A$.
\end{proposition}
\begin{proof}
We use Theorem~\ref{sym:inheritance} to conjugate a maximal compact subgroup into $\mathcal I$. If $\Sigma$ has at least three cone points, Lemma~\ref{geo:autcircle} gives $\mathcal A=\C^*$. The compact group $\mathcal I$ contains its soliton circle, so it is exactly that circle. This includes all cylindrical cases.

In the remaining case, the end is paraboloidal. Choose a connected maximal compact subgroup $\mathcal K\subset\mathcal A$ using Proposition~\ref{prop:holgroups}. By Lemma~\ref{geo:autcircle}, it acts on the base. By Lemma~\ref{as:baseunique2}, $g_B$ is round on the smooth sphere and otherwise invariant under the rotations fixing its two poles. Hence, the compact image of $\mathcal K$ on the base can be conjugated into the holomorphic isometry group of $g_B$. For the M\"obius group, this follows by averaging a Hermitian form; for the affine group, we average an orbit to find a fixed point and the last case is immediate. We then lift the conjugating base map by Lemma~\ref{as:baselift}. The resulting conjugate $\mathcal K'$ preserves $g_B$ on the base. Thus, Theorem~\ref{sym:inheritance} gives $\mathcal K'\subset\mathcal I$. By Lemma~\ref{geo:isom}, $\mathcal I$ is compact and contained in $\mathcal A$. Finally, the maximality of $\mathcal K'$ gives $\mathcal K'=\mathcal I$.
\end{proof}

Next, by Lemma~\ref{geo:spheres}(i), a residual circle on a quotient must fix every cone point. This gives the following obstruction to $(T')$.

\begin{lemma}\label{geo:conepoints}
Assume (S1) and (S2), and that $J\nabla f$ generates an effective circle action $S^1_f$. If $(T')$ holds, then each reduced orbifold $M_c$ has at most two cone points.
\end{lemma}

\begin{proof}
Let $T^2$ act as in $(T')$, with generators $V_1,V_2$. Since $T^2$ preserves $f$, the function $f$ Poisson commutes with the Hamiltonians of $V_1,V_2$. Therefore, the flow of its Hamiltonian field $J\nabla f$ commutes with the $T^2$-action \cite[Section 2.5]{TranToric}. Thus, the image of $T^2\times S^1_f$ is a Hamiltonian torus containing $T^2$. By Lemma~\ref{geo:torusrank}, it is equal to $T^2$.

The torus $T^2$ preserves $P_c=f^{-1}(c)$, so $T^2/S^1_f\cong S^1$ acts on $M_c$. Near the compact set $P_c$, the points with non-trivial $T^2$-stabilizer lie in the fixed point sets of finitely many non-trivial closed subgroups \cite[Chapter IV]{Bredon}. These are symplectic submanifolds of codimension at least two. Consequently, some $x\in P_c$ has trivial stabilizer. Its $T^2$-orbit is two-dimensional, while its $S^1_f$-orbit is one-dimensional. Hence, the residual circle moves $\pr(x)$. Since the residual circle acts non-trivially, Lemma~\ref{geo:spheres}(i) shows that $M_c$ has at most two cone points.
\end{proof}

\begin{remark} It is interesting to note that Lemma~\ref{geo:conepoints} is an
analogue of one half of Karshon's criterion for compact Hamiltonian $S^1$-spaces of dimension four. Such a space extends to a Hamiltonian $T^2$-space only if each non-extremal level set of the moment map contains at most two non-free orbits \cite[Proposition~5.21]{Karshon99}. In our setting, the cone points of $M_c$ are the images of the non-free orbits in $f^{-1}(c)$.
\end{remark}

\begin{lemma}[Identification of the torus]\label{geo:torusid}
Assume (S1)--(S3), without requiring periodicity of $JX$. If $(f,S)$ is non-degenerate and an effective isometric two-torus $T_I$ exists, then the torus $T_H$ of \cite[Theorem~1.3]{TranToric} has the same image as $T_I$. Their period-lattice bases differ by an element of $GL(2,\Z)$.
\end{lemma}
\begin{proof}
By Lemma~\ref{geo:isom}, $T_I$ is Hamiltonian and preserves $f,S$. The Hamiltonians of $T_H$ are the components of $\ell\circ(f,S)$ for a diffeomorphism $\ell$. Thus, $T_I$ preserves those Hamiltonians. Consequently, the two torus actions commute. By Lemma~\ref{geo:torusrank}, the product image is equal to both effective two-tori. Finally, bases of the same effective period lattice differ by an element of $GL(2,\Z)$.
\end{proof}

\begin{proof}[Proof of Theorem~\ref{thm:symmetry}]
The first assertion is Proposition~\ref{prop:maximal}. The table of groups follows from Proposition~\ref{prop:holgroups} and Lemma~\ref{geo:autcircle}. We prove the equivalences using the numbering in the theorem.

If (ii) holds, the isometric torus is Hamiltonian and preserves $f,S$ by Lemma~\ref{geo:isom}. Thus, (ii) implies (i). If (i) holds, every regular quotient has at most two cone points by Lemma~\ref{geo:conepoints}. Thus, (i) implies (iii), and (iii) implies (iv).

If (iv) holds, the cylindrical case is excluded by Table~\ref{tab:bases}. Theorem~\ref{thm:structure}(P) and Proposition~\ref{geo:dichotomy} imply that $G$ is cyclic and that an effective holomorphic two-torus containing $JX$ exists. Hence, (iv) implies (vi).

Any torus in (vi) commutes with $X$, because its elements are holomorphic and commute with $JX$. Therefore, it is a compact subgroup of $\mathcal A$. In the cylindrical case, no such torus exists, since $\mathcal A=\Psi(\C^\ast)$ by Lemma~\ref{geo:autcircle}, and $\C^\ast$ contains no two-torus. In case (P), Propositions~\ref{prop:holgroups} and~\ref{prop:maximal} conjugate the torus into $\mathcal I$. This proves that (vi) implies (ii). For shrinking solitons, the corresponding conjugation of a compact torus into the holomorphic isometries is \cite[Proposition~4.2]{EsparzaZhang}.

It remains to prove that (iv) and (v) are equivalent. There are two cases. For a paraboloidal end, the distant link is $S^3/G$ by Remark~\ref{geo:levelsets}. It is a lens space exactly when $G$ is cyclic. Indeed, the cyclic quotient is a lens space, and $\pi_1(S^3/G)=G$ excludes the non-cyclic cases. Together with Proposition~\ref{geo:dichotomy}, this proves the equivalence of (iv) and (v) in this case.

In the cylindrical case, Theorem~\ref{thm:structure}(E) and Proposition~\ref{geo:cylindrical} give an elliptic fibration of the punctured end over $\C^*$. Since $\pi_2(\C^*)=0$, the homotopy sequence embeds the fiber group $\Z^2$ into the fundamental group of the end. The end is diffeomorphic to a distant level times an interval. Therefore, its link cannot be a lens space. Both (iv) and (v) fail in this case, which completes the proof of the equivalences.

Finally, non-degeneracy and properness of $f$ give a Hamiltonian torus with moment map $\ell\circ(f,S)$ by \cite[Theorem~1.3]{TranToric}. In particular, $(T')$ holds, and the preceding equivalences give an isometric two-torus. Lemma~\ref{geo:torusid} then shows that the original Hamiltonian torus is itself isometric.
\end{proof}

\begin{proof}[Proof of Corollary~\ref{cor:allnondegenerate}]
In the periodic case, the result follows from Theorem~\ref{thm:symmetry} and Lemma~\ref{geo:torusid}. Otherwise, the closure of the $JX$-flow in the compact isometry group is a torus of dimension at least two. For a linear soliton field on $\C^n$, Bryant describes this closure explicitly \cite[Section~3.3.2]{BryantGKRS}. By simple connectivity and Lemma~\ref{geo:isom}, this torus is Hamiltonian, and Lemma~\ref{geo:torusrank} makes its dimension exactly two. Thus, it supplies $T_I$, and Lemma~\ref{geo:torusid} again identifies $T_H$.

Let $\mu$ be a moment map of this closure. Since $JX$ belongs to its Lie algebra, $f$ is a linear component of $\mu$, up to an additive constant. Properness of $f$ then makes $\mu$ proper. Indeed, the inverse image of a compact set lies in a compact level slab of $f$, and it is closed there.
\end{proof}

\appendix
\section{Proof of the uniform isoperimetric inequality}\label{app:isoperimetry}

In this appendix, we prove Theorem~\ref{thm:isoperimetry}. Throughout, $\chi>0$, so that $A=4\pi\chi>0$, and we use the notation of Section~\ref{sec:scalar}. The metric $\gh_t=Fg_t$ has a simple exact area equation, but its curvature need not be positive. Thus, we first construct a nearby metric of positive curvature. The construction averages the equation over a short effective time scale while retaining its initial term.

\begin{lemma}[Positive comparison]\label{lem:positive}
There is a family $\eta_t$ of orbifold metrics such that
\begin{equation}\label{eq:positivecomparison}
\eta_t\le\gh_t\le(1+o(1))\eta_t,
\qquad K(\eta_t)>0,\qquad \max_\Sigma K(\eta_t)\to0.
\end{equation}
\end{lemma}
\begin{proof}
Let $N(t)=\int_\Sigma w_t\dd A_\circ=A+Q_0e^{-t}$, and set
\[
\rho(t)=\frac A{N(t)},\qquad \Lambda(t)=Ae^t+Q_0=e^tN(t).
\]
Fix a regular starting height $t_*$. The right side of
\[
\Delta_\circ\psi=2K_\circ-\rho(t_*)w_t(t_*,\cdot)
\]
has zero integral. We solve this Poisson equation and add a constant so that $\psi\le u(t_*,\cdot)$.

Next, we define
\[
\bar u(t,x)=\frac{A\int_{t_*}^t e^s u(s,x)\dd s+\Lambda(t_*)\psi(x)}{\Lambda(t)},
\qquad b=u-\bar u,\qquad \eta_t=e^{\bar u}g_\circ.
\]
Multiplying \eqref{eq:global} by $e^t$ and integrating gives
\begin{equation}\label{eq:pidentities}
\bar u_t=\rho b,\qquad \Delta_\circ\bar u=2K_\circ-\rho w_t,
\qquad b_t+\rho b=v.
\end{equation}
The last equation, $b(t_*)\ge0$, and $v\ge0$ imply $b\ge0$. Since $\rho\to1$ and $\sup v\to0$, the integrating-factor formula for this equation also gives $\sup b\to0$.

The conformal curvature formula now yields
\[
2K(\eta_t)e^{\bar u}=\rho w_t,
\qquad 2K(\eta_t)=\rho e^b v.
\]
Thus, $K(\eta_t)>0$, its maximum tends to zero, and the identity $\gh_t=e^b\eta_t$ proves the comparison.
\end{proof}

The next estimate prevents a rapid negative change in the scalar quantity $v$. Its proof is a maximum principle on the product of the height interval and the base.

\begin{lemma}\label{lem:time}
For every $\sigma\in(1/2,1)$ and $\beta\in(0,1)$, there are $t_*$ and $\mathcal E_0>0$ such that
\begin{equation}\label{eq:onesided}
v_t+\sigma v\ge-\mathcal E_0e^{-\beta(t-t_*)}.
\end{equation}
\end{lemma}
\begin{proof}
We first show that $v_t\to0$ uniformly. Indeed, $S_t=-2\Ric(\nu,\nu)$ and $|\Ric|\le CS$, so $|v_t|=|S_t|/F^2\le Cv$ on the tail. Next, we differentiate \eqref{eq:global} and use $\partial_t\Delta_{\gh_t}=-v\Delta_{\gh_t}$. With
\[
L=\partial_{tt}+\Delta_{\gh_t}+(1+3v)\partial_t,
\qquad \widetilde L=L+v\partial_t,
\]
the resulting identities are
\begin{align*}
Lv&=-v^2(1+v),\\
\widetilde L(v_t)
&=-3v_t^2-(3v+6v^2)v_t-v^3(1+v),\\
\widetilde Lv&=vv_t-v^2(1+v).
\end{align*}

For $z=v_t+\sigma v$ and $\zeta=v_t/v$, this gives
\[
\widetilde Lz=v^2P_\sigma(\zeta,v),\quad\text{where }
P_\sigma=-3\zeta^2+(\sigma-3-6v)\zeta
-\sigma-(\sigma+1)v-v^2.
\]
We now determine the sign of this polynomial. At $\zeta=-\sigma$, its value is $2\sigma-4\sigma^2+(5\sigma-1)v-v^2$, which is negative when $v$ is sufficiently small. Also, $\partial_\zeta P_\sigma>0$ for $\zeta\le-\sigma$ on a late tail. Hence, $P_\sigma<0$ whenever $z\le0$ there.

It remains to apply the maximum principle. Put $\mathcal E=\mathcal E_0e^{-\beta(t-t_*)}$, and choose $\mathcal E_0$ so that $Z=z+\mathcal E\ge0$ at $t=t_*$. We have
\[
\widetilde L\mathcal E=\beta(\beta-1-4v)\mathcal E<0,
\qquad Z\longrightarrow0\quad(t\to\infty).
\]
We argue by contradiction. Suppose that $Z$ is negative somewhere. Then it attains a negative interior minimum on a finite cylinder. There, $z<0$ and $\widetilde LZ<0$, contrary to the second derivative test. A uniformizing chart gives the same argument at a cone point. This proves \eqref{eq:onesided}.
\end{proof}

\begin{proposition}\label{prop:AL}
Let $W(t)=\Area(\gh_t)$ and $\widehat K=K(\gh_t)$. Then
\begin{align}
\partial_t\gh_t&=v\gh_t,&
2\widehat K&=v_t+v+v^2,\label{eq:hatequations}\\
W&=At+A_0-A-Q_0e^{-t},& W''+W'&=A.\label{eq:Wlaw}
\end{align}
On a sufficiently late tail, with $\sigma$ and $\mathcal E(t)=\mathcal E_0e^{-\beta(t-t_*)}$ as in Lemma~\ref{lem:time},
\begin{equation}\label{eq:hatlower}
2\widehat K\ge(1-\sigma)v-\mathcal E(t).
\end{equation}

For a fixed smooth domain ${\mathcal Q}$ and its boundary $\gamma$, write $a(t)=|{\mathcal Q}|_{\gh_t}$ and $\ell(t)=|\gamma|_{\gh_t}$. Then
\begin{equation}\label{eq:AL}
a_t=\int_{\mathcal Q} v,\quad
a_{tt}+a_t=2\int_{\mathcal Q}\widehat K,\quad
\ell_{tt}+\ell_t=\int_\gamma\widehat K-\tfrac14\int_\gamma v^2.
\end{equation}

The integrals use the area or length measure of $\gh_t$.
\end{proposition}
\begin{proof}
For the first two identities, we divide \eqref{eq:global} by $w$ and use the conformal curvature formula. Integrating the identity $w=a-w_t$ of \eqref{eq:global}, in which $a$ is the conformal factor of \eqref{eq:variables}, gives \eqref{eq:Wlaw}. Lemma~\ref{lem:time} gives \eqref{eq:hatlower}. Finally, $\partial_t\dd A=v\dd A$ and $\partial_t\dd s=(v/2)\dd s$ give \eqref{eq:AL}.
\end{proof}

\subsection{The profile at the curvature scale}\label{sec:profilescale}
Here we prove the inequality at the curvature scale and a contact inequality for the profile. Let $I_\eta$ be the profile defined before Theorem~\ref{thm:isoperimetry}. For each $a\in(0,\Area(\eta))$, its infimum is attained. This follows from the compactness of sets of bounded perimeter in a compact surface and the lower semicontinuity of the perimeter, applied in finitely many uniformizing charts. The profile is symmetric under $a\mapsto\Area(\eta)-a$. Moreover, it is lower semicontinuous in $a$ and in the metric. That is, if $\eta_i\to \eta$ in $C^0$ and $a_i\to a$, then $\liminf I_{\eta_i}(a_i)\ge I_\eta(a)$, since a sequence of minimizers converges to a competitor of area $a$.

Let $\alpha_1,\dots,\alpha_n$ be the cone orders of $\Sigma$, as in Section~\ref{geo:orbifolds}, and put
\[
\mu=\min\bigl(\{1\}\cup\{\alpha_i^{-1}\}\bigr)>0.
\]

\begin{lemma}[A preliminary inequality]\label{lem:rough}
Suppose $0<K(\eta)\le \bar K$ on $\Sigma$ and $V=\Area(\eta)$. There is $c_\mu>0$, depending only on $\mu$, such that
\begin{equation}\label{eq:roughq}
I_\eta(a)^2\ge c_\mu\min\{a,V-a,\bar K^{-1}\}.
\end{equation}
Consequently, if $I(t,a)=I_{\gh_t}(a)$ and $\bar K(t)=\max K(\eta_t)$, then on a tail
\begin{equation}\label{eq:roughhat}
I(t,a)^2\ge c_0\min\{a,W(t)-a,\bar K(t)^{-1}\},
\qquad \bar K(t)\to0.
\end{equation}
\end{lemma}
\begin{proof}
Away from the cone points, isoperimetric boundaries are smooth with constant geodesic curvature in uniformizing charts; see \cite[Theorem~2.4]{Morgan}.

\textit{Step 1: isoperimetric boundaries avoid cone points.} We argue by contradiction. Suppose that a cone point $x_0$ of order $\alpha$ lies on the boundary of a minimizing region ${\mathcal Q}$. We lift to the $\Z_\alpha$-uniformizing disk at $x_0$. Near the origin, the lifted boundary is a finite union of arcs of constant geodesic curvature ending at the origin. Each arc has a tangent ray there, and $\Z_\alpha$ permutes these arcs freely. The arcs cut a small disk into sectors, which lie alternately in the lift of ${\mathcal Q}$ and in the lift of its complement. Both lifts are $\Z_\alpha$-invariant, so the rotation by $2\pi/\alpha$ preserves this alternating labeling. It shifts the cyclically ordered sectors by a fixed number of positions, and this number is even. Thus, the number of sectors is an even multiple of $\alpha$, at least $2\alpha\ge4$. Hence, some sector has angle $\vartheta\le\pi/2$.

Next, we modify the region near the vertex to decrease its perimeter. We cut that sector by the chord joining the two points of its sides at distance $\varepsilon$ from the vertex. Then we move the boundary of the region to the chord, and we do the same at the $\alpha$ images of the sector. Downstairs, this is one modification near $x_0$. The perimeter changes by $-2\varepsilon(1-\sin(\vartheta/2))+o(\varepsilon)$, while the area changes by $O(\varepsilon^2)$. The area can be restored by a normal variation elsewhere at a perimeter cost $O(\varepsilon^2)$. For small $\varepsilon$, this contradicts minimality. The argument is local and does not use the sign of $K$. A similar argument in \cite[Lemmas~2.3 and~2.4]{CFGNSY} shows that least-perimeter curves on piecewise smooth surfaces avoid isolated singular points of total angle less than $2\pi$.

\textit{Step 2: a minimizing boundary is connected.} For $K>0$, a minimizing boundary has one component. We argue by contradiction. Suppose that it has several components. We take non-zero normal speeds, constant on each component, with zero total first variation of area. Then the constrained second variation is
\[
-\sum_i c_i^2\int_{\gamma_i}(K+\kappa^2)\dd s<0,
\]
contrary to stability. Therefore, both sides of the boundary are topological disks.

\textit{Step 3: the profile is concave.} Normal variations parametrized by area give upper support functions for $I_\eta$, whose second derivatives are
\[
-I_\eta(a)^{-2}\int_{\partial{\mathcal Q}}(K+\kappa^2)\dd s<0.
\]
Hence, $I_\eta$ is concave. Indeed, a value below a chord would give a negative interior minimum of $I_\eta$ minus the chord, which is impossible at a point with such an upper support. Compare \cite[Lemma~3.2 and Proposition~3.3]{MorganJohnson}, where the same support functions give a differential inequality for the profile under a lower Ricci bound. Symmetry then makes $I_\eta$ non-decreasing on $(0,V/2)$.

\textit{Step 4: the estimate for a fixed metric.} Consider a minimizing disk with $a<V/2$. The first variation gives $\kappa\ge0$, and Gauss--Bonnet gives $2\pi\chi_{\rm orb}({\mathcal Q})=\int_{\mathcal Q} K+\kappa I_\eta(a)>0$. On the other hand, a disk with two or more genuine cone points has non-positive orbifold Euler characteristic. Thus, this disk contains at most one cone point.

If that point has order $\alpha$, we lift to the smooth disk cover of degree $\alpha$; otherwise, we set $\alpha=1$. On the cover, the Bol--Fiala inequality \cite[Section~1.4, equation~(1.1)]{MorganJohnson} gives
\[
I_\eta(a)^2\ge4\pi a/\alpha-\bar K a^2\ge4\pi\mu a-\bar K a^2.
\]
For $a\le\min(V/2,2\pi\mu/\bar K)$, this is at least $2\pi\mu a$. For the remaining half-interval, monotonicity gives the lower bound $4\pi^2\mu^2/\bar K$. Together with symmetry at the other endpoint, this proves \eqref{eq:roughq}.

\textit{Step 5: the estimate for the corrected metrics.} By Lemma~\ref{lem:positive}, $\eta_t\le\gh_t\le2\eta_t$ on a late tail. Hence, boundary lengths for $\gh_t$ dominate those for $\eta_t$, and the $\eta_t$-area of either side is at least half its $\gh_t$-area. Applying \eqref{eq:roughq} to each region proves \eqref{eq:roughhat}.
\end{proof}

The profile itself need not be differentiable. We therefore test it with smooth functions touching it from below. At a touching disk, the time variation and the normal variation of the boundary combine to cancel the boundary curvature integral. This is the point at which the exact equation for $\gh_t$ is used.

\begin{lemma}[Contact inequality]\label{lem:contact}
Let $\phi(t,a)$ be of class $C^2$, and suppose that $\phi\le I$ on a neighborhood of a point $(t_0,a_0)$ in the open time-area domain, with equality at $(t_0,a_0)$; the neighborhood contains times on both sides of $t_0$. Assume a minimizing region at $(t_0,a_0)$ is a disk ${\mathcal Q}$, with boundary disjoint from the cone points. Set
\[
\ell=\phi,\qquad \kappa=\phi_a\ge0,
\qquad \chi_{\mathcal Q}=\chi_{\rm orb}({\mathcal Q}),\qquad
B_{\mathcal Q}=\int_{\mathcal Q} v\dd A_{\gh_t}.
\]
At the contact,
\begin{equation}\label{eq:contact}
\begin{split}
\phi_{tt}+\phi_t+2\phi_{ta}B_{\mathcal Q}
+\phi_{aa}(B_{\mathcal Q}^2+\ell^2)
-\kappa^2\ell+4\pi\chi_{\mathcal Q}\kappa
\le-\tfrac14\int_{\partial{\mathcal Q}}v^2\dd s\le0.
\end{split}
\end{equation}

On a late tail there is a fixed $C_1$ such that
\begin{equation}\label{eq:contactB}
0\le B_{\mathcal Q}\le C_1,
\qquad 2\kappa\ell+(1-\sigma)B_{\mathcal Q}\le4\pi\chi_{\mathcal Q}+\mathcal E(t)a.
\end{equation}

\end{lemma}
\begin{proof}
We first find a function with an interior minimum at the contact. Let ${\mathcal Q}_z$ be the outward unit normal variation of ${\mathcal Q}$ at the contact time. It is kept fixed in the underlying coordinates when time varies. Put
\[
\Gamma(t,z)=|\partial{\mathcal Q}_z|_{\gh_t}
-\phi\bigl(t,|{\mathcal Q}_z|_{\gh_t}\bigr).
\]
Since $|\partial{\mathcal Q}_z|_{\gh_t}\ge I(t,|{\mathcal Q}_z|_{\gh_t})\ge\phi$ near $(t_0,0)$, with equality at $(t_0,0)$, this function has an interior local minimum zero at $(t_0,0)$. Here, the two-sided hypothesis in time is used.

Hence, at that point, $\Gamma_t=\Gamma_z=0$ and $\Gamma_{tt}+\Gamma_t+\Gamma_{zz}\ge0$. The first spatial variation of this function gives the constant boundary curvature $\kappa=\phi_a$. With $\mathcal K_\gamma=\int_{\partial{\mathcal Q}}\widehat K\dd s$, its second spatial derivative is
\[
\Gamma_{zz}=-\mathcal K_\gamma-\ell^2\phi_{aa}-\kappa^2\ell.
\]

We now insert \eqref{eq:AL} into $\Gamma_{tt}+\Gamma_t+\Gamma_{zz}\ge0$. Then the $\mathcal K_\gamma$ terms cancel. The same cancellation occurs in the proof of \cite[Theorem~3]{AndrewsBryan}, at a first contact time and with $\partial_t$ in place of $\partial_{tt}+\partial_t$. Substituting Gauss--Bonnet in the form $\int_{\mathcal Q}\widehat K=2\pi\chi_{\mathcal Q}-\kappa\ell$, we obtain \eqref{eq:contact}.

Finally, integrating \eqref{eq:hatlower} proves the second inequality in \eqref{eq:contactB}. For the first, we use $v\ge0$ and $\int_\Sigma v\dd A_{\gh_t}=W'=A+Q_0e^{-t}$.
\end{proof}

\subsection{The barrier argument}

We are now ready to prove Theorem~\ref{thm:isoperimetry}. The argument follows the proofs of \cite[Theorems~3 and~6]{AndrewsBryan}, with an explicit barrier in place of the profile of a model solution. Recall that
\begin{itemize}
	\item $W(t)=\Area(\gh_t)$; $I(t,a)$ is the isoperimetric profile of $\gh_t$, and $\bar K(t)=\max K(\eta_t)\to0$.
	\item $c_0$ is the constant of \eqref{eq:roughhat}, $\mathcal E(t)$ is the error of \eqref{eq:onesided}, and $C_1$ bounds $W'=A+Q_0e^{-t}$ on the tail.
\end{itemize} 

\begin{proof}[Proof of Theorem~\ref{thm:isoperimetry}] Steps 1 and 2 define the barrier and fix the
	parameters. Step 3 compares the barrier with the profile near the boundary of the time-area domain. Step 4 shows that the barrier cannot touch the profile from below at an interior point, and Step 5 concludes.
	
\textit{Step 1: the profile.} Put $z_0=\min\{1/4,\mu/(2\chi)\}$. We choose the symmetric function
\begin{equation}\label{eq:profile}
b(z)=
\begin{cases}
\sqrt{1-(1-z/z_0)^4},&0<z<z_0,\\
1,&z_0\le z\le1-z_0,\\
b(1-z),&1-z_0<z<1.
\end{cases}
\end{equation}
It is $C^3$ on $(0,1)$, concave, and positive, and it vanishes at the endpoints. Here, the symbol $b$ denotes only this scalar profile. Since $x\le1-(1-x)^4\le4x$ for $0\le x\le1$, we have
\begin{equation}\label{eq:profilebounds}
\min\{z,1-z\}\le b(z)^2\le\min\{1,4z/z_0\},\qquad 0<z\le1/2.
\end{equation}
On $(0,z_0)$, we write $u=1-z/z_0\in(0,1)$. Then
\[
b'=\frac{2u^3}{z_0b}>0,\qquad
b''=-\frac{6u^2b^2+4u^6}{z_0^2b^3}<0,
\]
and a direct computation gives the identity
\[
bb'^2-2b^2b''=\frac{12u^2}{z_0^2}\,b+\frac{6u^3}{z_0}\,b'.
\]
Since $b'=b''=0$ on $[z_0,1/2]$, it follows that, for $0<z\le1/2$,
\begin{equation}\label{eq:bmaster}
b'\ge0,\qquad b''\le0,\qquad
bb'^2-2b^2b''\le\frac{12}{z_0^2}\,b+\frac6{z_0}\,b'.
\end{equation}
Moreover, $b(z)/z$ strictly decreases. Hence, the profile is strictly subadditive, that is, $b(x)+b(y)>b(x+y)$ for $x,y>0$, $x+y<1$.

\textit{Step 2: the barrier and the parameters.} Put $C_\mu=2\pi\mu+5A/4$. We fix $t_*$ so late that, for $t\ge t_*$, Lemmas~\ref{lem:positive}--\ref{lem:contact} and Proposition~\ref{prop:AL} hold, $0<W'\le C_1$, and
\begin{equation}\label{eq:tail}
W'^2\le\frac A4W,\qquad \bar K\le\frac{c_0}{C_1^2},\qquad
\mathcal EW\le A,\qquad \mathcal EW^3\le\frac{2C_1^4}{C_\mu}.
\end{equation}
This is possible, since $W$ grows linearly, while $\bar K\to0$ and $\mathcal E$ decays exponentially. For $\varepsilon>0$ and $\delta>0$, we set
\begin{equation}\label{eq:barrier}
\phi(t,a)=\Theta(t)\,b\bigl(a/W(t)\bigr),\qquad
\Theta(t)=\varepsilon\sqrt{\frac{W(t)}{1+\delta W(t)}}.
\end{equation}
Then $\Theta'/\Theta=W'/(2W(1+\delta W))$, so that $0<\Theta'/\Theta\le W'/(2W)$. Moreover, the identity $W''+W'=A$ gives
\begin{equation}\label{eq:fsub}
\frac{\Theta''+\Theta'}\Theta
=\frac1{2W(1+\delta W)}
\Bigl(A-\frac{(1+4\delta W)W'^2}{2W(1+\delta W)}\Bigr)
\ge\frac A{4W(1+\delta W)},
\end{equation}
since $1+4\delta W\le4(1+\delta W)$ and $W'^2\le AW/4$. Thus, the time factor of the barrier is strictly subharmonic for $\partial_{tt}+\partial_t$. This is the source of the contradiction in Step~4. Finally, we fix $\varepsilon_0>0$, independent of $\delta$, such that
\begin{equation}\label{eq:epsilon}
\varepsilon_0^2<\min\Bigl\{\frac{c_0z_0}4,\
\frac{c_0}{W(t_*)\bar K(t_*)},\ \frac{Az_0^2}{52},\
\frac{\pi\mu z_0}4\Bigr\}.
\end{equation}

\textit{Step 3: comparison near the boundary.} Let $0<\varepsilon\le\varepsilon_0$ and $t\ge t_*$. For $a\le W/2$, \eqref{eq:profilebounds} gives
\begin{equation}\label{eq:phiupper}
\phi(t,a)^2=\frac{\varepsilon^2W}{1+\delta W}\,b(a/W)^2
\le\varepsilon_0^2\min\Bigl\{\frac{4a}{z_0},\ W,\ \frac1\delta\Bigr\},
\end{equation}
while \eqref{eq:roughhat} gives $I(t,a)^2\ge c_0\min\{a,\bar K(t)^{-1}\}$. By symmetry, the same bounds hold with $W-a$ in place of $a$. We compare them in three regimes.
\begin{enumerate}[label=(\roman*)]
\item If $\min\{a,W-a\}\le \bar K(t)^{-1}$, then $I^2/\phi^2\ge c_0z_0/(4\varepsilon_0^2)>1$, at every time.
\item At $t=t_*$, if $\min\{a,W-a\}>\bar K(t_*)^{-1}$, then $\phi^2\le\varepsilon_0^2W(t_*)<c_0\bar K(t_*)^{-1}\le I^2$.
\item Since $\bar K(t)\to0$, there is $t_2>t_*$ such that $c_0\bar K(t)^{-1}\ge2\varepsilon_0^2/\delta$ for $t\ge t_2$. Then $I^2\ge2\phi^2$ if $t\ge t_2$ and $\min\{a,W-a\}>\bar K(t)^{-1}$.
\end{enumerate}
In each regime, the ratio $I/\phi$ exceeds a fixed constant greater than one.

\textit{Step 4: an interior contact is impossible.} Suppose that $0<\varepsilon\le\varepsilon_0$, that $\phi\le I$ at a time $t_0>t_*$ for all areas, and that $\phi\le I$ on a neighborhood of $(t_0,a_0)$ containing times on both sides of $t_0$, with equality at $(t_0,a_0)$. By symmetry, we may assume that $a_0\le W(t_0)/2$, and we put $z=a_0/W(t_0)$. All quantities below are evaluated at $t_0$.

First, by (i), $a_0>\bar K^{-1}$. Hence, \eqref{eq:roughhat} and \eqref{eq:tail} give
\begin{equation}\label{eq:elllower}
\Theta^2\ge\ell^2=\phi(t_0,a_0)^2=I(t_0,a_0)^2\ge c_0\bar K^{-1}\ge C_1^2,
\end{equation}
where $\ell$ is the perimeter at the contact, and $\Theta\ge\ell$ since $b\le1$. Since $\Theta^2/W=\varepsilon^2/(1+\delta W)$, it follows that $C_1^2/W\le\varepsilon^2/(1+\delta W)$.

Next, a minimizing region ${\mathcal Q}$ at the contact is a disk. Indeed, the strict subadditivity of $b$ makes it connected, since otherwise the perimeter lower bounds for its components would sum to more than $\phi$ at the total area. Compare \cite[Theorem~1]{AndrewsBryan}, where strict concavity of the comparison function gives the same conclusion. Symmetry gives the same assertion for the complement. Since the underlying surface is a sphere, the boundary has one component, and both sides are disks. As in Lemma~\ref{lem:rough}, regularity excludes cone points on the boundary.

We now apply Lemma~\ref{lem:contact}, and we write $B=B_{\mathcal Q}$. Since $W''=A-W'$, the chain rule gives
\[
\begin{split}
\phi_{tt}+\phi_t+2\phi_{ta}B+\phi_{aa}B^2
&=(\Theta''+\Theta')\,b+\frac{\Theta b'}W\Bigl(-Az+2\Bigl(\frac{\Theta'}\Theta-\frac{W'}W\Bigr)(B-zW')\Bigr)\\
&\quad+\frac{\Theta b''}{W^2}(B-zW')^2.
\end{split}
\]
By \eqref{eq:contactB}, $0\le B\le C_1$, and $0\le zW'\le C_1$. Hence, $|B-zW'|\le C_1\le\ell=\Theta b$, and
\[
2\Bigl|\frac{\Theta'}\Theta-\frac{W'}W\Bigr||B-zW'|\le\frac{2C_1^2}W
\le\frac{2\varepsilon^2}{1+\delta W}.
\]
In particular, since $b''\le0$, the last term of the chain rule is at least $(\Theta b''/W^2)\ell^2$. We insert these bounds, together with $\ell=\Theta b$, $\kappa=\Theta b'/W$, and $\phi_{aa}=\Theta b''/W^2$, into \eqref{eq:contact}. Then we multiply by $W/\Theta$ and use \eqref{eq:fsub}. This gives
\begin{equation}\label{eq:master}
0\ge\frac{A\,b}{4(1+\delta W)}
+\Bigl(4\pi\chi_{\mathcal Q}-Az-\frac{2\varepsilon^2}{1+\delta W}\Bigr)b'
-\frac{\varepsilon^2}{1+\delta W}\bigl(bb'^2-2b^2b''\bigr).
\end{equation}

Next, we claim that
\begin{equation}\label{eq:chiunified}
(4\pi\chi_{\mathcal Q}-Az)\,b'
\ge2\pi\mu\,b'-\frac{\varepsilon^2}{1+\delta W}\,b.
\end{equation}
If $z\ge z_0$, then $b'=0$. Suppose that $z<z_0$. If $\chi_{\mathcal Q}>0$, then the disk has at most one cone point, so $\chi_{\mathcal Q}\ge\mu$. Since $Az<4\pi\chi z_0\le2\pi\mu$, we obtain $4\pi\chi_{\mathcal Q}-Az>2\pi\mu$, and \eqref{eq:chiunified} holds. If $\chi_{\mathcal Q}\le0$, then \eqref{eq:contactB} gives $2\kappa\ell\le\mathcal Ea_0\le\mathcal EW$ and $4\pi\chi_{\mathcal Q}\ge-\mathcal EW\ge-A$. Since $b'=W\kappa\ell\,b/\ell^2$, the bounds \eqref{eq:elllower} and \eqref{eq:tail} give
\[
b'\le\frac{\mathcal EW^2}{2C_1^2}\,b
\le\frac{\mathcal EW^3}{2C_1^4}\cdot\frac{\varepsilon^2}{1+\delta W}\,b
\le\frac{\varepsilon^2}{C_\mu(1+\delta W)}\,b.
\]
Moreover, $0\le2\pi\mu+Az-4\pi\chi_{\mathcal Q}\le2\pi\mu+A/4+A=C_\mu$. Multiplying the two inequalities proves \eqref{eq:chiunified}. Without cone points, every disk has $\chi_{\mathcal Q}=1$, and this last case does not occur.

Finally, we insert \eqref{eq:chiunified} and \eqref{eq:bmaster} into \eqref{eq:master}. Since $z_0\le1$ and $\varepsilon\le\varepsilon_0$, we obtain
\[
0\ge\frac1{1+\delta W}\Bigl(\frac A4-\frac{13\varepsilon_0^2}{z_0^2}\Bigr)b
+\Bigl(2\pi\mu-\frac{8\varepsilon_0^2}{z_0}\Bigr)b'.
\]
By \eqref{eq:epsilon}, both coefficients are positive. Since $b>0$ and $b'\ge0$, the right side is positive, a contradiction.

\textit{Step 5: conclusion.} Fix $\delta>0$, and let $\phi$ be the barrier with $\varepsilon=\varepsilon_0$. We show that $I\ge\phi$. Suppose the contrary. Choose $a_*>0$ with $a_*\le\bar K(t)^{-1}$ for $t_*\le t\le t_2$, and consider the ratio $I/\phi$ on the compact set
\[
\{(t,a):t_*\le t\le t_2,\ a_*\le a\le W(t)-a_*\}.
\]
As noted before Lemma~\ref{lem:rough}, the profile $I(t,a)$ is lower semicontinuous in $(t,a)$, since $\gh_t$ depends continuously on $t$. Therefore, the ratio attains its minimum $\theta$ on this set. By Step~3, the ratio exceeds a constant greater than one outside this set, at $t=t_*$, at $t=t_2$, and at the area ends of the set. Since $I<\phi$ somewhere, $\theta<1$, and the minimum point $(t_0,a_0)$ is interior. Thus, $\theta\phi$, which is the barrier with $\varepsilon=\theta\varepsilon_0$, satisfies $\theta\phi\le I$ everywhere, with equality at $(t_0,a_0)$. This contradicts Step~4. Hence, $I\ge\phi$.

Letting $\delta\downarrow0$, we obtain $I(t,a)\ge\varepsilon_0\sqrt{W(t)}\,b(a/W(t))$ for all $t\ge t_*$ and $0<a<W(t)$. By \eqref{eq:profilebounds} and symmetry, $I(t,a)^2\ge\varepsilon_0^2\min\{a,W(t)-a\}$. Since $|\partial{\mathcal Q}|_{\gh_t}\ge I(t,|{\mathcal Q}|_{\gh_t})$ for every region ${\mathcal Q}$, this proves \eqref{eq:isoperimetry} with $c_I=\varepsilon_0^2$.
\end{proof}

\section{Shrinking solitons on two-orbifolds}\label{app:twoorbifolds}

In this appendix, we study compact gradient shrinking Ricci solitons on two-orbifolds, written as $(g_B,F_B)$ and normalized by $\Ric(g_B)+\nabla^2F_B=\tfrac12g_B$, where $g_B$ has Gauss curvature $K$. A cone point is genuine if its order is at least two. By Proposition~\ref{as:entropy2}, they are the limiting bases of Theorem~\ref{thm:geometry} when $\chi>0$. Lemma~\ref{as:baseunique2} identifies them on a fixed complex orbifold. It is known \cite{Hamilton88, Wu91, PSSW, Ramos18, BerBer13}, and we prove it in the form needed later. Theorem~\ref{as:gap} gives the spectral gap used for the convergence rate in Section~\ref{sec:asymptotic-limits}. It carries an eigenvalue bound of A.~Futaki \cite{Futaki14} over to the real drift Laplacian on two-orbifolds and identifies the eigenfunctions. Neither result involves the four-dimensional soliton, and the second might be of independent interest.

\begin{lemma}[Uniqueness of the base]\label{as:baseunique2}
Let $\mathcal S$ be a fixed complex orbifold sphere with $\chi(\mathcal S)>0$. If $\mathcal S$ has at most two genuine cone points, a compact gradient shrinker on $\mathcal S$ of area $4\pi\chi(\mathcal S)$ is unique up to holomorphic orbifold automorphisms. It is the round sphere, a round equal-order football, or the momentum model \eqref{as:momentum}. If $\mathcal S$ has three genuine cone points, every such gradient shrinker has constant curvature $1/2$, and $\mathcal S$ carries exactly one metric of curvature $1/2$.
\end{lemma}

\begin{proof}
The shrinker equation gives $\nabla^2F_B=(1/2-K)g_B$, so $J\nabla F_B$ is Killing \cite[Lemma~2.2]{TranToric}. As in \cite[Proposition~2]{ChenLuTian06} for smooth surfaces and in \cite[Lemmas~2.1 and~2.2]{Ramos18} with cone points, this Killing field reduces the shrinker equation to an ordinary differential equation. If $F_B$ is not constant, the closure of the flow of this Killing field is a circle. Indeed, the closure is a torus of positive dimension in the compact isometry group. If its dimension were at least two, it would contain an effective $T^2$. Such an action on a compact surface has an open orbit, and hence is transitive. Then $\mathcal S$ would be a torus, which contradicts $\chi(\mathcal S)>0$. By Lemma~\ref{geo:spheres}(i), the circle has exactly two fixed points, and they include every genuine cone point. In particular, $F_B$ is constant if there are three genuine cone points.

Now let $g_B$ be invariant under such a circle, with $F_B$ constant on its orbits. This also covers the round sphere and the round footballs, with $F_B$ constant. We take the effective angle $\theta$ to have period $2\pi$, and we use its Hamiltonian $\xi$ as a coordinate. Let the cone orders at the two fixed points be $1\le \alpha_1\le \alpha_2$, where order $1$ denotes a smooth pole, as in the notation $S^2(\alpha_1,\alpha_2)$ of Table~\ref{tab:bases}. Then
\begin{align}
g_B&=\varphi^{-1}d\xi^2+\varphi d\theta^2,&F_B&=a\xi+\mathrm{const},\label{as:momentum}\\
0&<\xi<\ell,&\ell&=2/\alpha_1+2/\alpha_2,\notag\\
\varphi(0)&=\varphi(\ell)=0,&\varphi'(0)&=\xi_0=2/\alpha_1,\quad \varphi'(\ell)=-2/\alpha_2,\notag\\
\varphi''-a\varphi'&=-1,&\varphi'-a\varphi&=\xi_0-\xi.\label{as:momentumode}
\end{align}
Here $a$ is constant, because $J\nabla F_B$ is a constant multiple of the circle generator. The values of $\varphi'$ are the angle conditions in uniformizing polar coordinates, and the second-order equation is the shrinker equation. Integrating it gives $\ell$ and the first integral.

Since $(\varphi e^{-a\xi})'=(\xi_0-\xi)e^{-a\xi}$ and $\varphi$ vanishes at both ends, we have $\int_0^\ell(\xi_0-\xi)e^{-a\xi}d\xi=0$. That is, the mean of $\xi$ for the weight $e^{-a\xi}$ is $\xi_0$. This mean is strictly decreasing in $a$, since its derivative is minus the variance, and it is $\ell/2$ at $a=0$. Since $\xi_0\ge\ell/2$, with equality exactly when $\alpha_1=\alpha_2$, there is a unique $a$. This is the one-dimensional case of the characterization of the soliton field by the Laplace transform of the moment polytope \cite[Theorem~1.3]{BerBer13}. It is zero if $\alpha_1=\alpha_2$ and negative if $\alpha_1<\alpha_2$. The first-order equation with $\varphi(0)=0$ then determines $\varphi$. For non-constant $F_B$, this forces $\alpha_1<\alpha_2$, and $g_B$ is the non-round momentum model.

The holomorphic coordinate on the open cylinder is $z=\exp(\sigma+i\theta)$, with $d\sigma=d\xi/\varphi$. Its multiplicative ambiguity is a holomorphic map preserving the two poles. When one pole is smooth, the distinguished smooth pole of one metric can first be sent to that of another by an affine map fixing the cone point. This proves uniqueness on the fixed complex orbifold in the non-constant case.

If $F_B$ is constant, then $K=1/2$. On the smooth sphere, any two such metrics are related by an orientation-preserving isometry, which is holomorphic for their common complex structure. With cone points, $\mathcal S$ is a teardrop or a football. A teardrop, or a football whose cone points have different orders, is a bad orbifold \cite[Theorem~2.3]{Scott} and carries no metric of constant curvature. Thus, the two cone points have a common order $\alpha$, and the fixed degree-$\alpha$ cyclic branched cover lifts the metric smoothly to a round sphere. For two such metrics, the covering rotations of the lifts are conjugate by an orientation-preserving round isometry. So an isometry between the lifts can be chosen to conjugate the covering actions, and it descends to a holomorphic orbifold isometry.

Finally, let $\mathcal S$ have three genuine cone points. Then $F_B$ is constant. We use the fixed finite holomorphic cover $\PP^1\to\mathcal S$, and denote its non-cyclic rotation group by $\Gamma$. Two metrics of curvature $1/2$ on $\mathcal S$ lift to round metrics $g_1,g_2$ on $\PP^1$, and $g_2=\psi^*g_1$ for a M\"obius map $\psi$. We choose coordinates in which $g_1$ is standard, so that $\Gamma\subset PSU(2)$. The invariance of $g_2$ says that $\psi\Gamma\psi^{-1}\subset PSU(2)$.

Let $P\in SL(2,\C)$ represent $\psi$. Then the positive Hermitian matrix $\bar P^{\mathsf T}P$ commutes with the inverse image of $\Gamma$ in $SU(2)$. If it had two distinct eigenvalues, that group would preserve the two eigenlines. Its projective image would then be a finite group of rotations about one axis, hence cyclic. This contradicts the three-cone covering type. Thus, $\bar P^{\mathsf T}P$ is scalar, $\psi\in PSU(2)$, and $g_1=g_2$. Such a metric exists, since averaging a Hermitian form conjugates $\Gamma$ into $PSU(2)$.
\end{proof}

Next, we define the linearized operators, fix their domains, and identify their ground states. We work on the smooth orbifold domain with its Friedrichs realization. In each singular chart, this means invariant smooth functions on the covering disk. All weighted inner products below use $g_B$.

We write $K=K(g_B)$, and
\[
\Ric(g_B)+\nabla^2F_B=\tfrac12g_B,\qquad
Y=-\nabla F_B,\qquad d_Y=\operatorname{div}_{g_B}Y=2K-1.
\]
We use $\Delta=\operatorname{div}\nabla$, with non-positive spectrum. Define
\begin{equation}\label{as:operators}
\mathsf H=-\Delta+\nabla F_B\cdot\nabla,\quad
\mathsf A=\mathsf H+1-2K,\quad
\mathsf L=\mathsf A-1.
\end{equation}

Next, we identify the ground states and show that the two operators have the same spectrum.

\begin{lemma}\label{as:ground}
On a connected compact shrinking orbifold surface $\mathcal S$ with $\chi(\mathcal S)>0$, $K>0$ and $\nabla K=K\nabla F_B$. Hence, $K=\kappa e^{F_B}$ for a positive constant $\kappa$. The operator $\mathsf A$ is self-adjoint on $L^2(e^{-F_B}dA)$, non-negative, and has simple kernel $\R K$. Its ground-state conjugation is
\begin{equation}\label{as:conjugations}
K^{-1}\mathsf A(Kv)=-\Delta v-\nabla F_B\cdot\nabla v.
\end{equation}
\end{lemma}
\begin{proof}
The trace of the shrinker equation is $\Delta F_B=1-2K$. Taking the divergence of the shrinker equation and using the contracted Bianchi identity, we obtain $\nabla K+\nabla\Delta F_B+K\nabla F_B=0$. Thus, $\nabla K=K\nabla F_B$, and $Ke^{-F_B}$ is constant. This constant is positive, since $\int K\,dA=2\pi\chi(\mathcal S)>0$. These calculations hold in uniformizing charts and descend to the orbifold.

Weighted integration by parts shows that $\mathsf H$ is self-adjoint in $L^2(e^{-F_B}dA)$, and hence so is $\mathsf A$. Direct differentiation of products gives \eqref{as:conjugations}. For $u=Kv$, this yields
\[
\int u\mathsf A u\,e^{-F_B}dA
=\kappa\int K|\nabla v|^2dA\ge0.
\]
Equality implies that $v$ is constant.

Since $K$ is smooth and positive on a compact orbifold, multiplication by $K$ is a bounded isomorphism on every orbifold Sobolev space. It preserves the stated operator domain. The Friedrichs realizations have compact resolvent, by a partition into finitely many uniformizing charts and Rellich compactness on those charts. Their eigenfunctions are smooth by elliptic regularity on the finite covers.
\end{proof}

\begin{lemma}[The required intertwining]\label{as:intertwine}
We have $\mathsf A\Delta=\Delta\mathsf H$. For each $\mu>0$, the map $v\mapsto\Delta v$ is an isomorphism from the $\mu$ eigenspace of $\mathsf H$ to that of $\mathsf A$. Consequently, the two operators have the same spectrum with multiplicity, although their eigenfunctions need not agree.
\end{lemma}
\begin{proof}
For a smooth scalar $v$, the commutator is
\[
[\Delta,\nabla F_B\cdot\nabla]v
=2\nabla^2F_B:\nabla^2v
+(\nabla\Delta F_B+2\Ric(\nabla F_B))\cdot\nabla v.
\]
The vector term vanishes, since $\nabla\Delta F_B=-2K\nabla F_B$. The tensor term is $(1-2K)\Delta v$. This proves the operator identity.

If $\mathsf Hv=\mu v$ and $\Delta v=0$, then compactness makes $v$ constant, hence zero for $\mu>0$. Thus, the map is injective. Conversely, $\mathsf A=-\operatorname{div}(\nabla-\nabla F_B)$ as an operator on scalars. Hence, $\mathsf Au=\mu u$ implies $\int u\,dA=0$, and we can solve $\Delta v=u$ on the compact orbifold. The intertwining says that $\mathsf Hv-\mu v$ is constant. Changing $v$ by a constant, we may assume that this constant is zero. This proves the eigenspace isomorphism. Both zero eigenspaces are simple by Lemma~\ref{as:ground}.
\end{proof}

Next, we prove the spectral gap. For the sphere, a football, or a teardrop, we use the momentum form \eqref{as:momentum}, \eqref{as:momentumode} of $g_B$ from the proof of Lemma~\ref{as:baseunique2}, with the cone orders $1\le \alpha_1\le \alpha_2$ of that proof. Here $\varphi>0$ in the open interval, and $K=-\varphi''/2>0$.

\begin{theorem}[Spectral gap]\label{as:gap}
For the sphere, a football, or a teardrop as in \eqref{as:momentum}, $\mathsf A$ and $\mathsf H$ have simple eigenvalue $0$ and no eigenvalues in $(0,1)$. Their eigenspace at $1$ is one-dimensional unless $\alpha_1=\alpha_2=1$. If $\alpha_1=\alpha_2=1$, that eigenspace has real dimension $3$. For a non-round base the eigenspace at $1$ is rotationally invariant, spanned by $\varphi'=\Delta(\xi-\xi_0)$ for $\mathsf A$ and by $\xi-\xi_0$ for $\mathsf H$; thus $1-2K=a\varphi'$, which is minus the conformal factor $\operatorname{div}_{g_B}Y$ of the drift, spans the kernel of $\mathsf L=\mathsf A-1$. Every other eigenvalue is strictly larger than $1$; on a non-round teardrop the two angular modes of lowest eigenvalue have eigenvalue $1-a>1$.

For a round compact orbifold of curvature $1/2$ the same gap holds. Its $1$ eigenspace consists of real holomorphic gradient fields via their potentials. It is zero when the base has three genuine cone points.
\end{theorem}
\begin{proof}
We give a direct proof by separation of variables for the momentum models and by the Bochner identity for round bases.

\textit{Step 1: Fourier modes.} We separate functions into angular Fourier modes $U(\xi)e^{in\theta}$. Recall that $a=0$ if $\alpha_1=\alpha_2$ and $a<0$ if $\alpha_1<\alpha_2$. Near the left pole, the metric has cone angle $2\pi/\alpha_1$. In its uniformizing disk, with polar coordinates $(\rho,\vartheta)$, we have $\theta=\alpha_1\vartheta$, and $\xi$ is a smooth positive multiple of $\rho^2$. So an orbifold-smooth mode satisfies
\[
U(\xi)=\xi^{\alpha_1|n|/2}U_-(\xi),\qquad
U(\xi)=(\ell-\xi)^{\alpha_2|n|/2}U_+(\ell-\xi),
\]
with $U_\pm$ smooth; the second formula comes from the right pole. Eigenfunctions are smooth by elliptic regularity. For $n=0$, this selects the regular solution at the poles, as does the orbifold Friedrichs domain.

Set $w_0=e^{-a\xi}$. The operators on the $n$ sector are
\[
\mathsf H_n U=-(\varphi U')'+a\varphi U'+\frac{n^2}{\varphi}U,
\qquad \mathsf A_n U=\mathsf H_n U+a\varphi'U.
\]
Their weighted measure is $w_0d\xi$.

\textit{Step 2: the axis modes.} First let $n=0$ and $\mathsf H_0 U=\mu U$, with $\mu>0$. Since $\mathsf H_0=-\varphi\partial_\xi^2+(\xi-\xi_0)\partial_\xi$, differentiating the eigenvalue equation gives, for $v=U'$,
\[
-\frac1{\varphi w_0}(\varphi^2w_0v')'=(\mu-1)v.
\]
Multiplying by $\varphi w_0\bar v$ and integrating, we obtain
\[
(\mu-1)\int_0^\ell \varphi w_0|v|^2d\xi
=\int_0^\ell \varphi^2w_0|v'|^2d\xi\ge0.
\]

The boundary terms vanish, because $U$ is smooth at both poles. The function $v$ is non-zero. Thus, $\mu\ge1$, and equality forces $v$ to be constant, with $U$ a multiple of $\xi-\xi_0$. By Lemma~\ref{as:intertwine}, these positive eigenspaces transfer to $\mathsf A$, and the corresponding eigenfunction of $\mathsf A$ is $\Delta(\xi-\xi_0)=\varphi'$.

\textit{Step 3: the angular modes.} For $|n|\ge1$, let $\sigma$ be the coordinate of the proof of Lemma~\ref{as:baseunique2}, so that $\sigma'=1/\varphi$. We use the positive comparison function $\upsilon=(\xi+2-\xi_0)e^{-\sigma}$. Differentiating the product and using \eqref{as:momentumode}, we obtain $\mathsf H_1\upsilon=(1-a)\upsilon$. We integrate by parts on $(\epsilon,\ell-\epsilon)$ and pass to the endpoints. This gives
\begin{align*}
\int w_0\bar U\mathsf H_nU
={}&(1-a)\int w_0|U|^2
+\int \varphi w_0 \upsilon^2|(U/\upsilon)'|^2\\
&+(n^2-1)\int\frac{w_0}{\varphi}|U|^2.
\end{align*}

The omitted endpoint term is $[\varphi w_0(\upsilon'/\upsilon)|U|^2]_0^\ell$. It is zero, since $\varphi(\upsilon'/\upsilon)$ has finite endpoint limits, while $U=O(\xi^{\alpha_1|n|/2})$ and $U=O((\ell-\xi)^{\alpha_2|n|/2})$. This also justifies the integrals when $\upsilon$ is singular. In the singular comparison cases, the transformed energy integrands have worst orders $\xi^{\alpha_1|n|-1}$ and $(\ell-\xi)^{\alpha_2|n|-1}$, which are integrable. The regular comparison cases have the same or better endpoint bounds. It follows that every such eigenvalue satisfies
\begin{equation}\label{as:angularbound}
\mu\ge1-a+\frac{n^2-1}{\max \varphi}.
\end{equation}

If $a<0$, every such eigenvalue is strictly larger than $1$. If, moreover, $\alpha_1=1<\alpha_2$, the comparison function is regular at both poles, so equality holds in \eqref{as:angularbound} at $|n|=1$. If $a=0$ and $\alpha_1=\alpha_2>1$, equality at $|n|=1$ would force $U$ to be a multiple of $\upsilon$. However, the comparison function diverges as $\xi^{-\alpha_1/2}$ at the left pole, so such a multiple lies outside the domain. If $\alpha_1=\alpha_2=1$, the comparison function is regular and gives the two real $|n|=1$ modes. The axis mode adds a third. For $|n|\ge2$, the last term is positive. Finally, the compact resolvent excludes accumulation at $1$. Since $\Delta$ preserves each Fourier sector, Lemma~\ref{as:intertwine} transfers these conclusions to $\mathsf A$.

\textit{Step 4: round bases.} For any round orbifold, the integrated Bochner identity gives
\[
\int|\nabla^2U-\tfrac12(\Delta U)g_B|^2dA
=\tfrac12\mu(\mu-1)\int U^2dA.
\]

Thus, a positive eigenvalue is at least $1$. Equality means that $\nabla^2U=-Ug_B/2$ and that $\nabla U$ is real holomorphic. Conversely, after its potential is changed by a constant, a real holomorphic gradient field on a round base satisfies this Hessian equation. To see this, we commute derivatives in $\nabla^2U=(\Delta U)g_B/2$; constant curvature $1/2$ gives $d\Delta U=-dU$. With three cone points, such a field is zero by Lemma~\ref{geo:spheres}(ii).
\end{proof}
\begin{remark}
	The gap is a form of a theorem of A.~Futaki \cite{Futaki87}; see \cite[Theorem~2.1]{Futaki14}. On a compact K\"ahler manifold whose K\"ahler class is the first Chern class, the weighted $\bar\partial$-Laplacian has no non-zero eigenvalues below $1$, in our normalization, and its eigenfunctions of $1$ are the potentials of holomorphic vector fields. Here, this operator is $\mathsf P=\mathsf H\pm iJ\nabla F_B$, acting on complex functions. The Killing field $J\nabla F_B$ is divergence-free and orthogonal to $\nabla F_B$, so $\mathsf H$ and $\mathsf P$ have the same quadratic form on real functions. Tian and Zhu proved the bound for functions invariant under $J\nabla F_B$ \cite[Lemma~2.2]{TianZhu00}.
\end{remark}
We now identify the angular modes of lowest eigenvalue on a teardrop $\alpha_1=1<\alpha_2$ with translations. They give the directions which a holomorphic slice must remove. With $z=e^{\sigma+i\theta}$ as above, we have $g_B=\varphi|z|^{-2}|dz|^2$ and $Y=-a\partial_\sigma$. The real translation field $\partial_{\operatorname{Re}z}$ has conformal factor
\[
(\varphi'-2)e^{-\sigma}\cos\theta
=\Delta\big[(\xi+2-\xi_0)e^{-\sigma}\cos\theta\big].
\]
By Step~3 of the proof of Theorem~\ref{as:gap} and Lemma~\ref{as:intertwine}, it is an eigenfunction of $\mathsf A$ with eigenvalue $1-a$. So is the conformal factor of $\partial_{\operatorname{Im}z}$, with $\sin\theta$ in place of $\cos\theta$.

\section*{Acknowledgments}
The author benefited from discussions with Max Hallgren and Charles Cifarelli.

\section*{Declaration of AI Usage}
Large language models, including Claude (Anthropic), were used to synthesize ideas, particularly from algebraic geometry, such as the cone construction and Mumford's theorem for contracting the orbit line bundle, Brieskorn's argument for quotient singularities, and Kodaira's classification of singular elliptic fibers (Section~\ref{geo:holomorphic}). They were also used for bookkeeping lemmas, such as the classification of shrinkers on two-orbifolds and the weights at the critical points, and for technical calculations, notably the barrier argument for the uniform isoperimetric inequality (Appendix~\ref{app:isoperimetry}) and the spectral gap behind the convergence rates (Subsection~\ref{sec:asymptotic-rate} and Appendix~\ref{app:twoorbifolds}). Finally, they served as adversarial readers of the drafts.

\end{document}